\documentclass[a4paper,reqno]{amsart}
\usepackage[utf8]{inputenc}
\usepackage{amsmath,amssymb,amsfonts,amsthm}
\usepackage{mathtools}
\usepackage{cite}
\usepackage{booktabs,enumitem,etoolbox,needspace}
\usepackage[hmarginratio={1:1},vmarginratio={1:1},
            textwidth=15cm,textheight=21cm,heightrounded]{geometry}
\usepackage{tikz}
\usepackage[colorlinks,bookmarksnumbered]{hyperref}
\hypersetup{linkcolor=blue,citecolor=blue,filecolor=black,urlcolor=blue}
\skip\footins=7pt plus 11pt minus 2pt
\allowdisplaybreaks[2]
\numberwithin{equation}{section}
\setlist[enumerate]{leftmargin=*,itemsep=2pt,topsep=4pt}

\newtheorem{theorem}{Theorem}[section]
\newtheorem{lemma}[theorem]{Lemma}
\newtheorem{proposition}[theorem]{Proposition}
\newtheorem{corollary}[theorem]{Corollary}
\theoremstyle{definition}

\newtheorem{remark}{Remark}[section]

\BeforeBeginEnvironment{theorem}{\Needspace{7\baselineskip}}
\BeforeBeginEnvironment{lemma}{\Needspace{4\baselineskip}}
\BeforeBeginEnvironment{proposition}{\Needspace{4\baselineskip}}
\BeforeBeginEnvironment{corollary}{\Needspace{4\baselineskip}}

\newcommand{\R}{\mathbb R}
\newcommand{\dd}{\,\mathrm d}
\newcommand{\norm}[1]{\left\lVert#1\right\rVert}
\newcommand{\Pcal}{\mathcal P}
\newcommand{\mc}{\mathrm c}
\newcommand{\rad}{\mathrm{rad}}
\newcommand{\om}{\omega_N}
\newcommand{\arx}[1]{\href{https://arxiv.org/abs/#1}{arXiv:#1}}
\newcommand{\lead}[1]{\par\smallskip\noindent\textit{#1}\enspace}

\hypersetup{pdftitle={Classification of Positive Normalized Solutions for the Focusing Double-Power Schrödinger Equation}}

\title[Classification of positive Normalized Solutions]%
{Classification of Positive Normalized Solutions for \\ 
the Focusing Double-Power Schr\"odinger Equation}
\author[X. Luo]{Xiao Luo}
\address[X. Luo]{School of Mathematics, Hefei University of Technology,
Hefei, 230009, P. R. China.}
\email{luoxiao@hfut.edu.cn}

\author[T. Yang]{Tao Yang}
\address[T. Yang]{Department of Mathematics, Zhejiang Normal University,
Jinhua, 321004, P. R. China.}
\email{yangtao@zjnu.edu.cn}

\author[X. Yang]{Xiaolong Yang}
\address[X. Yang]{School of Mathematics and Statistics, Henan University,
Kaifeng, 475004, P. R. China.}
\email{xlyang@henu.edu.cn}

\hypersetup{pdfauthor={Xiao Luo, Tao Yang, Xiaolong Yang}}

\makeatletter
\@namedef{subjclassname@2020}{\textup{2020} Mathematics Subject Classification}
\patchcmd{\@adminfootnotes}
  {\ifx\@empty\@subjclass\else \@footnotetext{\@setsubjclass}\fi
   \ifx\@empty\@keywords\else \@footnotetext{\@setkeywords}\fi}
  {\begingroup
   \normalparindent=0pt\relax
   \ifx\@empty\@keywords\else
     \@footnotetext{\raggedright\textbf{Key words:}\enspace
       \@keywords\@addpunct.}%
   \fi
   \ifx\@empty\@subjclass\else
     \@footnotetext{\textbf{\subjclassname:}\enspace
       \@subjclass\@addpunct.}%
   \fi
   \endgroup}
  {}{\errmessage{Could not patch amsart footnotes}}
\makeatother

\keywords{Normalized solution, focusing double-power Schr\"odinger equation,
normalized ground state, Morse index, \mbox{Pohozaev manifold}}

\subjclass[2020]{35J61 $\cdot$ 35J20 $\cdot$ 35Q55 $\cdot$ 35B32}
\hypersetup{bookmarksdepth=2}
\begin{document}
\begin{abstract}
\parshape 1 1.5pc \dimexpr\textwidth-3pc\relax
We classify positive solutions of the focusing double-power Schr\"odinger
equation in $\R^N$ at prescribed mass, up to translations. The higher
power is mass-supercritical and may be Sobolev-critical. Let $q$ be the
lower exponent and $\bar p=2+4/N$. In each case below, we use the ratio
of the nonlinear energy terms as a global parameter. For $q>\bar p$
and $N\ne2$, there is exactly one positive solution at every prescribed
mass. For $q=\bar p$, there is exactly one below the pure-power threshold
and none at or above it.
For $q<\bar p$, the mass curve has a unique nondegenerate maximum.
There are exactly two positive solutions below the maximum, one at
the maximum and none above it. The four Pohozaev levels coincide
precisely for masses at or above a threshold strictly below the
maximal admissible mass. Comparison with sign-changing solutions shows that the
lower-energy branch yields the unique real normalized ground state
up to sign and translation at every admissible mass, even after it
ceases to minimize on the Pohozaev set.

\end{abstract}
\maketitle

% Print the main sections on the title page and retain the subsections
% in the PDF bookmarks.
\begingroup
  \hypersetup{linkcolor=black,linktoc=all}
  \normalfont\normalsize
  \vspace{-1.75\baselineskip}
  \tableofcontents
\endgroup
\clearpage

% ----------------------------------------------------------------------
\section{Introduction}\label{sec:intro}
This paper is concerned with the focusing nonlinear Schr\"{o}dinger equation with combined power nonlinearities
\begin{equation}\label{eq:main}
 \begin{cases}
 -\Delta u+\omega u=\mu|u|^{q-2}u+|u|^{p-2}u
 & \text{in }\R^N, \\[3pt]
 \norm{u}_2=a, & \\[3pt]
 u>0,\quad u\in H^1(\R^N),
 \end{cases}
\end{equation}
where $\mu>0$ and $a>0$ are given, and $\omega\in\R$ is an unknown
Lagrange multiplier. Such solutions are called normalized solutions.
We write $\mathcal M(u)=\norm{u}_2^2$ for the mass, so that the
prescribed mass is $a^2$.
Problem \eqref{eq:main} arises in the search for standing waves
of the time-dependent nonlinear Schr\"odinger equation
\begin{equation}\label{equ1.1}
 \mathrm{i}\partial_t\psi+\Delta\psi
 +\mu|\psi|^{q-2}\psi+|\psi|^{p-2}\psi=0,
 \qquad \psi:\R\times\R^N\to\mathbb{C}.
\end{equation}
We seek standing waves of \eqref{equ1.1} in the form
$\psi(t,x)=e^{\mathrm{i}\omega t}u(x)$,
where $\omega\in\R$ is the frequency and $u\in H^1(\R^N)$ is real-valued.
For earlier work on such equations, see, for instance, \cite{CL,TVZ,Soave,SoaveCrit}.

For each $a>0$, we determine the exact number of positive solutions
of \eqref{eq:main}.
The mass-critical and Sobolev exponents are
\[
 \bar{p}=2+\frac4N,\qquad
 2^*=
 \begin{cases}
 \dfrac{2N}{N-2} & \text{if } N\ge3,\\[2pt]
 +\infty & \text{if } N=1,2.
 \end{cases}
\]
Throughout, $N\ge1$, $2<q<p\le2^*$ and
$\bar{p}<p<\infty$. In dimension two we also assume $q\le4$.
The range $2<q<\bar{p}<p$ is called the mixed case, and positive solutions are counted up to translations.

The energy functional and the mass constraint are
\[
 E_{\mu}(u)=\frac{1}{2}\|\nabla u\|_2^2-\frac{\mu}{q}\norm{u}_q^q-\frac1p\norm{u}_p^p,
 \qquad S_a=\{u\in H^1(\R^N,\R):\norm{u}_2=a\}.
\]
In the mixed case, $E_\mu$ is unbounded below on every $S_a$.
For $p<2^*$ and sufficiently small $a$, Soave \cite[Theorem~1.3]{Soave}
constructed a positive ground state that locally minimizes $E_\mu$
on $S_a$ and a second positive solution of mountain-pass type. For a more general class of Sobolev-subcritical nonlinearities with
mixed growth, Jeanjean, Zhang and Zhong \cite[Theorem~1.2(iv-1)]{JZZ}
used a global branch argument to obtain at least two positive solutions
for small masses and none for large masses.
Do these two branches exhaust all positive solutions up to the
maximal admissible mass? For which masses does each solution still minimize the energy on the corresponding part of the Pohozaev set?

For both Sobolev subcritical and critical growth, we prove that the two branches exhaust all positive solutions and coalesce at the maximal admissible mass (Theorems~\ref{th:count} and~\ref{th:branches}). Each branch extends beyond the range
in which its solution minimizes on the corresponding part of the Pohozaev set
(Theorem~\ref{th:levels}). By comparing the lower-energy solution with sign-changing solutions of the same mass, we prove that it remains the unique real normalized ground state up to sign and translation 
(Theorem~\ref{th:realgs}).

When $p=2^*$ and $2<q<\bar p$, Soave \cite[Theorem~1.1]{SoaveCrit}
found a ground state of negative energy for small masses. Jeanjean and Le \cite{JL} obtained a second
positive solution for $N\ge4$, and Wei and Wu \cite{WW} did so for $N=3$.
The scaling in \eqref{eq:coeff} also allows us to fix $a$ and vary $\mu$.
For $p=2^*$ and $2<q<\bar p$, Wei and Wu \cite[Theorem~1.2]{WW}
proved that the positive ground state is unique up to translations for
sufficiently small $\mu$. Under the same smallness condition, they also
proved uniqueness up to translations of the positive minimizer on the
negative part of the Pohozaev set for $N\ge5$. For sufficiently large
$\mu$, they ruled out positive solutions \cite{WWnon}. Liu and Wu
\cite[Theorem~1.4]{LW} obtained at least two positive solutions up to
and including $\mu^*_{a^2}$, the first coefficient at which a degenerate
fiber occurs. They conjectured \cite{LW} that there is a threshold
for $\mu$ below which there are exactly two positive solutions, with
exactly one at the threshold and none above it.
They also asked whether this threshold coincides with both suprema
defined by equalities between Pohozaev levels \cite{LW}.
We prove the conjectured count and show that the threshold for the
existence of positive solutions is finite, whereas both suprema are
infinite (Corollary~\ref{rem:LW}).

For $N\ge5$ and $p=2^*$, Liu et al.~\cite[Theorems~1.1 and~1.3]{LLSZ}
proved uniqueness and nondegeneracy up to translations at each fixed
positive frequency. In the mixed case they determined the full range of
admissible masses. They found at least two positive solutions below the
maximum and exactly two for sufficiently small masses. Their results
leave open whether there are additional solutions at intermediate masses
or more than one solution at the maximum. For these dimensions and
$p=2^*$, their results also give the counts in
Theorem~\ref{th:count}\textup{(ii)--(iii)}. In dimension one the
mixed-case count follows from the work of Kfoury et al.~\cite{KLT}
(see also Maeda~\cite{Maeda}).

When $q=\bar p$, Soave proved that a positive ground state exists below
the pure-power threshold, both for $p<2^*$ \cite[Theorem~1.6]{Soave}
and for $p=2^*$ \cite[Theorem~1.1]{SoaveCrit}. For $p=2^*$, Wei and Wu
\cite[Theorem~1.1]{WW} ruled out ground states at and above this threshold.
For $q>\bar p$, Jeanjean and Lu \cite[Theorem~1.1(ii)]{JLu} proved
existence of a positive ground state at every mass for $p<2^*$, and
Wei and Wu \cite[Theorem~1.1(3)]{WW} proved the same for $p=2^*$.
For the complementary range $2<q<p\le\bar p$ in dimensions $N\ge2$,
see Song and Zou \cite[Theorem~1.5]{SZ}.

\subsection{Classification of positive solutions}
Every positive solution of \eqref{eq:main} is radially symmetric about
its maximum and strictly decreasing in the radial variable. This follows
from \cite{GNN} and Section~\ref{sec:moment} for $N\ge2$, and from the
first integral for $N=1$. By translation, we may assume that each positive solution attains its maximum at the origin.

\begin{figure}[!htb]
\centering
\begin{tikzpicture}[
  x=1mm,y=1mm,inner sep=1.25pt,outer sep=0pt,font=\small,
  axis/.style={line width=.4pt,->,>=stealth},
  mass/.style={line width=.8pt,line join=round,line cap=round,>=stealth},
  cut/.style={black!75,line width=.48pt,dash pattern=on 2.6pt off 2.1pt},
  guide/.style={black!60,line width=.4pt,dash pattern=on .9pt off 1.5pt},
  pt/.style={circle,fill=black,inner sep=0pt,minimum size=3.55pt},
  hole/.style={circle,draw=black,fill=white,line width=.58pt,
               inner sep=0pt,minimum size=3.7pt}]
% The three panels use independent scales. The plot is schematic.
\foreach \shift in {0,50,100}{
  \begin{scope}[xshift=\shift mm]
    \draw[axis] (0,0) -- (37.2,0) node[right] {$\kappa$};
    \draw[axis] (0,0) -- (0,30.5) node[above] {$M(\kappa)$};
    \node[below left,xshift=-.7pt,yshift=-.7pt] at (0,0) {$0$};
    \draw[cut] (0,13) node[left,black] {$a^2$} -- (36.3,13);
  \end{scope}
}
% (i) Maximum in the open domain. The guide is tangent to the peak.
\draw[guide] (0,24) node[left,black,xshift=-.5pt] {$a_+^2$} -- (35.9,24);
\draw[guide] (12.5,0) node[below,black,yshift=-1.7pt] {$\kappa_*$} -- (12.5,24);
\draw[mass,->] (0,0)
  .. controls (1.5,3) and (2.7,8.8) .. (4.4,13)
  .. controls (6.1,17.2) and (8.5,24) .. (12.5,24)
  .. controls (16.5,24) and (18.9,17.2) .. (21,13)
  .. controls (24.15,6.7) and (28.3,3.1) .. (36.1,2.25);
\node[hole] at (0,0) {};
\foreach \x/\y in {4.4/13,21/13,12.5/24} \node[pt] at (\x,\y) {};
\node at (17.25,-7.5) {\textup{(i)}\enspace $q<\bar p$};
% (ii) The finite left limit is not attained.
\begin{scope}[xshift=50mm]
  \node[left,xshift=-1pt] at (0,24) {$a_{\mathrm c}^2$};
  \draw[mass,->] (0,24)
    .. controls (4.4,21.8) and (7.4,16.8) .. (11.8,13)
    .. controls (18.4,7.3) and (24.8,3.6) .. (36.1,2.25);
  \node[hole] at (0,24) {};
  \node[pt] at (11.8,13) {};
  \node at (17.25,-7.5) {\textup{(ii)}\enspace $q=\bar p$};
\end{scope}
% (iii) The upward arrow indicates divergence as kappa tends to 0.
\begin{scope}[xshift=100mm]
  \draw[mass,<->] (2.15,29.6)
    .. controls (2.65,22.2) and (4.3,16.7) .. (8.25,13)
    .. controls (14.175,7.45) and (21.6,4.05) .. (36.1,2.25);
  \node[pt] at (8.25,13) {};
  \node at (17.25,-7.5) {\textup{(iii)}\enspace $q>\bar p,\ N\ne2$};
\end{scope}
\end{tikzpicture}
\caption{Schematic mass curves in Theorem~\ref{th:count}.
Intersections with the dashed line $M=a^2$ count positive solutions
up to translations. }\label{fig:mass-curves}
\end{figure}
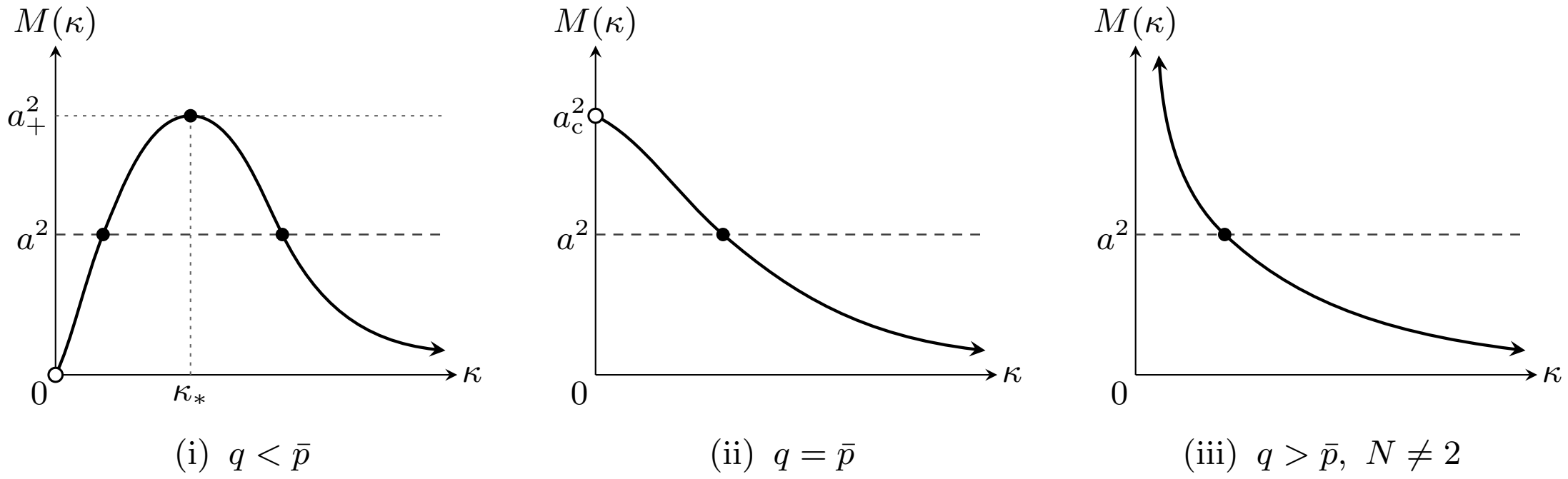

Uniqueness at fixed frequency alone does not determine the number
of turning points of the mass curve. In dimension three, uniqueness
up to translations at fixed frequency may fail for suitable choices
of $\mu$ and $\omega$. For $2<q<4$, this occurs when $p<6$ is
sufficiently close to $6$ \cite{DPG} and when $p=6$ \cite{AIKSW,WWnon}. To overcome these difficulties, we introduce the ratio of the two nonlinear terms in the energy,
\begin{equation}\label{eq:sigma}
 \kappa(u)=\frac{q\norm{u}_p^p}{\mu p\norm{u}_q^q},\qquad
 0\ne u\in H^1(\R^N).
\end{equation}
Each $\kappa>0$ determines a unique centered pair
$(\omega(\kappa),U_\kappa)$ with $\kappa(U_\kappa)=\kappa$
(Proposition~\ref{th:param}). Counting positive solutions at a given mass therefore amounts to counting the roots of
\[
 M(\kappa)=a^2,\qquad M(\kappa):=\mathcal M(U_\kappa)=\norm{U_\kappa}_2^2
\]
(see Figure~\ref{fig:mass-curves}). In the mixed case, $M$ tends to
zero at both ends of the curve. We prove that $M''<0$ at every stationary
point. Thus there is only one maximum, since two distinct maxima would
force a minimum between them. 

Following \cite{Soave}, for $2<p<2^*$ let $w_{N,p}$ denote the unique
positive radial solution in $H^1(\R^N)$ of $-\Delta w+w=w^{p-1}$
(see \cite{baseKwong}). When the lower power is mass-critical
($q=\bar{p}$), the pure-power threshold for $a$ is
$a_{\mc}=\mu^{-N/4}\norm{w_{N,\bar{p}}}_2$.

\begin{theorem}\label{th:count}
As $a$ varies, the centered positive solution pairs $(\omega,u)$ of
\eqref{eq:main} form a regular curve. The ratio $\kappa=\kappa(u)$
is a global $C^1$ coordinate with range $(0,\infty)$, and
$M(\kappa)\to0$ as $\kappa\to\infty$. The number of positive solutions
at a prescribed mass depends on the lower exponent as follows.
\begin{enumerate}[label=\textup{(\roman*)}]
\item Let $q<\bar{p}$. Then $M(0+)=0$. The mass has a unique stationary
point $\kappa_*$, with $M''(\kappa_*)<0$. It increases strictly
on $(0,\kappa_*)$ and decreases strictly on $(\kappa_*,\infty)$.
Set $a_+=\sqrt{M(\kappa_*)}$. Problem \eqref{eq:main} admits exactly
two positive solutions for $0<a<a_+$, exactly one for $a=a_+$ and
none for $a>a_+$.
\item Let $q=\bar{p}$. Then $M'(\kappa)<0$ and $M(0+)=a_{\mc}^2$.
Problem \eqref{eq:main} admits a unique positive solution for
$0<a<a_{\mc}$ and no positive solution for $a\ge a_{\mc}$.
\item Let $q>\bar{p}$ and $N\ne2$. Then $M'(\kappa)<0$ and
$M(0+)=+\infty$. For every $a>0$, problem \eqref{eq:main} admits
a unique positive solution.
\end{enumerate}
\end{theorem}

\Needspace{11\baselineskip}
\subsection{Variational properties of the two branches}
The constrained Morse index and kernel of a solution $u$
are those of the Hessian of $E_\mu|_{S_a}$ at $u$.
We say that $u$ is nondegenerate up to translations if
this kernel is $\operatorname{span}\{\partial_i u:1\le i\le N\}$.
For $q\ge\bar{p}$, every positive solution covered by
Theorem~\ref{th:count} is nondegenerate up to translations, has
positive energy and has constrained Morse index one
(see Section~\ref{sec:decreasing}).

For $q<\bar{p}$ and $0<a<a_+$, let $u^\pm(a)$ be the two centered
solutions, labeled so that
\[
 \kappa(u^+(a))<\kappa_*<\kappa(u^-(a)).
\]
Write $\omega^\pm(a)$ and $E^\pm(a)\coloneqq E_\mu(u^\pm(a))$ for
the corresponding frequencies and energies. To define the mountain-pass
level, let $\Gamma_a$ consist of the continuous paths
$\gamma\colon[0,1]\to S_a$ that start at $u^+(a)$ and end at a
point of energy strictly below $E^+(a)$. Set
\[
 c_{\mathrm{path}}(a)=\inf_{\gamma\in\Gamma_a}\max_{0\le t\le1}E_\mu(\gamma(t)).
\]

\begin{theorem}\label{th:branches}
Let $2<q<\bar{p}<p\le2^*$ and $(\omega_*,u_*)=(\omega(\kappa_*),U_{\kappa_*})$.
\begin{enumerate}[label=\textup{(\roman*)}]
\item For every $0<a<a_+$, both solutions are nondegenerate up to
translations. The state $u^+(a)$ is a strict local minimizer modulo
translations and has constrained Morse index zero. The state
$u^{-}(a)$ has constrained Morse index one and realizes the
mountain-pass level. Their frequencies and energies satisfy
\[
     \omega^+(a)<\omega^-(a),\qquad
     E^+(a)<E^-(a)=c_{\mathrm{path}}(a).
\]
\item As $a\uparrow a_+$, both pairs converge in $\R\times H^1$
to the unique centered pair $(\omega_*,u_*)$ at the maximal mass $a_+^2$.
The constrained Hessian at $u_*$ has Morse index zero and nullity
one modulo translations. In every neighborhood of $u_*$ in
$S_{a_+}$, the energy takes values both above and below $E_\mu(u_*)$.
\end{enumerate}
\end{theorem}

At the common endpoint set $u^\pm(a_+)=u_*$,
$\omega^\pm(a_+)=\omega_*$ and $E^\pm(a_+)=E_\mu(u_*)$.
Section~\ref{sec:order} gives the rates at which
$\omega^--\omega^+$ and $E^--E^+$ vanish as $a\uparrow a_+$.

\subsection{Minimization on the Pohozaev set}
To compare the two critical values in Theorem~\ref{th:branches}
with the Pohozaev levels, consider the mass-preserving dilation
$(s\star u)(x)=e^{Ns/2}u(e^s x)$ and set $\gamma_r=\frac{N(r-2)}{2r}$
for $2\le r\le 2^*$, $r<\infty$. As in \cite{BS,Jeanjean,Soave},
the energy along this dilation defines the fiber map
\[
 \Psi_u^\mu(s)=E_\mu(s\star u)
 =\frac{e^{2s}}{2}\norm{\nabla u}_2^2
 -\frac{\mu e^{q\gamma_q s}}q\norm{u}_q^q
 -\frac{e^{p\gamma_p s}}p\norm{u}_p^p
\]
with first and second derivatives at zero given by
\[
 P_\mu(u)=(\Psi_u^\mu)'(0)=\norm{\nabla u}_2^2-\mu\gamma_q\norm{u}_q^q
                         -\gamma_p\norm{u}_p^p,\qquad
 \Phi(u)=(\Psi_u^\mu)''(0).
\]
Every critical point of $E_\mu|_{S_a}$ lies in the Pohozaev set
$\Pcal_{a,\mu}=\{u\in S_a:P_\mu(u)=0\}$ by \eqref{eq:ids}.
Following \cite[(1.13)]{Soave}, denote its subsets where $\Phi$
is positive, zero and negative by $\Pcal^+_{a,\mu}$,
$\Pcal^0_{a,\mu}$ and $\Pcal^-_{a,\mu}$, respectively. For fixed
$\mu>0$, define
\[
 m^i(a)=\inf_{v\in\Pcal^i_{a,\mu}}E_\mu(v)\quad(i=+,0,-),
 \qquad m_{\mathcal P}(a)=\inf_{v\in\Pcal_{a,\mu}}E_\mu(v),
 \qquad \inf\varnothing=+\infty .
\]
The superscripts $\pm$ in $u^\pm(a)$ and $E^\pm(a)$
label the two solution branches, whereas those in
$\Pcal^\pm_{a,\mu}$ and $m^\pm(a)$ refer to the sign
of $\Phi$. In particular, $u^-(a)$ need not belong to
$\Pcal^-_{a,\mu}$.

For $2<q<\bar p<p<2^*$ and sufficiently small $a$, Soave
\cite[Proposition~1.12(1)]{Soave} identified the mountain-pass level
with the minimum of $E_\mu$ over the radial functions in $\Pcal^-_{a,\mu}$. He also suggested that the mountain-pass solution
minimizes $E_\mu$ on all of $\Pcal^-_{a,\mu}$ \cite[Remark~1.5]{Soave}.
For the same range of exponents and $N\ge3$, Liu and Wu
\cite[Proposition~1.1]{LW} obtained a positive minimizer on
$\Pcal^-_{a,\mu}$ below their extremal parameter.

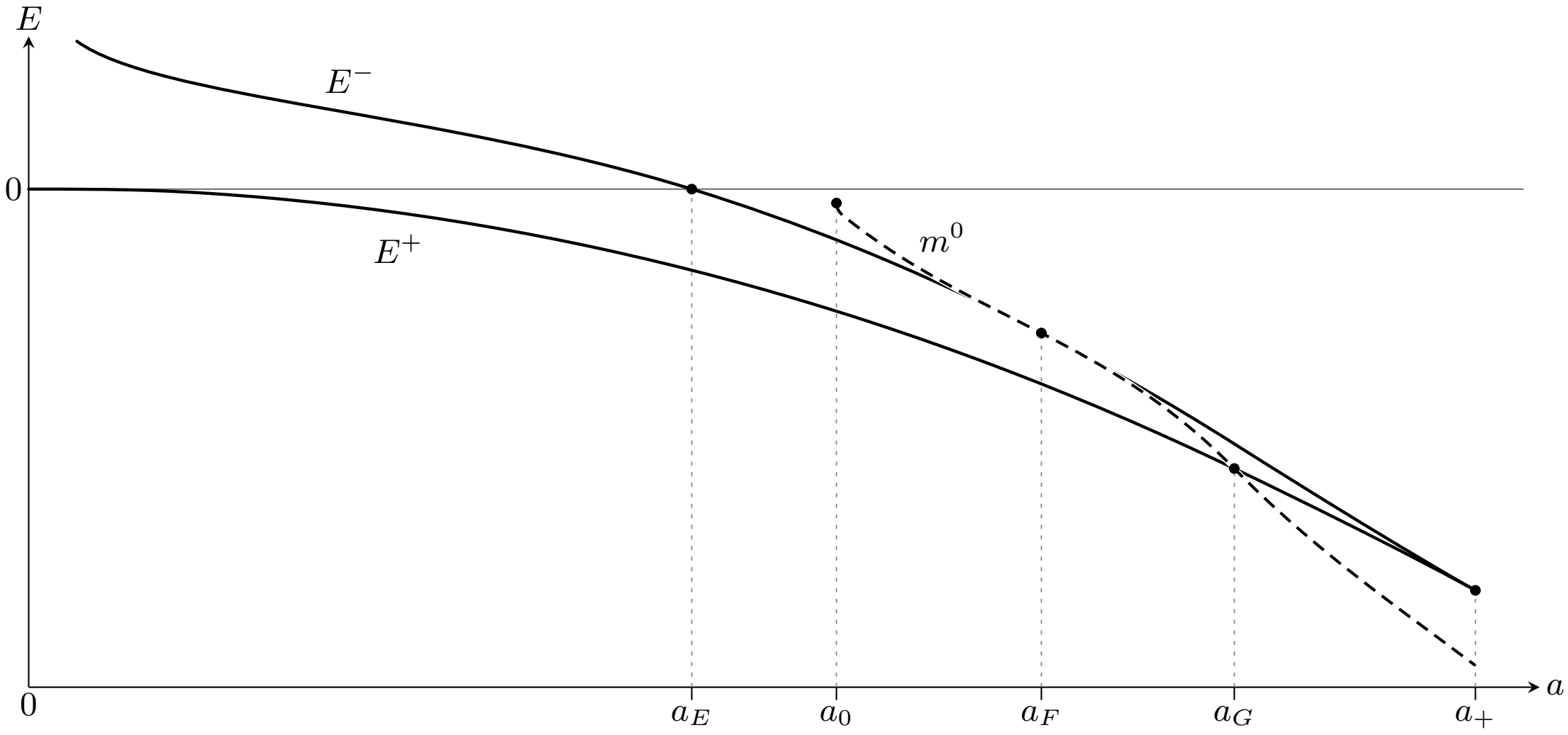
\begin{figure}[!htb]
\centering
% Schematic coordinates. The lower branch is strictly concave for 0<a<a_+.
% Near a_F, the two Bezier paths for E^- and m^0 have
% identical abscissas. Their ordinate differences are d,-d,d,-d
% (m^0 minus E^-, d=1.536), so the difference is d(1-2t)^3.
% At the fold the last two solid paths share a tangent and their
% separation is proportional to (a_+-a)^(3/2).
\begin{tikzpicture}[
  x=.0100\linewidth,y=.0100\linewidth,
  font=\small,inner sep=1.5pt,
  axis/.style={thin,->,>=stealth},
  guide/.style={black!50,line width=.32pt,dash pattern=on 1.1pt off 1.7pt},
  branch/.style={line width=.82pt,line cap=round},
  level/.style={line width=.78pt,dash pattern=on 3.6pt off 2.2pt,
                preaction={draw=white,line width=1.4pt}}]
  \coordinate (E) at (41.25,31);
  \coordinate (O) at (50.25,30.13);
  \coordinate (F) at (63,22.042675);
  \coordinate (G) at (75,13.61);
  \coordinate (M) at (90,6.026);
  \draw[axis] (0,0) -- (94,0) node[right] {$a$};
  \draw[axis] (0,0) -- (0,40.5) node[above] {$E$};
  \draw[black!55,line width=.4pt] (0,31) -- (93,31);
  \node[left] at (0,31) {$0$};
  \node[below] at (0,0) {$0$};
  \foreach \pt/\lab in {E/E,O/0,F/F,G/G,M/+}{
    \draw[guide] (\pt |- 0,0) -- (\pt);
    \draw[thin] (\pt |- 0,0) -- ++(0,-.8) node[below] {$a_{\lab}$};
  }
  \draw[branch] (3,40.2)
    .. controls (8,36.6) and (25.5,35.860392) .. (E)
    .. controls (44.5,29.997062) and (47.75,28.845355) .. (51,27.542683)
    .. controls (59,24.336105) and (67,20.2148) .. (75,15.146)
    .. controls (85,8.81) and (90,6.026) .. (M);
  \draw[branch] (0,31)
    .. controls (2.5,31) and (5,31) .. (7.5,30.9165)
    .. controls (10,30.833) and (12.5,30.666) .. (15,30.442)
    .. controls (35,28.65) and (55,23.21) .. (G)
    .. controls (85,8.81) and (90,6.026) .. (M);
  \draw[level] (O)
    .. controls (50.25,29.6) and (50.7,29.31413) .. (51,29.078683)
    .. controls (59,22.800105) and (67,21.7508) .. (G)
    .. controls (80,8.522) and (85,5.1) .. (90,1.35);
  \foreach \pt in {E,O,F,G,M} \fill (\pt) circle[radius=1.42pt];
  \node[above] at (20,36.6) {$E^-$};
  \node[below] at (23,28.6) {$E^+$};
  \node[right] at (55,28.0) {$m^0$};
\end{tikzpicture}
\caption{Schematic mass--energy diagram for Theorem~\ref{th:levels}.
The horizontal axis shows $a=\norm{u}_2=\sqrt{\mathcal M(u)}$
for $0<a\le a_+$. The solid curves $E^\pm$
meet at $a_+$. The dashed curve $m^0$ crosses $E^-$ with cubic
contact at $a_F$ and $E^+$ transversely at $a_G$.}
\label{fig:mass-energy}
\end{figure}

Figure~\ref{fig:mass-energy} shows how the energy levels change with the mass.
The mountain-pass energy vanishes at $a_E$. At $a_0$ the first degenerate
fiber appears, and both solutions still minimize on their respective parts
of the Pohozaev set. At $a_F$ the mountain-pass level still equals $m^-$,
although the infimum $m^-$ is no longer attained on the negative part.
For $a_F<a<a_+$, the levels satisfy
$c_{\mathrm{path}}(a)=E^-(a)>m^-(a)=m^0(a)$.
The lower-energy solution continues to minimize on the full Pohozaev set
up to and including $a_G$.

\begin{theorem}\label{th:levels}
Let $2<q<\bar p<p\le 2^*$. There exist four further thresholds
$a_E$, $a_0$, $a_F$ and $a_G$ such that
\begin{equation}\label{eq:five}
                 0<a_E<a_0<a_F<a_G<a_+
\end{equation}
and the following assertions hold.
\begin{enumerate}[label=\textup{(\roman*)}]
\item For all $a>0$, $m_{\mathcal P}(a)=m^+(a)$ and
\begin{equation}\label{eq:rays}
 \begin{aligned}
 m^-(a)\le0 &\iff a\ge a_E, &\quad m^0(a)<+\infty &\iff a\ge a_0,\\
 m^-(a)=m^0(a)&\iff a\ge a_F, & m^+(a)=m^0(a)&\iff a\ge a_G.
 \end{aligned}
\end{equation}
Thus $m_{\mathcal P}(a)=m^+(a)=m^-(a)=m^0(a)<0$ if and only if $a\ge a_G$.
\item For $0<a\le a_+$,
\begin{equation}\label{eq:levelmin}
 m^\pm(a)=\min\{E^\pm(a),m^0(a)\}.
\end{equation}
On $[a_0,a_+]$, the signs of $E^--m^0$ and $E^+-m^0$ are those of
$a-a_F$ and $a-a_G$, respectively. For some $C_F,C_G>0$,
\begin{equation}\label{eq:contacts}
 \begin{aligned}
 E^-(a)-m^0(a)&\sim C_F(a-a_F)^3 &&\text{as }a\to a_F,\\
 E^+(a)-m^0(a)&\sim C_G(a-a_G)   &&\text{as }a\to a_G .
 \end{aligned}
\end{equation}
\item The set $\Pcal^0_{a,\mu}$ is nonempty exactly for $a\ge a_0$.
In this range $m^0(a)$ is negative and attained. For $a_0\le a\le a_+$,
the minimizer is unique up to sign and translation. Its positive centered
representative $v_{F,a}$ solves \eqref{eq:main} exactly at $a=a_F$,
where it equals $u^-(a_F)$.
For every $a>a_+$, only profiles in $\Pcal^0_{a,\mu}$ attain the full
minimum, and the infimum on each open part is unattained.
Table~\ref{tab:attain} lists the minimizers. Whether the minimizer on
$\Pcal^0_{a,\mu}$ is unique up to sign and translation for arbitrarily
large masses remains open.
\end{enumerate}
\end{theorem}

\Needspace{21\baselineskip}

\begin{table}[!htb]
\caption{Minimizers of $E_\mu$ up to sign and translation for
all $a>0$. A dash denotes an unattained infimum.}\label{tab:attain}
\centering
\renewcommand{\arraystretch}{1.18}
\begin{tabular}{@{}lccc@{}}
\toprule
Range of $a$ & $\Pcal^+_{a,\mu}$ & $\Pcal^-_{a,\mu}$ & $\Pcal_{a,\mu}$\\
\midrule
$0<a<a_F$     & $u^+(a)$ & $u^{-}(a)$ & $u^+(a)$\\
$a_F\le a<a_G$ & $u^+(a)$ & --- & $u^+(a)$\\
$a=a_G$       & $u^+(a)$ & --- & $u^+(a),\,v_{F,a}$\\
$a_G<a\le a_+$ & --- & --- & $v_{F,a}$\\
$a>a_+$ & --- & --- & $\{v\in\Pcal^0_{a,\mu}:E_\mu(v)=m^0(a)\}$\\
\bottomrule
\end{tabular}
\end{table}

All five thresholds in \eqref{eq:five} can be recovered from $M$
and the exponents alone. Proposition~\ref{prop:recover} gives the
integral criterion \eqref{eq:areaonly} for $a_G$.

\begin{remark}\label{rem:fiber-hessian}
Degeneracy of the fiber map and degeneracy of the constrained
Hessian occur at different thresholds.
The fiber through $u^-(a)$ is degenerate only at $a_F>a_0$.
At $a=a_F$ the constrained Hessian is nondegenerate modulo translations.
At $a_+$ the fiber curvature is positive, although the constrained Hessian
has a nontrivial radial kernel. For $a_F<a<a_+$ both solutions lie in
$\Pcal^+_{a,\mu}$, yet their constrained Morse indices are zero and one.
\end{remark}

\subsection{Real normalized ground states}
We use the real-valued analogue of Soave's definition
\cite[Definition~1]{Soave}. A \emph{real normalized ground state} is a
critical point of $E_\mu|_{S_a}$ with least energy among all real
constrained critical points, including sign-changing ones.
As Liu et al.~noted \cite[discussion after Corollary~4.5]{LLSZ},
comparing positive solutions alone does not rule out a sign-changing
solution of lower energy.

Every constrained critical point belongs to $\Pcal_{a,\mu}$, so
Table~\ref{tab:attain} identifies $u^+(a)$ as a ground state for
$0<a\le a_G$. At $a_G$ the other minimizer $v_{F,a_G}$ does not solve
\eqref{eq:main}. For $a_G<a<a_+$ there are still two positive solutions, but
\[
 m_{\mathcal P}(a)=m^+(a)=m^-(a)=m^0(a)<E^+(a)<E^-(a).
\]
At $a_+$ only the last inequality becomes an equality. We therefore
compare $E^+(a)$ directly with the energies of sign-changing solutions.

\begin{theorem}[Uniqueness of real normalized ground states]\label{th:realgs}
Let $2<q<\bar p<p\le 2^*$. For every $0<a\le a_+$, the set of
real normalized ground states is
\[
 \big\{\pm u^+(a)(\cdot-z):z\in\R^N\big\},
 \qquad u^+(a_+)=u_* .
\]
Moreover, if $N\ge2$, there is a constant $\eta>0$, depending only
on $N,\mu,p,q$, such that for every $a\in[a_G,a_+]$ and every
sign-changing critical point $w$ of $E_\mu|_{S_a}$,
\[
                     E_\mu(w)\ge E^+(a)+\eta .
\]
\end{theorem}

\begin{remark}\label{rem:real-ground-states}
At $a=a_+$, the real ground state $u_*$ is unique up to sign and translation.
It has constrained Morse index zero but is not a local minimizer on
$S_{a_+}$ (Theorem~\ref{th:branches}\textup{(ii)}).
\end{remark}

\subsection{Behavior near the critical exponents}
At fixed mass, Soave \cite[Theorem~1.8]{Soave} studied ground states
as $q\uparrow\bar p$ for $p<2^*$ and $a<a_{\mc}$. Qi and Zou
\cite[Theorems~1.2 and~1.4]{QZ} studied mountain-pass solutions as
$q\to\bar p$ for $N\ge2$ and $\mu=1$, including the case $p=2^*$.
For the corresponding limits, see Corollary~\ref{cor:above}.
In the following theorem, we indicate dependence only on the exponent
that varies.
\begin{theorem}\label{th:critical}
Let $N\ge1$ and $\mu>0$.
\begin{enumerate}[label=\textup{(\roman*)}]
\item Fix $\bar{p}<p\le2^*$ with $p<\infty$. As $q\uparrow\bar{p}$, we have
\begin{equation}\label{eq:qfold}
 \kappa_*(q)\sim \frac{(\bar{p}-2)(\bar{p}-q)}{(p-2)(p-\bar{p})},\qquad
 \log\frac{a_+^2(q)}{a_{\mc}^2}
 =\frac{N(\bar{p}-q)}{2(p-q)}\log(\bar{p}-q)+O(\bar{p}-q).
\end{equation}
Moreover, $a_+(q)$ increases strictly in a left neighborhood of
$\bar{p}$ and tends to $a_{\mc}$ from below. Thus, for $q<\bar{p}$
sufficiently close to $\bar{p}$, \eqref{eq:main} has no positive
solution for $a\ge a_{\mc}$.
\item Let $N\ge3$ and fix $2<q<\bar p$. The five thresholds in
\eqref{eq:five} admit real analytic extensions in $p$ across $2^*$.
As $p\uparrow2^*$ the centered pairs $(\omega^\pm(p,a),u^\pm(p,a))$
converge in $\R\times H^1(\R^N)$ to the corresponding pairs at $2^*$,
uniformly for $a$ in compact subintervals of $(0,a_+(2^*))$.
\end{enumerate}
\end{theorem}

Interestingly, the frequencies of the two positive solutions
need not lie on opposite sides of the frequency at maximal mass.
Indeed, for $N=3$ and $2<q<\frac{10}{3}$, fixing $a>0$ sufficiently
small, we have
\[
 \omega^+(p,a)<\omega^-(p,a)<\omega_*(p)
\]
for $p<6$ sufficiently close to $6$
(see \eqref{eq:sameside}).

The five thresholds approach a common limit as one of the
exponents approaches the mass-critical exponent with the
other fixed. A natural question is how fast these thresholds
approach one another. The following theorem shows that their
separation occurs at three different scales and that the
relative position of $a_G$ between $a_F$ and $a_+$ is
asymptotically independent of the dimension and the
nonlinear coefficients. Set
\[
 \tau=(1-\frac{N(q-2)}4)(\frac{N(p-2)}4-1),\quad
 (g_1,g_2,g_3)=\left(\log\frac{a_0}{a_E},\log\frac{a_F}{a_0},
                       \log\frac{a_+}{a_F}\right).
\]
\begin{theorem}\label{th:scales}
Fix $N\ge1$ and $\mu>0$. In the mixed case consider any of the limits
\[
 q\uparrow\bar p\ \text{with }p\text{ fixed},\qquad
 p\downarrow\bar p\ \text{with }q\text{ fixed},\qquad
 (q,p)\to(\bar p,\bar p).
\]
In the joint limit, the two exponents may approach criticality at
arbitrary relative rates. In all three cases, $g_j\asymp\tau^j$ for $j=1,2,3$, and
\begin{equation}\label{eq:eight}
 \frac{a_G-a_F}{a_+-a_F}
 =\frac89-\frac8{81}\frac{g_3}{g_2}+O(\tau^2).
\end{equation}
The same expansion holds for the corresponding ratio of mass differences
$(a_G^2-a_F^2)/(a_+^2-a_F^2)$. In particular, $(a_G-a_F)/(a_+-a_G)$ tends to eight from below.

For fixed $p$, each of the five thresholds tends to $a_{\mc}$
as $q\uparrow\bar p$ and is strictly increasing in $q$ near $\bar p$.
For fixed $q$, each tends to $\norm{w_{N,\bar p}}_2$ as $p\downarrow\bar p$
and is strictly decreasing in $p$ near $\bar p$.
When both exponents tend to $\bar p$, $g_1g_3/g_2^2\to1$.
If in addition $\zeta=(\bar p-q)/(p-q)\to z\in[0,1]$, then each
threshold tends to
\[
 \norm{w_{N,\bar p}}_2
 \left[z^z\left(\frac{1-z}{\mu}\right)^{1-z}\right]^{N/4},
\]
with endpoint values understood by continuity.
\end{theorem}

\subsection{Outline of the proofs}

In Sections~\ref{sec:moment}--\ref{sec:global}, we establish
that $\kappa$ is a global parameter for the positive solutions.
The key ingredients are the two-moment estimate on the mass
tangent space (Proposition~\ref{th:moment}), compactness at fixed
ratio and uniqueness near the lower pure-power profile.
For $q\ge\bar p$, constrained nondegeneracy and the endpoint
limits yield $M'(\kappa)<0$, proving
Theorem~\ref{th:count}\textup{(ii)--(iii)}
in Section~\ref{sec:decreasing}.
For $q>\bar p$ and $N\ge3$, this argument also relies on
the moment comparison in Appendices~\ref{momcom}
and~\ref{cert}.

In the mixed case, the frequency is a local parameter at
each stationary point of the mass curve. For $N\ge2$, we
adapt the radial primitive introduced by
\cite[Lemma~2.3]{Luo} for nonlinearities of opposite signs
to prove that $M_{\omega\omega}<0$ at every such point
(Sections~\ref{sec:primitive}--\ref{sec:curvature}).
For related results on competing nonlinearities, see also \cite{LRN}.
Together with the one-dimensional result of Kfoury et al.\
\cite{KLT} and the endpoint limits of the mass curve,
this yields the uniqueness of the turning point and completes
the proof of Theorem~\ref{th:count}\textup{(i)}
in Section~\ref{sec:count}.

Sections~\ref{sec:geo}--\ref{sec:path} are devoted to
the proof of Theorem~\ref{th:branches}.
We first determine the constrained Morse indices and
compare the energies of the two branches.
Since both solutions may belong to $\Pcal^+_{a,\mu}$,
we use the $L^p$-norm to construct a mountain-pass path
and establish a matching lower bound for the mountain-pass
level.

In Sections~\ref{sec:shape}--\ref{sec:levels}, we prove
Theorem~\ref{th:levels} by deriving a lower bound
for the energy on the Pohozaev set and relating its
derivative to the mass curve.
A relaxed maximization problem extends the comparison
to $a>a_+$.
In Section~\ref{sec:nodal}, we prove
Theorem~\ref{th:realgs} by comparing the energy of
$u^+(a)$ with that of sign-changing solutions.
For $N\ge2$, the comparison relies on interpolation
estimates and the Nehari identities for the positive
and negative parts.

Finally, Sections~\ref{sec:transition}
and~\ref{sec:passage} contain the proofs of
Theorem~\ref{th:critical}\textup{(i)} and
\textup{(ii)}, respectively.
In Section~\ref{sec:separation}, we determine the
asymptotic separation of the five thresholds as one
or both powers approach mass criticality, proving
Theorem~\ref{th:scales}.

% ----------------------------------------------------------------------

\section{A sharp estimate on the mass tangent space}\label{sec:moment}
The assumptions in the introduction apply both here and in
Section~\ref{sec:global}. Unless stated otherwise, constants may
depend on $N,\mu,p,q$ and on the compact intervals and auxiliary
exponents under consideration.
\subsection{Normalization and the two scaling exponents}\label{sec:norm}
Let $H^1_{\rad}$ denote the radial subspace of $H^1(\R^N)$. In
dimension one, this is the subspace of even functions.

Every real critical point $u$ of $E_\mu|_{S_a}$ satisfies $P_\mu(u)=0$
by the Pohozaev identity. See the discussion following (1.10) in
\cite{Soave} for $p<2^*$ and in \cite{SoaveCrit} for $p=2^*$.
Combining this relation with the Nehari identity gives
\begin{equation}\label{eq:ids}
 \begin{aligned}
 \norm{\nabla u}_2^2&=\mu\gamma_q\norm{u}_q^q+\gamma_p\norm{u}_p^p,\\
 \omega a^2&=\mu(1-\gamma_q)\norm{u}_q^q+(1-\gamma_p)\norm{u}_p^p>0,\\
 E_\mu(u)+\frac{\omega a^2}{2}&=\frac1N\norm{\nabla u}_2^2 .
 \end{aligned}
\end{equation}
In particular, if $p=2^*$, then $\gamma_p=1$ and
$\omega a^2=\mu(1-\gamma_q)\norm{u}_q^q$.

For $N\ge3$, the potential $\mu |u|^{q-2}+|u|^{p-2}$ belongs to
$L^{N/2}+L^\infty$, as one sees by splitting at $|u|=1$. The Brezis--Kato estimate
\cite{BK} gives $u\in L^s$ for every finite $s\ge2$. For $N=1,2$
this follows directly from Sobolev embedding. Elliptic regularity
then gives boundedness and decay at infinity.
For a positive solution, $\omega>0$, so comparison on an exterior
domain gives exponential decay. Radial symmetry and the
radial equation then yield smoothness of the profile and
exponential decay of its first derivatives.

To normalize the frequency to one, set
\[
 u(x)=(\omega t)^{1/(p-2)}v(\sqrt\omega\,x),\qquad
 \frac{t^{q-2}}{(1-t)^{p-2}}=\frac{\omega^{p-q}}{\mu^{p-2}} .
\]
The left-hand side of the second identity has positive derivative
and increases from zero to infinity on $(0,1)$. Thus each $\omega>0$
determines a unique $t\in(0,1)$, with $\dd\omega/\dd t>0$.
The differential equation in \eqref{eq:main} becomes
\begin{equation}\label{eq:v}
 -\Delta v+v=(1-t)v^{q-1}+t v^{p-1}.
\end{equation}
A change of variables in $\mathcal M(u)$ and \eqref{eq:sigma} gives
\begin{equation}\label{eq:mass}
 \mathcal M(u)=\mu^{-\beta_0}t^{\alpha_0}(1-t)^{\beta_0}\norm{v}_2^2,\qquad
 \kappa(u)=\frac{qt\norm{v}_p^p}{p(1-t)\norm{v}_q^q},
\end{equation}
where $\alpha_0=N(\bar{p}-q)/(2(p-q))$ and $\beta_0=N/2-\alpha_0$.
At a fixed frequency, every solution has the same prefactor in the
formula for $\mathcal M(u)$.

At $t=0$ the positive radial solution is $w_{N,q}$. At $t=1$ the
corresponding solution is $w_{N,p}$ if $p<2^*$. If $p=2^*$, the Pohozaev identity rules out
nontrivial $H^1$ solutions at $t=1$. For $2<p<2^*$, the positive solution of the pure-power equation
with coefficient one has mass
$\omega^{2/(p-2)-N/2}\norm{w_{N,p}}_2^2$ at frequency $\omega$.
In the mixed case, the
corresponding exponents for $q$ and $p$ have opposite signs.

\lead{Dependence on the coefficient.}
Suppose $v$ solves the equation with lower-power coefficient one. For
$b=\mu^{1/(p-q)}$, the profile $u(x)=b\,v(b^{(p-2)/2}x)$ solves the
equation with lower-power coefficient $\mu$ and frequency scaled by
$b^{p-2}$. This scaling preserves $\kappa$ and commutes with the
mass-preserving dilation. It multiplies the $L^2$-norm by
$\mu^{-\beta_0/2}$ and each term in the energy by $b^{p(1-\gamma_p)}$.
Consequently, in the mixed case the thresholds in \eqref{eq:five}
and the corresponding coefficients at fixed mass $m=a^2$ satisfy
\begin{equation}\label{eq:coeff}
 a_i(\mu)=\mu^{-\beta_0/2}a_i(1),\qquad
 \mu_i(m)=\left(\frac{a_i(1)}{\sqrt m}\right)^{2/\beta_0},
 \qquad i\in\{E,0,F,G,+\}.
\end{equation}
Here $a_i(\mu)$ denotes the threshold corresponding to the coefficient $\mu$, and
$a_i(\mu_i(m))=\sqrt m$.

\subsection{An estimate in terms of two moments}
Fix a positive solution $u$. Its linearized operator and the associated
bilinear and quadratic forms are
\[
 L=-\Delta+\omega-\mu(q-1)u^{q-2}-(p-1)u^{p-2},\qquad
 Q(H,G)=\langle LH,G\rangle,\quad Q(H)=Q(H,H).
\]
The unconstrained and constrained Morse indices are the indices of $Q$
on $H^1$ and $T_uS_a$, respectively. The radial tangent space to $S_a$ at $u$ is
$T=\{H\in H^1_{\rad}:\int uH\dd x=0\}$. The derivatives of the two nonlinear energy terms define the moments
\[
 \begin{aligned}
 A_q(u)&=\frac{\mu}{q}\norm{u}_q^q,&
 m_q(H)&=A_q'(u)[H]=\mu\int u^{q-1}H\dd x,\\
 A_p(u)&=\frac{1}{p}\norm{u}_p^p,&
 m_p(H)&=A_p'(u)[H]=\int u^{p-1}H\dd x .
 \end{aligned}
\]
Thus $\kappa(u)=A_p(u)/A_q(u)$. For fixed $u$ we write
$M=\mathcal M(u)$ and omit the argument in $\kappa(u),A_q(u)$ and $A_p(u)$.
The coefficient of $m_q(H)^2$ in the next estimate changes sign at $q=\bar{p}$.

\begin{proposition}[A sharp two-moment inequality]\label{th:moment}
Assume that $N\ge1$, $\mu>0$ and $2<q<p\le2^*$ with $p>\bar{p}$. At any
positive radial solution of \eqref{eq:main}, the quadratic form satisfies
\begin{equation}\label{eq:moment}
 Q(H)\ge
 \left(\frac{2}{q\gamma_q}-1\right)\frac{m_q(H)^2}{A_q}
 +\left(\frac{2}{p\gamma_p}-1\right)\frac{m_p(H)^2}{A_p},
 \qquad H\in T.
\end{equation}
Equality holds exactly for multiples of the dilation direction
$D_0u=Nu/2+x\cdot\nabla u$. In particular,
\begin{equation}\label{eq:coerc}
 0\ne H\in T,\quad m_q(H)=m_p(H)=0\quad\Longrightarrow\quad Q(H)>0 .
\end{equation}
If $q\le\bar{p}$, the condition $m_p(H)=0$ alone gives the same strict
inequality on $T\setminus\{0\}$.
\end{proposition}
\begin{proof}
We first bound the logarithmic slope of $u$ and apply the
Brascamp--Lieb inequality separately to the two powers. Imposing
the mass constraint then gives the coefficients in \eqref{eq:moment}.

\lead{Bounds on the logarithmic slope.}
Let $x=\log r$ and $D=\partial_x=r\partial_r$. We use the same notation
for a radial function of $r$ and for the corresponding function of $x$.
Set
\[
 y=-D\log u=-\frac{ru'}{u},\qquad z=Dy.
\]
To prove that $z>0$, consider the radial Pohozaev expression
\[
 P=r^N\left(\frac{(u')^2}{2}+\frac{\mu}{q}u^q+\frac1p u^p
             -\frac{\omega u^2}{2}\right)
      +\frac{N-2}{2}r^{N-1}uu'
\]
which vanishes at the origin and at infinity. By the radial equation,
\[
 DP=r^Nu^2\left[\mu(1-\gamma_q)u^{q-2}+(1-\gamma_p)u^{p-2}-\omega\right].
\]
Since $\gamma_q<1$ and $\gamma_p\le1$, the expression in brackets
decreases strictly, even at $p=2^*$. As $P$ vanishes at both
ends, $DP$ changes sign exactly once, from positive to negative.
Hence $P>0$ for $r>0$, and the radial equation gives
\begin{equation}\label{eq:y}
 \begin{aligned}
 z&=y^2-(N-2)y+r^2\big(\mu u^{q-2}+u^{p-2}-\omega\big)\\
  &=\frac{2P}{r^{N-2}u^2}
    +r^2\left(\frac{\mu(q-2)}q u^{q-2}+\frac{p-2}p u^{p-2}\right)>0 .
 \end{aligned}
\end{equation}
Define
\[
 \rho=r^Nu^2,\qquad V=\mu(q-2)u^{q-2}+(p-2)u^{p-2}.
\]
For $N\ge2$ and $p<2^*$, the inequalities $y'>0$ and $(y/r^2)'<0$
in \cite[Lemma~2.3]{SZ} yield $0<z<2y$. The argument below also
covers $p=2^*$. It uses the identity
\[
 D\!\left[\frac{\rho}{r^2}(z-2y)\right]
    =\rho y\left(\frac{2y}{r^2}-V\right).
\]
By \eqref{eq:y} and exponential decay, the expression inside the
derivative tends to zero at both ends. If it had a nonnegative interior
maximum, the identity would give $2y/r^2=V$ there. At that point its second derivative
would equal $\rho y[2(z-2y)/r^2-DV]>0$, since $z-2y\ge0$ and $DV<0$.
This contradiction proves
\begin{equation}\label{eq:zupper}
                   z<2y\qquad(N\ge2,\ r>0).
\end{equation}

\lead{The variance estimate.}
Let $H$ be a smooth, compactly supported radial function and put
$w=H/u$. The variance estimate does not yet require the tangency condition.
For $j=2,q,p$, define the probability measure
\[
 \dd\nu_j(x)=\frac{\om r^Nu(r)^j}{\norm{u}_j^j}\dd x,\qquad
 r=e^x,\quad \om=|\mathbb S^{N-1}|.
\]
For $j=q,p$, the mean of $w$ with respect to $\nu_j$ is $m_j(H)/(jA_j)$.
Since $D^2\log(r^Nu^j)=-jz<0$, the Brascamp--Lieb variance inequality
\cite[Theorem~4.1]{BL} yields
\[
 \int_{\R}\left(w-\frac{m_j(H)}{jA_j}\right)^2\dd\nu_j
 \le\int_{\R}\frac{(Dw)^2}{jz}\dd\nu_j .
\]
One may first apply the inequality on compact intervals, taking the
mean with respect to the conditional measure, and then pass to the limit. The right-hand side is
finite because of \eqref{eq:y} and the bound $Dw=O(r^2)$ at the origin.
Since $\om\rho V\dd x=q(q-2)A_q\dd\nu_q+p(p-2)A_p\dd\nu_p$,
we can apply the variance estimate to each of the two potential terms
in the ground-state transform. Using \eqref{eq:y} then gives
\begin{equation}\label{eq:prebl}
 \begin{aligned}
 Q(H)&=\om\int_{\R}\rho\left(\frac{(Dw)^2}{r^2}-Vw^2\right)\dd x\\
 &\ge 2\om\int_{\R}\frac{P}{z}(Dw)^2\dd x
 -\frac{q-2}{q}\frac{m_q(H)^2}{A_q}
 -\frac{p-2}{p}\frac{m_p(H)^2}{A_p}.
 \end{aligned}
\end{equation}
\lead{Use of the mass constraint.}
For $j=q,p$, let
\[
 \mathcal J_j(r)=\frac{\int_{B_r}u^j\dd\xi}{\norm{u}_j^j}
                  -\frac{\int_{B_r}u^2\dd\xi}{\norm{u}_2^2},
 \qquad B_r=\{\xi\in\R^N:|\xi|<r\}.
\]
In the variable $x=\log r$, this definition gives $\dd\mathcal J_j=\dd\nu_j-\dd\nu_2$.
Since $u^{j-2}$ is strictly decreasing, $\mathcal J_j$ is positive
for $r>0$ and vanishes at both ends. Integrating the identity for
$DP$ and using \eqref{eq:ids} gives
\[
 \om P=q(1-\gamma_q)A_q\mathcal J_q+p(1-\gamma_p)A_p\mathcal J_p .
\]
For $H\in T$, tangency gives $\int_{\R}w\dd\nu_2=0$. Integration
by parts now yields
\[
 -\int_{\R}\mathcal J_j Dw\dd x=\frac{m_j(H)}{jA_j},\qquad
 \int_{\R}z\mathcal J_j\dd x
 =\int_{\R}y\dd\nu_2-\int_{\R}y\dd\nu_j=\frac N2-\frac Nj=\gamma_j .
\]
The second identity uses $D(r^Nu^j)=(N-jy)r^Nu^j$. The boundary
term at the origin vanishes since $y=O(r^2)$. At infinity, the
monotonicity of $y$ gives
\[
 0\le y(x)\mathcal J_j(e^x)\le\int_x^\infty y\dd\nu_2
 =\frac{\om}{2M}\left(\rho(x)+N\int_x^\infty\rho(\xi)\dd\xi\right)
 \longrightarrow0 .
\]
By the Cauchy--Schwarz inequality,
\[
 \int_{\R}\frac{\mathcal J_j}{z}(Dw)^2\dd x
 \ge\frac1{\gamma_j}\left(\frac{m_j(H)}{jA_j}\right)^2 .
\]
Substituting the expression for $P$ into \eqref{eq:prebl} and applying
this estimate for $j=q,p$ gives \eqref{eq:moment}, since
\[
 \frac{2(1-\gamma_j)}{j\gamma_j}-\frac{j-2}{j}
 =\frac{2}{j\gamma_j}-1 .
\]

\lead{Equality and strict positivity.}
The Cauchy--Schwarz remainders bound the difference between the
left- and right-hand sides of \eqref{eq:moment} from below by
\begin{equation}\label{eq:remainder}
 \begin{aligned}
 &2q(1-\gamma_q)A_q\int_{\R}\frac{\mathcal J_q}{z}
   \left(Dw+\frac{m_q(H)}{q\gamma_q A_q}z\right)^2\dd x\\
 &\quad+2p(1-\gamma_p)A_p\int_{\R}\frac{\mathcal J_p}{z}
   \left(Dw+\frac{m_p(H)}{p\gamma_p A_p}z\right)^2\dd x .
 \end{aligned}
\end{equation}
For $p=2^*$, the second term vanishes, while the
coefficient of $m_p(H)^2/A_p$ in \eqref{eq:moment} is still $2/p-1$.

For a general $H\in T$, approximate $H$ in $H^1$ by smooth, compactly
supported radial functions. To enforce tangency, subtract a suitable
multiple of a fixed radial test function whose inner product
with $u$ is nonzero. The moments converge, as do the derivatives $Dw$ in
$L^2_{\mathrm{loc}}(\R)$. Passing to the limit on compact intervals and
then exhausting $\R$ yields the lower bound \eqref{eq:remainder}.

If equality holds, the $q$-term in the remainder vanishes. Since
$(1-\gamma_q)\mathcal J_q>0$, it follows that $Dw$ is a multiple of
$z=Dy$ and hence $w$ is affine in $y$. The identity
$\int_{\R}y\dd\nu_2=N/2$ and tangency now give $H\in\R D_0u$.
Conversely, differentiation along the mass-preserving dilation gives
$m_q(D_0u)=q\gamma_q A_q$, $m_p(D_0u)=p\gamma_p A_p$ and
\[
 Q(D_0u)=q\gamma_q(2-q\gamma_q)A_q+p\gamma_p(2-p\gamma_p)A_p.
\]
Thus $D_0u$ gives equality. If both moments vanish, the right-hand side
of \eqref{eq:moment} is zero. For $q\le\bar{p}$, it is nonnegative whenever
$m_p(H)=0$. In either case equality is possible only for $H=0$,
because $m_p(D_0u)=p\gamma_p A_p>0$.
\end{proof}

\subsection{Compactness at a prescribed ratio}\label{sec:critical}
Fix $N,q,\mu$ and let $p$ vary in $(\max\{q,\bar{p}\},2^*]\cap\R$.
The next lemma bounds both nonlinear potentials by multiples of $r^{-2}$.
In the mixed case, when $p$ is close to the finite Sobolev exponent,
these bounds give an integrable majorant for $u^2+u^q$ that is
uniform in the frequency.

\begin{lemma}[Pointwise bounds]\label{lem:envelope}
Let $N\ge1$, $\mu>0$ and $2<q<p\le2^*$ with $p>\bar{p}$. Assume that $u$ is a
positive radial solution of \eqref{eq:main}. Then, for $r>0$,
\begin{equation}\label{eq:envelope}
 \mu r^2u(r)^{q-2}\le\frac{4q}{(q-2)^2},\qquad
 r^2u(r)^{p-2}\le\frac{4p}{(p-2)^2}.
\end{equation}
If $N\ge3$ and $q<\bar{p}$, there is a $p_0=p_0(N,q)\in(\bar{p},2^*)$
such that a single integrable function, depending only on $N,q,\mu$,
bounds $u^2+u^q$ for every $p\in[p_0,2^*]$ and every such solution, uniformly in the frequency.
\end{lemma}
\begin{proof}
Integrating \eqref{eq:y} from $-\infty$ to $\log r$ and using the
monotonicity of $u$, we obtain
\[
 y(r)\ge\frac{\mu(q-2)}{2q}r^2u(r)^{q-2}
        +\frac{p-2}{2p}r^2u(r)^{p-2}.
\]
For $j=q,p$, the function $r^2u(r)^{j-2}$ vanishes at both ends.
At each maximum point, $y=2/(j-2)$. Applying the preceding estimate
at each of these points gives \eqref{eq:envelope}.

Now assume $N\ge3$ and $q<\bar{p}$. Choose $\bar{p}<p_0<2^*$ close enough to
$2^*$ that $2q/(p_0-2)<N$. For $p_0\le p\le 2^*$, the upper-power
bound gives $u(r)\le C r^{-2/(p_0-2)}$ on $r\le1$, while the
lower-power bound gives $u(r)\le C r^{-2/(q-2)}$ on $r\ge1$.
The first bound controls $u^q$ near the origin and the second controls
$u^2$ at infinity, since $2/(q-2)>N/2$. Together they give the
claimed majorant.
\end{proof}

The next proposition distinguishes three cases according to the peak
height $u(0)$.
\begin{proposition}[Peak height and compactness]\label{prop:height}
Fix $N\ge1$, $\mu>0$ and $2<q<2^*$. Suppose $p_n\to p_\infty$ with
$p_n,p_\infty\in(\max\{q,\bar{p}\},2^*]\cap\R$. Let $u_n$ be centered
positive solutions with peak heights $H_n=u_n(0)$, frequencies
$\omega_n$, masses $M_n=\mathcal M(u_n)$ and ratios $\kappa_n=\kappa(u_n)$
computed at $p=p_n$. Let $(v_n,t_n)$ be the corresponding normalized
pairs in \eqref{eq:v}.
\begin{enumerate}[label=\textup{(\roman*)}]
\item If $H_n\to0$, then $\kappa_n,\omega_n,t_n\to0$ and $v_n\to w_{N,q}$
strongly in $H^1$. Furthermore,
\[
 M_n\to\begin{cases}
 0&q<\bar{p},\\ a_{\mc}^2&q=\bar{p},\\ +\infty&q>\bar{p} .
 \end{cases}
\]
\item If the peak heights stay in a compact subinterval of $(0,\infty)$,
a subsequence of $(\omega_n,u_n)$ converges strongly in
$(0,\infty)\times H^1$ to a positive solution pair at $p_{\infty}$.
Along this subsequence, the ratios and both nonlinear integrals
converge to the corresponding values for the limiting profile.
\item If $H_n\to\infty$, then $M_n\to0$ and $\kappa_n\to\infty$. Let
$w_n(\zeta)=H_n^{-1}u_n(H_n^{-(p_n-2)/2}\zeta)$. If
$p_{\infty}<2^*$, then $\omega_n\to\infty$, $t_n\to1$ and
$v_n\to w_{N,p_{\infty}}$ strongly in $H^1$. If $p_{\infty}=2^*$, then
$\norm{u_n}_q^q\to0$ and
\[
 w_n(\zeta)\longrightarrow
 W_*(\zeta)=\left(1+\frac{|\zeta|^2}{N(N-2)}\right)^{-(N-2)/2}
 \quad\text{in } C^2_{\mathrm{loc}}(\R^N).
\]
Moreover, if $p_n=2^*$ for every $n$, the convergence also holds in the gradient
norm and in $L^{2^*}$.
\end{enumerate}
Consequently, if the ratios stay in a compact subinterval of
$(0,\infty)$, the pairs $(\omega_n,u_n)$ are relatively compact in
$(0,\infty)\times H^1$, even as $p_n$ varies in the stated range.
\end{proposition}
\begin{proof}
Since $u_n\le H_n$, the second identity in \eqref{eq:ids} gives
\begin{equation}\label{eq:peakbound}
 0<\omega_n\le
 \mu(1-\gamma_q)H_n^{q-2}+(1-\gamma_{p_n})H_n^{p_n-2}.
\end{equation}
\lead{A peak bounded away from zero and infinity.}
We first prove~\textup{(ii)}. By \eqref{eq:peakbound} and interior elliptic
estimates, a subsequence satisfies $\omega_n\to\omega\ge0$ and
$u_n\to u$ in $C^2_{\mathrm{loc}}$. Since $u(0)>0$, the strong maximum principle
gives $u>0$. To exclude $\omega=0$, we apply the nonexistence theorem
of Jeanjean, Zhang and Zhong \cite[Theorem~2.5]{JZZ} to
$g(s)=\mu s^{q-1}+s^{p_\infty-1}$. Indeed,
$g(s)/s^{q-1}\to\mu>0$ as $s\downarrow0$ and, when $N\ge3$,
$q<2^*$ and $sg(s)\le2^*\int_0^s g(t)\dd t$. The same theorem rules out
positive radial solutions at zero frequency for $g(s)=s^{j-1}$, $2<j<2^*$.

Since $\omega>0$, \eqref{eq:envelope} gives
$(-\Delta+\omega/4)u_n\le0$ outside a fixed ball for all large $n$.
Comparison with a decaying exponential yields $u_n(r)\le C e^{-c(r-R)}$
for $r\ge R$, with $C,c,R>0$ independent of $n$. The integrals of $u_n^2$, $u_n^q$ and $u_n^{p_n}$ therefore
converge by dominated convergence.
The Nehari identity bounds $(u_n)$ in $H^1$, and local convergence
identifies its weak limit as $u$. The Nehari identity for $u$ then gives
convergence of the gradient norms, hence strong convergence in $H^1$.

\lead{Vanishing heights.}
Assume now that $H_n\to0$. Then $\kappa_n\le qH_n^{p_n-q}/(p_n\mu)\to0$ and
$\omega_n,t_n\to0$ by \eqref{eq:peakbound}. To rescale by the peak height, set
\[
 U_n(x)=H_n^{-1}u_n\left(\frac{x}{\sqrt\mu\,H_n^{(q-2)/2}}\right),
 \qquad b_n=\frac{\omega_n}{\mu H_n^{q-2}} .
\]
Then $U_n(0)=1$, $b_n$ is bounded by \eqref{eq:peakbound} and
\[
 -\Delta U_n+b_nU_n=U_n^{q-1}+\frac{H_n^{p_n-q}}{\mu}U_n^{p_n-1}.
\]
Consider any subsequence on which $b_n\to b\ge0$. Interior elliptic
estimates give a further subsequence such that $U_n\to U$ in $C^2_{\mathrm{loc}}$,
where $-\Delta U+bU=U^{q-1}$ and $U(0)=1$. The bounds in
\eqref{eq:envelope} retain their form under this rescaling when written
with the rescaled coefficients. Thus the argument in~\textup{(ii)} gives $b>0$ and
strong convergence in $H^1$. The normalization in Section~\ref{sec:norm} gives
\[
 v_n(x)=[b_n(1-t_n)]^{-1/(q-2)}U_n(x/\sqrt{b_n})
 \longrightarrow b^{-1/(q-2)}U(x/\sqrt b)
 \quad\text{in }H^1 .
\]
By uniqueness, the limit is $w_{N,q}$ and the whole sequence converges.
The three alternatives for $M_n$ now follow from \eqref{eq:mass}.
\lead{Unbounded heights.}
Suppose that $H_n\to\infty$. Set $b_n=\omega_n H_n^{2-p_n}$ and
$\varepsilon_n=\mu H_n^{q-p_n}$. Then $b_n$ is bounded by
\eqref{eq:peakbound} and $\varepsilon_n\to0$. The rescaled profile
$w_n$ in~\textup{(iii)} satisfies
\[
 -\Delta w_n+b_nw_n=\varepsilon_n w_n^{q-1}+w_n^{p_n-1},
 \qquad 0<w_n\le w_n(0)=1.
\]
Moreover, since $p_n>q$, it follows from \eqref{eq:envelope} that
\begin{equation}\label{eq:rescaledpot}
 r^2\big(\varepsilon_n w_n^{q-2}+w_n^{p_n-2}\big)
 \le \frac{4q}{(q-2)^2}+\frac{4p_n}{(p_n-2)^2}
 \le \frac{8q}{(q-2)^2}=:C_0 .
\end{equation}
Suppose first that $p_{\infty}<2^*$. Along any subsequence for which
$b_n\to b\ge0$, the limiting equation is $-\Delta w+bw=w^{p_\infty-1}$,
with $w(0)=1$. Applying the argument in~\textup{(ii)} with
\eqref{eq:rescaledpot} gives $b>0$ and, along a further subsequence,
$w_n\to w$ in $H^1$. Hence $\omega_n=b_nH_n^{p_n-2}\to\infty$, $t_n\to1$ and
\[
 v_n(x)=(b_nt_n)^{-1/(p_n-2)}w_n(x/\sqrt{b_n})
 \longrightarrow b^{-1/(p_{\infty}-2)}w(x/\sqrt b)=w_{N,p_\infty}(x)
 \quad\text{in }H^1 .
\]
Uniqueness gives convergence of the whole sequence.
Since $p_\infty>\bar{p}$, \eqref{eq:mass} gives $M_n\to0$ and
$\kappa_n\to\infty$.

Suppose next that $p_{\infty}=2^*$. Dividing \eqref{eq:peakbound} by
$H_n^{p_n-2}$ and using $\gamma_{p_n}\to1$ gives $b_n\to0$.
Interior elliptic estimates give a subsequential limit that solves the critical
equation and equals one at the origin. Direct substitution and uniqueness
for the radial initial value problem identify the limit as $W_*$.
Thus the whole sequence converges locally.

Fix $(N-2)/2<d<N-2$. The logarithmic slope of $W_*$ tends to $N-2$.
By local $C^1$ convergence, we can choose $R_0$ so that
$-R_0 w_n'(R_0)/w_n(R_0)>d$ for all sufficiently large $n$.
The logarithmic slope increases with $r$ by \eqref{eq:y}. Integrating
from $R_0$ and using $w_n\le1$ inside the ball gives
\begin{equation}\label{eq:power}
 w_n(r)\le C_d(1+r)^{-d},\qquad
 u_n(r)\le C_d H_n^{1-d(p_n-2)/2}r^{-d}.
\end{equation}
In particular, $u_n(r)\to0$ for every $r>0$. If $q<\bar{p}$,
Lemma~\ref{lem:envelope} supplies an integrable majorant, so dominated
convergence yields $M_n,\norm{u_n}_q^q\to0$.

Now assume $q\ge\bar{p}$. Choose $d$ close enough to $N-2$ that $dq>N$ and
$d\ne N/2$. Dominated convergence gives
$\norm{w_n}_q^q\to\norm{W_*}_q^q\in(0,\infty)$, so that
$\norm{u_n}_q^q=H_n^{q-p_n\gamma_{p_n}}\norm{w_n}_q^q\to0$.
To estimate the mass, set $R_n=\sqrt{2C_0/b_n}$. By
\eqref{eq:rescaledpot}, $(-\Delta+b_n/2)w_n\le0$ for $r\ge R_n$.
Comparison with an exponential supersolution equal to $C_dR_n^{-d}$ at $R_n$ gives
\[
 w_n(r)\le C R_n^{-d}\exp\bigl(-\sqrt{b_n/2}\,(r-R_n)\bigr)
 \quad(r\ge R_n).
\]
Set $\ell_d=\max\{0,N/2-d\}<1$. Since $2d\ne N$, \eqref{eq:power} gives
$\int_{B_{R_n}}w_n^2\dd\zeta\le C(1+R_n^{2\ell_d})$.
Integrating the squared exponential estimate outside this ball
bounds the remaining integral by $C R_n^{N-2d}$, since
$\sqrt{b_n}R_n=\sqrt{2C_0}$. Thus $\norm{w_n}_2^2\le C b_n^{-\ell_d}$.
For the rescaled equation, \eqref{eq:ids} and the positive limit of
the lower-power integral give
\[
 b_n\norm{w_n}_2^2\ge(1-\gamma_q)\varepsilon_n\norm{w_n}_q^q
       \ge c\varepsilon_n
\]
for all large $n$. Combining the two estimates gives $b_n^{1-\ell_d}\ge c'\varepsilon_n$
and hence
\[
 M_n=H_n^{2-p_n\gamma_{p_n}}\norm{w_n}_2^2
 \le C H_n^{\,2-p_n\gamma_{p_n}+(p_n-q)\ell_d/(1-\ell_d)}\longrightarrow0 .
\]
To determine the sign of the exponent, let $n\to\infty$ and then
$d\uparrow N-2$. The resulting limit is $2-q$ in dimension three and
$2-2^*$ in higher dimensions. We may therefore fix $d$ sufficiently close to
$N-2$ that the exponent stays negative and bounded away from zero
for all large $n$.

In either case, integration over the unit ball in the rescaled variables gives
\[
 \norm{u_n}_{p_n}^{p_n}\ge H_n^{p_n(1-\gamma_{p_n})}\int_{B_1(0)} w_n^{p_n}\dd\zeta
       \ge c>0 ,
\]
which implies that $\kappa_n\to\infty$. Finally, assume that $p_n=2^*$ for
every $n$. Since $d>(N-2)/2$, \eqref{eq:power} and dominated convergence
give strong convergence of $w_n$ to $W_*$ in $L^{2^*}$. The critical
scaling preserves both the gradient norm and the critical integral,
so \eqref{eq:ids} yields
\[
 \norm{\nabla w_n}_2^2\to\norm{W_*}_{2^*}^{2^*}=\norm{\nabla W_*}_2^2 .
\]
Local $C^1$ convergence and the uniform gradient bound imply
$\nabla w_n\rightharpoonup\nabla W_*$ in $L^2$. Convergence of the norms
then gives strong convergence.
\end{proof}

Proposition~\ref{prop:height} determines the limiting mass at concentration.
At $p=2^*$, the next lemma gives the limiting frequency in the mixed
case. We use it to count solutions at a prescribed frequency and to
compare the two iterated limits in Section~\ref{sec:passage}.
\begin{lemma}[Frequency at the concentrating end]\label{lem:freq}
Assume that $N\ge3$, $\mu>0$, $2<q<\bar{p}$ and $p=2^*$. Consider a sequence of
centered positive solutions such that $u_n(0)\to\infty$. Then $\omega_n\to0$
for $N=3$ and $\omega_n\to\infty$ for $N\ge4$.
\end{lemma}
The proof in Appendix~\ref{app:frequency} uses decay estimates that
depend on the dimension.

% ----------------------------------------------------------------------

\section{A global coordinate for all positive profiles}\label{sec:global}
We first show that the derivative of $(\omega,u)\mapsto\kappa(u)$ is
nonzero on every nonzero tangent vector to the set of centered solutions.
Compactness then reduces the global count to the number of profiles
near the lower-power limit.

\begin{proposition}[Global ratio coordinate]\label{th:param}
Let $N\ge1$, $\mu>0$ and $2<q<p\le2^*$, with $p>\bar{p}$. If $N=2$, assume also $q\le4$.
As $a$ varies, the map
\[
 (\omega,u)\longmapsto\kappa(u)=\frac{A_p(u)}{A_q(u)}
\]
is a $C^1$ diffeomorphism from the set of centered positive solution
pairs of \eqref{eq:main} onto $(0,\infty)$. Its inverse is given by
$s\mapsto(\omega(s),U_s)$, where $\kappa(U_s)=s$. Moreover, the mass
$M(s)=\norm{U_s}_2^2$ and the frequency satisfy
\[
 (M'(s),\omega'(s))\ne(0,0)\qquad\text{for all }s>0 .
\]
\end{proposition}
\begin{proof}
\lead{The local solution curve.}
Replace both nonlinearities by the corresponding powers of the positive
part. The Sobolev and H\"older inequalities then yield a $C^1$ map
from $(0,\infty)\times H^1_{\rad}$ into $H^{-1}_{\rad}$, even when $p=2^*$.
Testing the modified equation with the negative part shows that every
solution is nonnegative. The strong maximum principle then gives strict
positivity for every nontrivial solution.

The potential $\mu(q-1)u^{q-2}+(p-1)u^{p-2}$ is bounded and tends to zero
at infinity. By local Rellich compactness, multiplication by this potential
is compact from $H^1_{\rad}$ to $H^{-1}_{\rad}$. Since $-\Delta+\omega$ is
an isomorphism for $\omega>0$, $L$ is Fredholm of index zero. Allowing the
frequency to vary gives the Fredholm operator $(\ell,v)\mapsto Lv+\ell u$
of index one.

To prove surjectivity, suppose that $\phi$ annihilates the range.
Then $L\phi=0$ and $\int u\phi\dd x=0$. Testing the first
equation with $u$ and $D_0u$, respectively, gives
\[
 (q-2)m_q(\phi)+(p-2)m_p(\phi)=0,\qquad
 (2-q\gamma_q)m_q(\phi)+(2-p\gamma_p)m_p(\phi)=0,
\]
where the second identity uses
\[
 LD_0u=-2\omega u+\mu(2-q\gamma_q)u^{q-1}+(2-p\gamma_p)u^{p-1}.
\]
The determinant is $2(q-p)\ne0$, so $m_q(\phi)=m_p(\phi)=0$.
Since $Q(\phi)=0$, \eqref{eq:coerc} gives $\phi=0$ and hence
surjectivity. By the implicit function theorem, the solution set is
locally a one-dimensional $C^1$ manifold.

\lead{Local invertibility of the ratio.}
Let $(\dot\omega,v)$ be a nonzero tangent vector at $(\omega,u)$.
Dots denote differentiation along the curve in this direction.
In particular, $\dot M=2\int uv\dd x$. Suppose, for a contradiction, that
\[
 0=\dot\kappa=\kappa'(u)[v]
   =\kappa(u)\left(\frac{m_p(v)}{A_p}-\frac{m_q(v)}{A_q}\right).
\]
Set $t_1=\dot\omega/\omega$ and $r_1=\dot M/M$.
Then $A_q$ and $A_p$ have the same logarithmic derivative.
By \eqref{eq:ids}, both $\omega M$ and $\norm{\nabla u}_2^2$ share that derivative.
Differentiating the last identity in \eqref{eq:ids} along the curve
and using $E_\mu'(u)=-\omega u$ gives
\[
 \frac{\dot A_q}{A_q}=\frac{\dot A_p}{A_p}=t_1+r_1,\qquad
 \frac{t_1+r_1}{N}\norm{\nabla u}_2^2=\frac{M\dot\omega}{2}.
\]
Thus $r_1=-Nt_1 E_\mu(u)/\norm{\nabla u}_2^2$. To apply
Proposition~\ref{th:moment}, set $H=2v-r_1u\in T$ to remove the component
normal to the mass sphere. The definitions of the moments and the
identity $Lv=-\dot\omega u$ give
\[
 \begin{aligned}
 m_q(H)&=[2t_1-(q-2)r_1]A_q,\qquad m_p(H)=[2t_1-(p-2)r_1]A_p,\\
 Q(H)&=2r_1t_1\omega M-r_1^2\big(q(q-2)A_q+p(p-2)A_p\big).
 \end{aligned}
\]
Substituting into \eqref{eq:moment} and using
$q-2=2q\gamma_q/N$, $p-2=2p\gamma_p/N$ and
$r_1/N=t_1\big((A_q+A_p)/\norm{\nabla u}_2^2-1/2\big)$ yields
\[
 \begin{aligned}
 0&\le Q(H)-\left(\frac{2}{q\gamma_q}-1\right)\frac{m_q(H)^2}{A_q}
             -\left(\frac{2}{p\gamma_p}-1\right)\frac{m_p(H)^2}{A_p}\\
  &=-8t_1^2\left(\frac{A_q}{q\gamma_q}+\frac{A_p}{p\gamma_p}
                       -\frac{(A_q+A_p)^2}{\norm{\nabla u}_2^2}\right).
 \end{aligned}
\]
The quantity in parentheses equals
\[
 \frac{A_qA_p(p\gamma_p-q\gamma_q)^2}{pq\gamma_q\gamma_p\norm{\nabla u}_2^2}>0 .
\]
Hence $t_1=r_1=0$, so $v\in T$ and $m_q(v)=m_p(v)=Q(v)=0$.
Now \eqref{eq:coerc} forces $v=0$, a contradiction.

\lead{The number of profiles at fixed ratio.}
By Proposition~\ref{prop:height}, the centered pairs whose ratios lie in a
compact subinterval of $(0,\infty)$ form a compact set. Each fiber $\kappa(u)=s$ is
therefore compact and, by local invertibility, discrete, hence finite. Choose disjoint neighborhoods
of its elements on which the ratio has a local inverse. Compactness ensures
that these inverses account for every solution at nearby ratios. If the fiber is empty,
the same argument excludes solutions at nearby ratios. Thus the
number of solutions is locally constant in $s$.

As $\kappa\downarrow0$, Proposition~\ref{prop:height} gives $u(0),t\to0$
and $v\to w_{N,q}$ in $H^1$. At $t=0$ this profile is unique and radially
nondegenerate, with unconstrained Morse index one \cite{baseKwong,baseCGNT}. The implicit
function theorem applied to \eqref{eq:v} with powers of the positive part
gives a locally unique branch of positive solutions for small $t\ge0$.
Along this branch, \eqref{eq:mass} extends the ratio to a $C^1$ function of
$t$ with $\kappa(0)=0$ and
$\partial_t\kappa(0)=q\norm{w_{N,q}}_p^p/(p\norm{w_{N,q}}_q^q)>0$.
Each sufficiently small positive ratio therefore determines exactly one
profile. Local constancy extends this count to all of $(0,\infty)$.

Finally, if $M'(s)=\omega'(s)=0$, then $v=\partial_s U_s$ satisfies
$Lv=0$ and $\int U_s v\dd x=0$ at $u=U_s$. Arguing as in the proof
of surjectivity gives $v=0$, contrary to $\kappa'(U_s)[v]=1$,
which follows by differentiating $\kappa(U_s)=s$.
\end{proof}

By Proposition~\ref{prop:height}, the peak height tends to zero as
$\kappa\downarrow0$ and to infinity as $\kappa\to\infty$. Indeed, heights
in a compact subinterval of $(0,\infty)$ would yield a subsequence
with a finite positive limiting ratio, and parts \textup{(i)} and
\textup{(iii)} exclude the opposite endpoint in each case. This yields the
limiting masses in all three cases of Theorem~\ref{th:count}. Near
$t=0$ the ratio has positive derivative, as does $\omega$ for $t>0$. If $q<\bar{p}$, the mass in \eqref{eq:mass}
is the product of a positive $C^1$ function and $t^{\alpha_0}$, with $\alpha_0>0$.
Hence $M_\kappa>0$ for sufficiently small $\kappa$. In the mixed case,
Proposition~\ref{prop:height} and Lemma~\ref{lem:freq} also give
\[
 \lim_{\kappa\downarrow0}\omega(\kappa)=0,\qquad
 \lim_{\kappa\to\infty}\omega(\kappa)=
 \begin{cases}
   0&N=3,\ p=6,\\
   +\infty&\text{otherwise}.
 \end{cases}
\]
Consequently, in the mixed case with $N=3$ and $p=6$, each positive
frequency below the maximum corresponds to at least two positive
solutions up to translations.

\subsection{The unconstrained and constrained quadratic forms}\label{sec:free}
It suffices to count negative directions in the radial subspace.
For $N\ge2$, the positive radial factor $-u'$ solves the linearized
equation at eigenvalue zero in the first spherical harmonic sector.
The ground-state transform gives nonnegativity in this sector and
simplicity of its radial ground mode. The centrifugal term is strictly
larger in every higher sector. For $N=1$, the odd sector corresponds to the Dirichlet problem on
the half-line, where the same argument applies. Thus translations account for all nonradial
(or odd) zero modes.

The tangent line to the solution curve determines both radial kernels.
At $u=U_\kappa$, the proof of Proposition~\ref{th:param} gives
\[
 \{(\ell,H)\in\R\times H^1_{\rad}:LH+\ell u=0\}
 =\R(\omega_\kappa,\partial_\kappa U_\kappa).
\]
Since $\kappa'(u)[\partial_\kappa U_\kappa]=1$, the radial kernel
of $L$ is nontrivial exactly when $\omega_\kappa=0$. The radial constrained
kernel consists of the vectors $H\in T$ with $LH\in\R u$.
It is therefore trivial if $M_\kappa\ne0$ and equal to
$\R\partial_\kappa U_\kappa$ if $M_\kappa=0$.

\begin{lemma}[The Hessian at a stationary point of the mass curve]\label{lem:stat}
Let $N\ge1$, $\mu>0$ and $2<q<\bar{p}<p\le2^*$. Suppose that
$M_\kappa(\kappa_0)=0$ for some $\kappa_0>0$. At the corresponding
profile, the frequency is a local coordinate, $L$ is invertible on the
radial subspace, and the unconstrained Morse index is one. The constrained form is
nonnegative and its radial kernel is $\R\partial_\omega u$.
\end{lemma}
\begin{proof}
By Proposition~\ref{th:param}, $\omega_\kappa\ne0$. Thus $\omega$
is a local coordinate and the preceding characterization gives
radial invertibility of $L$ and $\ker(Q|_T)=\R\partial_\omega u$,
where $L\partial_\omega u=-u$.

If $T$ contained a negative direction, that direction and
$\partial_\omega u$ would span a nonpositive plane. Its intersection with
$\ker m_p$ would be nontrivial, contradicting Proposition~\ref{th:moment}.
Hence $Q\ge0$ on $T$. Since $T$ has codimension one in $H^1_{\rad}$ and
$Q(u)<0$, the unconstrained Morse index is one.
\end{proof}

\subsection{Possible turning points of the frequency}\label{sec:freqgraph}
For $p<2^*$, we give a sufficient condition for $\omega_\kappa\ne0$.
\begin{proposition}[A sufficient condition for radial invertibility]\label{prop:turn}
Let $N\ge1$, $\mu>0$ and $2<q<p<2^*$, with $p>\bar{p}$.
If a positive radial solution $u$ satisfies
\[
              p^2\gamma_p(1-\gamma_p)\kappa\ge q\gamma_q(p\gamma_p-q),
\]
then the unconstrained Morse index of $u$ is one and
$\ker L\cap H^1_{\rad}=\{0\}$.
In particular, if $p\le 2+2q/N$, there exists a unique centered
positive solution for every positive frequency.
\end{proposition}
\begin{proof}
Let $H$ be a smooth, compactly supported radial function tangent to the
Nehari constraint. Then $(q-2)m_q(H)+(p-2)m_p(H)=0$. Let
\[
 d=\frac{m_p(H)}{pA_p}-\frac{m_q(H)}{qA_q}.
\]
By the tangency condition, the two terms subtracted in \eqref{eq:prebl}
satisfy
\[
 \frac{q-2}{q}\frac{m_q(H)^2}{A_q}+\frac{p-2}{p}\frac{m_p(H)^2}{A_p}
 =\frac{q(q-2)p(p-2)A_qA_p}{q(q-2)A_q+p(p-2)A_p}\,d^2 .
\]
To estimate the integral in \eqref{eq:prebl}, use the decomposition
\[
 \om P=p(1-\gamma_p)A_p(\mathcal J_p-\mathcal J_q)+\omega M\mathcal J_q .
\]
Since $u^{p-q}$ is strictly decreasing, $\mathcal J_p-\mathcal J_q>0$
for $r>0$. With this weight, the Cauchy--Schwarz estimate in the proof of
Proposition~\ref{th:moment}, applied to $w=H/u$, gives
\[
 \int_\R\frac{\mathcal J_p-\mathcal J_q}{z}(Dw)^2\dd x
 \ge \frac{\big(\int_\R(\mathcal J_p-\mathcal J_q)Dw\dd x\big)^2}
          {\int_\R z(\mathcal J_p-\mathcal J_q)\dd x}
 =\frac{d^2}{\gamma_p-\gamma_q}.
\]
The terms involving $\nu_2$ cancel in the integration by parts.
Since $\gamma_p-\gamma_q=N(1/q-1/p)$, the coefficient
$2p(1-\gamma_p)A_p/(\gamma_p-\gamma_q)$ of $d^2$ in \eqref{eq:prebl}
is at least as large as the coefficient from the tangency condition
precisely under the stated hypothesis.

The remaining weight is strictly positive, so its integral vanishes only
if $w$ is constant. The tangency condition then gives $w=0$.
Approximation as in the proof of \eqref{eq:remainder} yields strict
positivity on the radial tangent space to the Nehari manifold. Since
$Q(u)<0$, the radial index is one. Every element of the radial kernel
belongs to this tangent space and therefore vanishes.

If $p\gamma_p\le q$, the stated inequality holds at every profile and
$\omega$ is a local coordinate. For $p<2^*$, Proposition~\ref{prop:height}
gives compactness on each compact subinterval of positive frequencies.
Starting from the lower-power limit, the local constancy argument in
Proposition~\ref{th:param} gives uniqueness for every $\omega>0$.
\end{proof}
For $p<2^*$ and
\[
 N\ge5,\qquad\text{or}\qquad
 N\in\{2,3,4\},\quad
 \left(p\le1+\frac{4+2\sqrt{2N+4}}N\quad\text{or}\quad p-q\le1\right),
\]
the fixed-frequency results of Song and Zou
\cite[Theorems~1.1, 1.3 and~1.4]{SZ} apply after the scaling in
Section~\ref{sec:norm}. They give uniqueness, unconstrained Morse index one
and radial nondegeneracy for every $\omega>0$. The exponents in
\cite{SZ} are $q-1$ and $p-1$ in our notation.
For $N\ge2$, $p<2^*$ and $p\gamma_p\le q$, Song and Zou
\cite[Theorem~1.4 and Section~6.2]{SZ} prove nondegeneracy for centered
positive solutions of index one. Proposition~\ref{prop:turn} gives this
index, for instance when $N=2$ and $3+2\sqrt2<p\le q+2$ with $q<4$.

For $q\ge\bar{p}$ in the ranges of \cite[Theorem~1.1]{SZ},
$Q(D_0u)<0$ by Proposition~\ref{th:moment} and
$Q(\partial_\omega u,D_0u)=-\int uD_0u\dd x=0$.
Since $Q$ has index one on $H^1_{\rad}$, it is nonnegative on the
$Q$-orthogonal complement of $D_0u$ in $H^1_{\rad}$. Any null vector
of the restriction would belong to $\ker L$, which is trivial in the
radial space. We thus obtain $-M_\omega/2=Q(\partial_\omega u)>0$.
Combining this strict mass monotonicity with the endpoint limits of
Jeanjean, Zhang and Zhong \cite[Theorem~1.3]{JZZ} gives the number
of positive solutions at each mass.
The argument in Section~\ref{sec:decreasing} also covers $p=2^*$
and the remaining three-dimensional range
$p>1+(4+2\sqrt{10})/3$, $p-q>1$, without a uniqueness assumption
at fixed frequency.

\subsection{Analytic dependence on the ratio and the exponent}\label{sec:weighted}
The exponential decay rate in \eqref{eq:v} is independent of $t$.
We can therefore work in a fixed weighted space and apply the analytic
implicit function theorem after adding the equation for $\kappa$.
This argument also covers points at which $\omega_\kappa=0$.
For a weighted $C^2$ implicit function argument near a pure-power
profile in dimension three, see Luo \cite[Lemma~4.4]{Luo}.

\lead{Weighted spaces and the resolvent.}
Set $b(r)=e^{-r}(1+r)^{-(N-1)/2}$ and fix $0<\eta<q-2$. Let
$\mathcal X_r$ consist of the continuous radial functions $v$ for which
$v/b$ extends continuously to $[0,\infty]$. Let $\mathcal Y_\eta$
consist of the continuous radial functions for which the second norm
below is finite. The two spaces carry the norms
\[
 \norm{v}_{\mathcal X_r}=\sup_{r\ge0}|v(r)/b(r)|,\qquad
 \norm{g}_{\mathcal Y_\eta}=\sup_{r\ge0} e^{(1+\eta)r}|g(r)|.
\]
On the open set where $\inf v/b>0$, the binomial series shows that
$v\mapsto v^{j-1}$ is real analytic with values in $\mathcal Y_\eta$ for $j=q,p$.

By the energy estimate, the operator
$R_1=(-\Delta+1)^{-1}\colon\mathcal Y_\eta\to H^1$ is bounded.
To prove compactness as an operator into $\mathcal X_r$, consider the
convolution kernel of $R_1$. It is given by
$G(r)=e^{-r}/2$ if $N=1$, and by $(2\pi)^{-N/2}r^{1-N/2}K_{N/2-1}(r)$ otherwise. This kernel
is positive and locally integrable, with a logarithmic singularity
when $N=2$. Moreover, $G(r)/b(r)\to c_N>0$ by \cite{degDLMF}. For $|x-y|\ge1$, the kernel satisfies
\[
 \frac{G(|x-y|)}{b(|x|)}
 \le C e^{|y|}(1+|y|)^{(N-1)/2}.
\]
If $|x-y|<1$, the same estimate holds with the additional factor
$G(|x-y|)$ on the right-hand side. By the local integrability of $G$ and
the exponential weight on the source, restricting the source to $|y|\le L$
introduces an error of $O(e^{-\eta L/2})$ in operator norm.
For fixed $L$, continuity of translations in $L^1_{\mathrm{loc}}$
shows that the truncated convolutions are equicontinuous on compact
sets as the source ranges over the unit ball of $\mathcal Y_\eta$.
Moreover, $G(|r\vartheta-y|)/b(r)\to c_N e^{\vartheta\cdot y}$
uniformly for $|y|\le L$ and $|\vartheta|=1$.
For each radial source, the limit obtained by integration is independent
of $\vartheta$, and convergence at infinity is uniform over the same unit
ball. The Arzel\`a--Ascoli theorem on $[0,\infty]$ therefore gives
compactness of the truncated operators and, by approximation, of $R_1$.

Let $v$ be a positive radial $H^1$ solution of \eqref{eq:v} with
$0\le t\le1$. Comparison in an exterior domain gives $v=O(e^{-\sigma r})$
for $(1+\eta)/(q-1)<\sigma<1$. The source therefore belongs to
$\mathcal Y_\eta$, and the kernel limit shows that $v/b$ has a strictly
positive limit at infinity. Positivity on compact sets gives $\inf v/b>0$.

\lead{Invertibility at fixed ratio.}
On the open set
\[
 \left\{v\in\mathcal X_r:
          \inf_{r\ge0}\frac{v(r)}{b(r)}>0\right\}\times(0,1)
\]
consider the analytic system
\[
 v-R_1\big((1-t)v^{q-1}+t v^{p-1}\big)=0,\qquad
 \frac{qt\int v^p\dd x}{p(1-t)\int v^q\dd x}=\kappa .
\]
The derivative in $(v,t)$ differs from the identity on
$\mathcal X_r\times\R$ by a compact operator, so it is Fredholm of index
zero. Let $(\psi,\tau)$ lie in its kernel. The first linearized equation
gives $\psi\in H^1$. To prove that this kernel is trivial, we return to
the original variables and apply Proposition~\ref{th:param}.

Set $v_\varepsilon=v+\varepsilon\psi$ and $t_\varepsilon=t+\varepsilon\tau$.
Let $\omega_\varepsilon$ be the frequency corresponding to
$t_\varepsilon$ in Section~\ref{sec:norm}. By the first linearized
equation, the residual of \eqref{eq:v} at $(v_\varepsilon,t_\varepsilon)$
is $o(\varepsilon)$ in $H^{-1}$. The change of variables in
Section~\ref{sec:norm} transforms this into the residual of the differential
equation in \eqref{eq:main} by the dilation $x\mapsto\sqrt{\omega_\varepsilon}\,x$
and multiplication by $\omega_\varepsilon(\omega_\varepsilon t_\varepsilon)^{1/(p-2)}$.
Since the dilations are locally uniformly bounded, the transformed residual
is still $o(\varepsilon)$ in $H^{-1}$.

The rescaled profile is differentiable at zero in $H^1$. For the
unperturbed profile this follows from $rv'\in H^1$, and for the term
$\varepsilon\psi$ it follows from strong continuity of dilations. Thus
the derivative of the rescaled pair is tangent to the solution curve of
Proposition~\ref{th:param}. The second linearized equation says that the
derivative of $\kappa$ vanishes on this tangent vector. Hence the vector
is zero. Since $\dd\omega/\dd t>0$, it follows first that $\tau=0$ and then
that $\psi=0$.
The Fredholm alternative gives invertibility.

\lead{Variation of the exponents.}
Let $v=bw$. In a sufficiently small complex neighborhood of a
positive profile, $w$ is bounded and $\operatorname{Re}w$ is bounded away
from zero. A fixed branch of $\log w$ therefore defines $w^{p-1}$.
Choose a disk in the complex $p$-plane such that $\operatorname{Re}p-2-\eta\ge\delta>0$.
The bound $-\log b(r)\ge r$ gives, for every integer $m\ge0$,
\[
 \sup_{r\ge0}e^{(1+\eta)r}b(r)^{\operatorname{Re}p-1}|\log b(r)|^m
 \le \sup_{z\ge0}e^{-\delta z}z^m\le m!\,\delta^{-m}.
\]
It follows that the power series for $b^{p-1}$ converges in $\mathcal Y_\eta$ on
a smaller disk. Moreover, the bounded factor $w^{p-1}=\exp((p-1)\log w)$ is holomorphic
in $(w,p)$ on the product of the above neighborhood and this disk. Continuity of
$(v,g)\mapsto\int_{\R^N}vg\dd x$ on $\mathcal X_r\times\mathcal Y_\eta$
then gives joint analyticity of $\int_{\R^N}v^p\dd x$.

The analytic implicit function theorem \cite{BT} now gives real analytic
dependence of $(v,t)$ on $(\kappa,p)$. By the resolvent equation and the boundedness of
$R_1\colon\mathcal Y_\eta\to H^1$, this dependence is also real analytic
for $v$ in the $H^1$ norm. For admissible exponents,
Proposition~\ref{th:param} identifies this local branch with the corresponding part
of the global solution curve. The scaling formulas and \eqref{eq:ids} then give
analyticity of $\omega,M,A_q,A_p,\norm{\nabla u}_2^2$. Applying the same
argument to the lower power, with a smaller $\eta$ if necessary, gives
joint analyticity with respect to $q$ as well, for interior ratios. When $2^*<\infty$,
the weighted system extends to an open neighborhood of $p=2^*$.
Restriction to $p\le2^*$ gives the asserted one-sided dependence.

\lead{Finiteness at fixed frequency.}
Let $q<\bar{p}$. By the limits at the two endpoints, the inverse image
of any fixed $\omega>0$ lies in a compact subinterval of $(0,\infty)$. Since $\omega(\kappa)$
is real analytic and nonconstant, this inverse image is finite.

For $p<2^*$ the argument at $t=0$ in Proposition~\ref{th:param}
applies at $t=1$ with $w_{N,p}$ and $1/\kappa$ in place of
$w_{N,q}$ and $\kappa$ (see \cite{baseCGNT}). Indeed,
Proposition~\ref{prop:height} places all profiles with sufficiently large
ratio on this local graph, and $\partial_t(1/\kappa)<0$ near $t=1$ by
\eqref{eq:mass}. Thus $\omega_\kappa>0$ near both ends.

If $N=3$ and $p=6$, the frequency tends to zero at both ends.
Rescale to $\mu=1$ as in Section~\ref{sec:norm}. Since $1<q-1<7/3$, the
results of Akahori, Ibrahim, Kikuchi, Shibata and Wei
\cite[Theorem~2.1(ii)]{AIKSW} give exactly two profiles for
small frequencies. Exactly one of these profiles lies on the local graph near $\kappa=0$.
The other must satisfy $\kappa\to\infty$ as $\omega\downarrow0$, since
$\omega$ has a positive minimum on each compact interval of ratios.
Its peak therefore diverges by Proposition~\ref{prop:height}, so the
nondegeneracy result in \cite[Theorem~2.5(ii)]{AIKSW} applies to it.
By Section~\ref{sec:free}, $\omega_\kappa\ne0$ near this end as well.
Thus, when $p<2^*$ or when $N=3$ and $p=6$, analyticity gives only
finitely many zeros of $\omega_\kappa$ on the remaining compact interval.

\lead{Derivative estimates.}
On each compact subinterval of a local chart, $v$ is uniformly comparable
to $b$ and $v_\kappa,v_{\kappa\kappa}=O(b)$. On $B_2(x_0)$, divide all
three functions by $b(|x_0|)$. The rescaled profile takes values in a
fixed compact subinterval of $(0,\infty)$, independently of $x_0$.
In the normalized equation and its first two parameter derivatives, the
terms of degree $j-1$ have a common factor $b(|x_0|)^{j-2}\le1$.
Interior elliptic estimates on smaller balls give uniform bounds for the
spatial derivatives under consideration. In particular,
$v^{j-3}v_\kappa^2=O(b^{j-1})$ for $j=q,p$.

Returning to the original variables, each differentiation of the
spatial dilation introduces at most one factor of $r$. Up to two
$\kappa$-derivatives of the profile and its gradient are therefore
bounded on a compact chart by $C(1+r)^2e^{-cr}$ for some $c>0$.
Dominated convergence gives a $C^2$ profile curve in $H^1$.
On a branch locally parametrized by the frequency,
fix a compact interval $J$ of frequencies. Then there exists a constant
$C$, depending on $N,q,p,\mu$ and on the chosen branch over $J$, such
that for any $\omega\in J$, $r\ge0$ and $j\in\{q,p\}$,
\begin{equation}\label{eq:reg}
 |\partial_\omega^k u|\le C(1+r)^k u\quad(k=1,2),\qquad
 |u^{j-3}(\partial_\omega u)^3|\le C(1+r)^3u^j .
\end{equation}
On smaller charts, all positive-order spatial derivatives of $\log u$
and the spatial derivatives of $\partial_\omega u/u$ also satisfy
uniform polynomial bounds. Smoothness and radial symmetry give even
Taylor expansions at the origin, with uniform remainders at each fixed order. In particular, $|u^{j-3}(\partial_\omega u)^2|\le C(1+r)^2u^{j-1}$.
Together with the uniform exponential decay, these estimates
justify the differentiations below for all $2<q<p$.

\subsection{Strict monotonicity when the lower power is at least mass critical}
\label{sec:decreasing}
\begin{proof}[Proof of Theorem~\ref{th:count}\textup{(ii) and (iii)}]
Let $\mu>0$ and $\bar{p}\le q<p\le2^*$. If $q>\bar{p}$, assume $N=1$ or $N\ge3$.
Since $q\gamma_q\ge2$ and $p\gamma_p>2$, \eqref{eq:ids} and the dilation
identity in the proof of Proposition~\ref{th:moment} give $E_\mu(u)>0$
and $Q(D_0u)<0$. We show that $Q$ is strictly positive on a subspace of
codimension one in $T$. When $q=\bar{p}$, Proposition~\ref{th:moment} gives
strict positivity on $T\cap\ker m_p$. When $q>\bar{p}$ and $N\ge3$, the argument uses
the stronger estimate
\begin{equation}\label{crit}
             H\in T\setminus\{0\},\quad m_p(H)=0
                 \quad\Longrightarrow\quad Q(H)>0 .
\end{equation}
Appendix~\ref{momcom} derives \eqref{crit} directly from \eqref{eq:prebl},
independently of the multiplicity result. In both cases, since
$m_p(D_0u)=p\gamma_p A_p$, the subspace has codimension one.

For $N=1$ and $q>\bar{p}$, take instead the hyperplane of even $H\in T$
with $H(0)=0$. Here $D_0u(0)>0$. By the half-line
argument in Section~\ref{sec:free}, equality in $Q(H)\ge0$
requires $H$ to be a multiple of $-u'$ on $(0,\infty)$.
The tangency condition on the even extension forces this multiple to vanish.

It follows that $Q|_T$ has index one and trivial kernel. Indeed, every
two-dimensional subspace meets the hyperplane of strict positivity
nontrivially. A nonzero kernel vector and $D_0u$ would span a nonpositive
plane. Section~\ref{sec:free} accounts for translations and gives
$M_\kappa\ne0$. The derivative has constant sign. Since $M(+\infty)=0$ and $M$ is
positive, we conclude that $M_\kappa<0$. The limits
at zero in Proposition~\ref{prop:height} now give both assertions,
including nonexistence at $a=a_{\mc}$ when $q=\bar{p}$.
\end{proof}

\noindent Sections~\ref{sec:primitive} through~\ref{sec:nodal} treat the case
$2<q<\bar{p}<p\le2^*$ with $p<\infty$.

% ----------------------------------------------------------------------

\section{The radial primitive at a stationary point of the mass curve}\label{sec:primitive}
Throughout this section, assume $N\ge2$, $\mu>0$ and
$2<q<\bar{p}<p\le2^*$. Fix a stationary point $\kappa_0$ of $M$ and
set $\omega_0=\omega(\kappa_0)$. By Lemma~\ref{lem:stat}, the
frequency is a local parameter near this profile. A dot denotes
differentiation with respect to the frequency at $\omega_0$. Thus
$L\dot u=-u$ and $\dot u\in T$. Write $\xi$ for the spatial
variable, $r=|\xi|$ and $x=\log r$.

To compute $M_{\omega\omega}(\omega_0)$ in Section~\ref{sec:curvature},
set $w=\dot u/u$ and $\rho=r^Nu^2$. We define the radial primitive $h$
by integrating $D(\rho h)=\rho w$ with $\rho h\to0$ as $r\downarrow0$.
Since $D\log\rho=N-2y$, we obtain
\begin{equation}\label{eq:positive}
 h(r):=\frac{1}{r^Nu(r)^2}\int_0^r s^{N-1}u(s)^2w(s)\dd s,
 \qquad w=Dh+(N-2y)h .
\end{equation}
Changing variables in the integral and using the tangency condition
$\dot u\in T$ give two representations of $h$,
\[
 h(r)=\frac{1}{u(r)^2}\int_0^1 t^{N-1}u(rt)^2w(rt)\dd t
     =-\frac{1}{r^Nu(r)^2}\int_r^\infty s^{N-1}u(s)^2w(s)\dd s .
\]
The first representation gives a smooth even extension of $h$ across
the origin.
At infinity, $r^{N-1}u(r)^2\asymp e^{-2\sqrt{\omega_0}r}$ and
$w(r)=O(1+r)$ by Section~\ref{sec:weighted}. The second representation
therefore yields $h=O(1)$. Differentiating \eqref{eq:positive} gives
polynomial bounds for the derivatives of $h$ used below.

In dimension three, Luo \cite[Lemma~2.3]{Luo} used the same
integral with a factor of two for smooth, compactly supported
radial tangent vectors in a problem with competing powers.
The estimates above justify its use here for $\dot u$.

\begin{lemma}[Sign of the primitive]\label{lem:positive}
Let $N\ge2$, $\mu>0$ and $2<q<\bar{p}<p\le2^*$. If $M_\kappa=0$ at
$u=U_{\kappa_0}$, then $w=\dot u/u$ is nonincreasing and
nonconstant. In particular, $h(r)>0$ for every $r>0$.
\end{lemma}
\begin{proof}
In the radial variable $r=e^x$, the probability measure $\nu_2$
of Section~\ref{sec:moment} is
$\dd\pi(r)=\om r^{N-1}u(r)^2\dd r/M$. Write $F$ for its
distribution function and $\mathbb E$ for expectation with respect
to $\pi$. Since $\int w\dd\pi=0$, subtracting the $\pi$-mean
from $w(r)=w(0)+\int_0^r w'(s)\dd s$ gives
\begin{equation}\label{eq:indicator}
 w(r)=\int_0^\infty (F(s)-\mathbf1_{\{r<s\}})w'(s)\dd s .
\end{equation}
By the exponential decay of $u$ and $u'$, a cutoff and approximation
argument extends the first identity in \eqref{eq:prebl} to $H=uw$
whenever $w$ and its weak derivative grow at most polynomially. In particular,
$Q(\dot u)/M=\int_0^\infty[(w')^2-Vw^2]\dd\pi(r)$.
Substituting \eqref{eq:indicator} into the potential term yields
\[
 \int_0^\infty Vw^2\dd\pi(r)=\int_0^\infty\!\!\int_0^\infty
 \mathcal K(s,t) w'(s)w'(t)\dd s\dd t ,
\]
where $\mathcal K$ is symmetric. For $0<s\le t$, expanding the
product of the two centered indicators gives
\begin{equation}\label{eq:covariance}
 \mathcal K(s,t)=F(s)(1-F(t))\big[\mathbb E(V\mid r<s)
      +\mathbb E(V\mid r>t)-\mathbb E V\big]>0 .
\end{equation}
Strict decrease of $V$ gives $\mathbb E(V\mid r<s)>\mathbb E V$,
and the second conditional mean is positive. Fubini's theorem
applies because the integral of the absolute value of the integrand
in \eqref{eq:indicator} grows at most polynomially in $r$.
Indeed, $w'$ grows at most polynomially by Section~\ref{sec:weighted},
and for $s>r$ the factor $1-F(s)$ decays exponentially.

Let $\widetilde w$ be the function obtained by replacing $w'$ in
\eqref{eq:indicator} with $-|w'|$. Then $\widetilde w$ has mean zero
and derivative $-|w'|$. The same polynomial bounds ensure that
$u\widetilde w\in T$. If $w'$ took both signs, the
strict positivity of $\mathcal K$ would give
$\int V\widetilde w^2\dd\pi>\int Vw^2\dd\pi$. The derivative terms
in the two quadratic forms are equal, so $Q(u\widetilde w)<Q(\dot u)=0$.
This contradicts nonnegativity of $Q$ on $T$.

Testing $L\dot u=-u$ with $u$ gives $\int Vw\dd\pi=1$.
If $w$ were nondecreasing, the strict decrease of $V$ would give
$\int Vw\dd\pi\le\int V\dd\pi\int w\dd\pi=0$. Hence $w$ is
nonincreasing and nonconstant. Its zero mean then gives, for every $r>0$,
\[
 \frac{\om}{M}r^Nu(r)^2h(r)=\int_0^r w\dd\pi
 =\int_0^r\!\int_r^\infty [w(s)-w(t)]\dd\pi(t)\dd\pi(s)>0 .
\]
\end{proof}

\subsection{The quadratic form in logarithmic radius}\label{sec:form}
Set $b_j=4-N(j-2)$ for $j\ge2$ and
\[
 Z=\mu(q-2)b_q u^{q-2}+(p-2)b_p u^{p-2}.
\]
To derive the quadratic form in these coordinates, let $h$ be any
smooth function that is even at the origin. Assume that $h$ and its derivatives grow at most
polynomially. Then the formula
\[
 H=uw,\qquad w=Dh+(N-2y)h=\frac{D(\rho h)}{\rho}
\]
defines a vector in $T$, since the integral of $D(\rho h)$
vanishes. With $c=Dh$ and $d=D^2h$, the quadratic form becomes
\begin{equation}\label{eq:massform}
 \frac{Q(H)}{\om}=\int_\R\rho G\dd x,\qquad
 G=\frac{(d-2c)^2+(6z-r^2V)c^2}{r^2}+yZh^2 .
\end{equation}
To verify the formula, differentiate the radial equation in
logarithmic coordinates to obtain
\[
 Dz=(4-N+2y)z+2y(N-2-y)-r^2yV .
\]
Substituting this identity and $NDV=-y(4V-Z)$ into the ground-state transform gives
\begin{multline*}
 \frac{\rho}{r^2}\big[(Dw)^2-r^2Vw^2\big]-\rho G\\
 =D\!\left\{\frac{\rho}{r^2}\left[(N+2-2y)c^2-4zhc
             +\big(2Dz-4z-(N-2y)r^2V\big)h^2\right]\right\}.
\end{multline*}
Since the quantity in braces is $O(r^N)$ at the origin and decays
exponentially at infinity, \eqref{eq:massform} follows by integration.

To determine the sign of $Dh$ for the primitive associated with
$\dot u$, we polarize \eqref{eq:massform}.

\begin{lemma}[Strict decrease of the primitive]\label{lem:c}
Under the assumptions of Lemma~\ref{lem:positive}, the primitive
defined in \eqref{eq:positive} satisfies $Dh(r)<0$ for any $r>0$.
\end{lemma}
\begin{proof}
For any admissible $\phi$ in \eqref{eq:massform}, the vector
$H_\phi=uD(\rho\phi)/\rho$ belongs to $T$. Hence $L\dot u=-u$
implies $Q(\dot u,H_\phi)=0$. Taking $\phi=1$ in the polarized
identity gives $\int_\R\rho yZh\dd x=0$.
Since $b_p<0$ and $u$ decreases to zero, the function
$Z/u^{q-2}=\mu(q-2)b_q+(p-2)b_pu^{p-q}$ increases strictly
to $\mu(q-2)b_q>0$. Since $\rho,y,h$ are positive and the integral
vanishes, the integrand changes sign exactly once, from negative to
positive. It follows that
\[
 J(x)=\int_{-\infty}^x(\rho yZh)(t)\dd t<0\quad(-\infty<x<\infty).
\]
To obtain an equation for $c=Dh$, take a smooth, compactly
supported function $C(x)$ and set $\phi(x)=-\int_x^\infty C(t)\dd t$.
Then $D\phi=C$. Integrating the term containing $Z$ by parts gives
\begin{equation}\label{eq:cweak}
 \mathcal A(c,C):=\int_\R\frac{\rho}{r^2}
 \big[(Dc-2c)(DC-2C)+(6z-r^2V)cC\big]\dd x
          =\int_\R JC\dd x.
\end{equation}

We first show that $\mathcal A(C,C)>0$ for each nonzero
$C\in C_c^\infty(\R)$. For $p\le6$, \eqref{eq:y} and $q<p$ give
$6z>6r^2V/p\ge r^2V$. For $p>6$, the dimension must be $N=2$,
and the radial equation gives
\[
 D\!\left[\frac{u^2}r\left(z-y+\frac12\right)\right]
       =-\frac{u^2}r\left(\frac12+r^2yV\right).
\]
The expression in brackets decreases strictly and tends to zero
at infinity. Hence $z>y-1/2$ and $3-4y+6z>2y>0$. Integrating
the cross term in $\mathcal A(C,C)$ by parts gives
\begin{align*}
 \mathcal A(C,C)
 &=\int_\R u^2\big[(DC)^2+(1-r^2V)C^2\big]\dd x
       +\int_\R u^2(3-4y+6z)C^2\dd x.
\end{align*}
Let $Y_1$ be a first spherical harmonic of unit $L^2$-norm on
$\mathbb S^1$. Its eigenvalue is $N-1=1$, so the ground-state
transform identifies the first integral with $Q(uC Y_1)$, which
is nonnegative by Section~\ref{sec:free}. The second is strictly
positive for $C\ne0$ because $3-4y+6z>0$. This proves the claim.

By density, $\mathcal A$ is also nonnegative on compactly supported
$H^1$ functions. With $\chi_k$ a smooth, compactly supported cutoff,
test \eqref{eq:cweak} with $C=\chi_k^2c_+$ and complete the square
to obtain
\[
 \mathcal A(\chi_k c_+,\chi_k c_+)=\int_\R J\chi_k^2c_+\dd x
                 +\int_\R\frac{\rho}{r^2}|D\chi_k|^2c_+^2\dd x .
\]
Choose $\chi_k=1$ on $[-k,k]$ and $\chi_k=0$ outside $[-k-1,k+1]$,
with $D\chi_k$ bounded uniformly in $k$. On $[-k-1,-k]$, the cutoff
error is $O(e^{-(N+2)k})$ because $\rho/r^2=O(r^{N-2})$ and
$c=O(r^2)$. On $[k,k+1]$ it tends to zero by exponential decay in $r$.

If $c_+$ were nonzero on a compact interval, the integral involving
$J$ would stay below a fixed negative constant for all sufficiently
large $k$. As the cutoff error tends to zero, this would contradict
nonnegativity of the left-hand side. Hence $c\le0$. To prove strict
negativity, use the smoothness of $c$ to write its equation pointwise as
\[
 -D\!\left(\frac{\rho}{r^2}Dc\right)+\frac{\rho}{r^2}\big(2N-4y+6z-r^2V\big)c=J .
\]
Any finite zero of $c$ would be a local maximum.
There $Dc=0$ and $-(\rho/r^2)D^2c=J<0$, contradicting $D^2c\le0$.
Together with the positivity of $h$, this gives
\begin{equation}\label{eq:c}
                         h>0,\qquad c=Dh<0 .\qedhere
\end{equation}
\end{proof}

% ----------------------------------------------------------------------
\section{Strict negativity of the mass curvature at stationary points}\label{sec:curvature}
At a stationary point of the mass, $\dot u$ lies in the kernel of
the constrained Hessian. To compute $M_{\omega\omega}$, we extend
$\dot u$ to a family of vectors tangent to the mass spheres through
the nearby profiles and differentiate the quadratic form along this
family. The signs of $h$ and $Dh$ from Section~\ref{sec:primitive}
determine the signs of terms in the resulting integral estimate.

\begin{proposition}[A strict curvature bound]\label{th:curve}
Let $N\ge2$, $\mu>0$ and $2<q<\bar{p}<p\le2^*$. If $\kappa_0>0$
satisfies $M_\kappa(\kappa_0)=0$, set $\omega_0=\omega(\kappa_0)$.
In the local frequency coordinate of Lemma~\ref{lem:stat}, the
mass satisfies
\[
 \frac{M_{\omega\omega}(\omega_0)}{2\om}
  \le -\frac{61}{69}\mu(q-2)b_q^2\int_\R\rho yh^3u^{q-2}\dd x<0 .
\]
\end{proposition}
\begin{proof}
\lead{Differentiation along the mass spheres.}
Write $u_\omega$ for the local profile and set $\rho_\omega=r^Nu_\omega^2$.
Let $L_\omega$ and $Q_\omega$ denote its linearized operator and
quadratic form. Subscripts on $M$ denote frequency derivatives of $\mathcal M(u_\omega)$.
The derivation of \eqref{eq:massform} uses only the radial equation
and the bounds on the primitive, so the formula holds along the
local branch. We need an extension of $\dot u$ that is tangent
to the mass sphere through each $u_\omega$. At $\omega_0$ we have
$\partial_\omega\rho=2D(\rho h)$. This suggests choosing $h_\omega$
so that $(\partial_\omega-2hD)h_\omega=0$ there. Set
\[
 h_\omega=h+2(\omega-\omega_0)hc,\qquad
 H_\omega=\frac{u_\omega}{\rho_\omega}D(\rho_\omega h_\omega),
\]
where $c=Dh$. By construction, $\int u_\omega H_\omega\dd\xi=0$
and $H_{\omega_0}=\dot u$. Section~\ref{sec:weighted} and
\eqref{eq:reg} give $C^1$ dependence of $H_\omega$ on $\omega$ in
$H^1$. Since $L_\omega\partial_\omega u_\omega=-u_\omega$,
tangency gives
\[
 Q_\omega(H_\omega)-\tfrac12 M_\omega
 =Q_\omega(H_\omega-\partial_\omega u_\omega)
 =O((\omega-\omega_0)^2).
\]
Differentiating at $\omega_0$ yields
\begin{equation}\label{eq:qder}
 \left.\frac{\dd}{\dd\omega}Q_\omega(H_\omega)\right|_{\omega_0}
 =\frac12 M_{\omega\omega}(\omega_0)
 =3\int_{\R^N}\dot u^2\dd\xi-\int_{\R^N}f''(u)\dot u^3\dd\xi,
\end{equation}
where $f(u)=\mu u^{q-1}+u^{p-1}$. For the last equality,
differentiate $Q_\omega(H_\omega)$ and use
$\int u\dot H\dd\xi=-\int\dot u^2\dd\xi$, which follows by
differentiating the tangency condition at $\omega_0$.
This differentiation is valid even for $2<q<3$. Indeed,
$H_\omega/u_\omega=Dh_\omega+(N-2y_\omega)h_\omega$ grows at most
polynomially, locally uniformly in $\omega$. By \eqref{eq:reg},
$|f''(u_\omega)\partial_\omega u_\omega H_\omega^2|$
is bounded by a polynomial in $r$ times $u_\omega^q+u_\omega^p$.

To justify differentiation under the integral in \eqref{eq:massform},
fix a compact frequency interval $J$ about $\omega_0$ within this
local chart. The even expansions in Section~\ref{sec:weighted} give
$y_\omega,z_\omega,Dh_\omega=O_J(r^2)$ and
$(D^2-2D)h_\omega=O_J(r^4)$ at the origin. These bounds still hold
after applying $D$ or $\partial_\omega$. Thus $\rho_\omega G_\omega$
and its first derivatives in $x$ and $\omega$ are $O_J(r^{N+2})$
there. At infinity, \eqref{eq:reg} and the polynomial bounds following
\eqref{eq:positive} bound their absolute values by
$C_J(1+r)^m e^{-2\sqrt{\min J}\,r}$ for some $m>0$. Both bounds are integrable against $\dd x=\dd r/r$.

\lead{Differentiation of the radial form.}
In the following calculation all derivatives are evaluated at
$\omega_0$. Set $\mathcal D=\partial_\omega-2hD$. Since
$\partial_\omega\rho=2\rho w=2D(\rho h)$, integration by parts gives
\begin{equation}\label{eq:transport}
 \left.\frac{\dd}{\dd\omega}\int_\R\rho_\omega G_\omega\dd x
 \right|_{\omega_0}=\int_\R\rho\mathcal D G\dd x .
\end{equation}
The preceding estimates make the boundary term $\rho hG$ vanish
at both ends. The extension chosen above gives $\mathcal Dh=0$
at $\omega_0$. The commutator identity $[\mathcal D,D]=2cD$ now gives
\begin{equation}\label{eq:commute}
\begin{aligned}
 \mathcal D h&=0, &\mathcal D c&=2c^2, &\mathcal D d&=6cd,\\
 \mathcal D(r^{-2})&=4h/r^2, &\mathcal D\log u&=Nh+c,
 &\mathcal D V&=(Nh+c)\frac{4V-Z}{N},\\
 \mathcal D y&=-d-(N-2y)c, &\mathcal D z&=-Dd-(N-2y)d+4cz.
\end{aligned}
\end{equation}
For example, $\mathcal D\log u=w+2hy=Nh+c$.

To simplify $\mathcal DG$, we subtract a term whose integral vanishes.
Polarizing \eqref{eq:massform} with the primitives $h$ and $h^2$
gives this term. Since $D(h^2)=2hc$ and $(D^2-2D)h^2=2h(d-2c)+2c^2$,
the resulting integrand with respect to $\rho\dd x$ is
\[
 G_2=\frac{2(d-2c)\big[h(d-2c)+c^2\big]+12hzc^2}{r^2}-2hVc^2+yZh^3.
\]
By the preceding estimates at zero and infinity,
$H_{h^2}=uD(\rho h^2)/\rho$ is an admissible tangent vector. Thus
\begin{equation}\label{eq:cancelzero}
 \int_\R\rho G_2\dd x=\frac{Q(\dot u,H_{h^2})}{\om}
   =-\frac{1}{\om}\int_{\R^N}uH_{h^2}\dd\xi=0 .
\end{equation}
\lead{Elimination of third derivatives.}
To cancel the third derivative $Dd$ in $\mathcal D z$, we add a
total derivative. Set
\[
 \mathcal F=\rho\left(\frac{6c^2d}{r^2}+cZh^2\right),\qquad
 T_2=\mu(q-2)b_q^2u^{q-2}+(p-2)b_p^2u^{p-2}.
\]
In the sum $\mathcal DG+\rho^{-1}D\mathcal F$, the terms involving
$yh^3$ combine to give $(4Z-T_2)yh^3$. Subtracting $4G_2$ reduces
this term to $-T_2yh^3$ and leaves the integral unchanged by
\eqref{eq:cancelzero}. The resulting pointwise identity is
\begin{equation}\label{eq:fluxcancel}
 \rho\mathcal DG-4\rho G_2=\rho\mathcal I-D\mathcal F.
\end{equation}
The integrand is
\begin{align*}
 \mathcal I={}&-\frac{4h}{r^2}(d-2c)^2
       +\frac{c}{r^2}(24d^2-52cd+32c^2)\\
 &+c^3\left(\frac{48z}{r^2}-4V-\frac{4V-Z}{N}\right)
       -hc^2\left(\frac{24z}{r^2}-4V-3Z\right)-yT_2h^3 .
\end{align*}
Appendix~\ref{app:cancel} derives \eqref{eq:fluxcancel} from
\eqref{eq:commute}.

At the origin the two terms in $\mathcal F/\rho$ are $O(r^4)$
and $O(r^2)$, respectively, so $\mathcal F=O(r^{N+2})$. At
infinity both $\mathcal F$ and $D\mathcal F$ decay exponentially
by the preceding bounds. Thus $\int_\R D\mathcal F\dd x=0$.
Integrating \eqref{eq:fluxcancel} and using \eqref{eq:cancelzero},
\eqref{eq:transport} and \eqref{eq:qder} yields
\begin{equation}\label{eq:key}
 \frac{M_{\omega\omega}(\omega_0)}{2\om}
            =\int_\R\rho\mathcal I\dd x.
\end{equation}

\lead{A bound on the logarithmic derivative of $h$.}
By \eqref{eq:c}, $s=-c/h>0$. Since $Dw\le0$ by Lemma~\ref{lem:positive},
differentiating $w=c+(N-2y)h$ yields
\[
 0\ge Dw=h[s^2-Ds-(N-2y)s-2z].
\]
Since $N\ge2$, \eqref{eq:zupper} implies
\[
 Ds\ge (s-N)(s+2y)+2(Ny-z)\ge (s-N)(s+2y).
\]
If $s(x_0)>N$, this inequality keeps $s$ above $N$ for all
$x\ge x_0$ and gives $D(1/(s-N))\le-1$. Thus $s$ would blow up
at or before $x=x_0+1/(s(x_0)-N)$, whereas $s=-Dh/h$ is finite
at every finite $x$. Hence $0<s\le N$.

\lead{A pointwise upper bound.}
For $j\ge2$, set $E_j=48/j-j-2$ and $C_j=4+3b_j-24/j$. We claim that
\begin{equation}\label{eq:bound}
 \begin{aligned}
 \frac{\mathcal I}{h^3}\le{}&-\frac{23s^3}{6r^2}
   +\mu(q-2)u^{q-2}\big(C_qs^2-E_qs^3-yb_q^2\big)\\
 &+(p-2)u^{p-2}\big(C_ps^2-E_ps^3-yb_p^2\big).
 \end{aligned}
\end{equation}
Subtract the left-hand side of \eqref{eq:bound} from the right-hand
side. By completing the squares and using \eqref{eq:y}, we can write
the difference as the following sum of nonnegative terms
\[
 \frac{4(d-2c)^2}{r^2h^2}
 +\frac{24s}{r^2h^2}\left(d-\frac{13}{12}c\right)^2
 +48s^2(2s+1)\frac{P}{\rho}\ge0 .
\]

\lead{Contribution of the upper power.}
If $p\le6$, then $E_p\ge0$ and $C_p<0$ because $b_p<0$ and
$24/p\ge4$. If $p>6$, then $N=2$ and $E_p<0$. The bound
$s\le N=2$ then gives
\[
 C_p-sE_p\le C_p-2E_p=32-4p-120/p
            =-4[(p-4)^2+14]/p<0.
\]
Thus the $u^{p-2}$ term in \eqref{eq:bound} is strictly negative
in both cases.

\lead{Contribution of the lower power.}
The restriction $2<q<\bar{p}\le4$ implies $E_q\ge6$. To control the quadratic
term, first note that $(C_q)_+\le4$, since $C_2=4$ and
$\dd C_j/\dd j=-3N+24/j^2\le0$ for $j\ge2$. For a bound in terms
of $b_q$, use
\[
 C_q-\frac32 b_q
 =16-3q-\frac{24}{q}-\frac32(N-2)(q-2)
 \le16-12\sqrt2<0 .
\]
It follows that $(C_q)_+\le3b_q/2$. Equations \eqref{eq:y} and
\eqref{eq:zupper}, together with $q<\bar{p}\le4$, imply
$\mu(q-2)r^2u^{q-2}<qz<8y$. Applying this estimate to the first
term in \eqref{eq:bound} and dropping the negative contribution
of the upper power gives
\[
 \frac{\mathcal I}{h^3}\le\mu(q-2)u^{q-2}
 \left[(C_q)_+s^2-\left(6+\frac{23}{48y}\right)s^3-yb_q^2\right].
\]
The inequalities $(6+23/(48y))^2\ge23/(2y)$ and
$4(C_q)_+^3/(27b_q^2)\le (C_q)_+/3\le4/3$ yield
\[
 \max_{s\ge0}\left[(C_q)_+s^2-\left(6+\frac{23}{48y}\right)s^3\right]
 =\frac{4(C_q)_+^3}{27(6+23/(48y))^2}
 \le\frac{8}{69}\,yb_q^2 .
\]
Consequently $\mathcal I\le-(61/69)\mu(q-2)b_q^2yh^3u^{q-2}$.
Integrating this estimate in \eqref{eq:key} gives the stated bound.
It is strictly negative because $\rho,y,h$ and $u$ are positive
for every finite $x$.
\end{proof}

% ----------------------------------------------------------------------

\section{Counting positive solutions up to translations}\label{sec:count}
\begin{proof}[Proof of Theorem~\ref{th:count}\textup{(i)}]
At any stationary point of $M$, Lemma~\ref{lem:stat} gives a
local frequency coordinate with $M_\omega=0$. If $N\ge2$,
Proposition~\ref{th:curve} gives $M_{\omega\omega}<0$ there.

In dimension one, the frequency parametrizes the positive even solutions
\cite[Section~2.1]{KLT}. In the notation of Kfoury, Le Coz and Tsai
\cite{KLT}, the powers are $q-1<5<p-1$ and the mass is $M/2$.
By \cite[Lemma~19]{KLT}, $M_\omega$ has a unique zero and changes
sign there from positive to negative. Section~5.4 of \cite{KLT}
shows that this zero is simple. Hence $M_{\omega\omega}<0$
there as well.

Thus, in every dimension, the chain rule at a stationary point of the
mass curve gives
\[
 M_{\kappa\kappa}
 =M_{\omega\omega}\omega_\kappa^2+M_\omega\omega_{\kappa\kappa}
 =M_{\omega\omega}\omega_\kappa^2<0 .
\]
By Proposition~\ref{prop:height}, $M(0+)=M(+\infty)=0$.
Since $M$ is positive, it attains its maximum at some $\kappa_*$.
Every stationary point is a strict local maximum. Two such maxima
would force an interior minimum between them, contradicting the
curvature inequality above. Hence $M_\kappa>0$ on $(0,\kappa_*)$
and $M_\kappa<0$ on $(\kappa_*,\infty)$.

Set $a_+=\sqrt{M(\kappa_*)}$. The equation $M(\kappa)=a^2$ has
one root on each side of $\kappa_*$ for $0<a<a_+$, a single root
at $\kappa_*$ for $a=a_+$, and no root for $a>a_+$. By
Proposition~\ref{th:param}, each root corresponds to exactly one
positive solution up to translation. This proves the count.
\end{proof}

\begin{remark}\label{rem:finitely-many-powers}
For $-\Delta u+\omega u=\sum_{j=1}^{\ell}\mu_j u^{p_j-1}$ with
$N\ge5$, $\ell\ge3$, $\mu_j>0$, $2<p_1<\cdots<p_\ell=2^*$ and
$p_1<\bar p$, the positive radial solution $u_\omega$ is unique for
each $\omega>0$, and its mass tends to zero at both ends of $(0,\infty)$
by \cite[Theorem~1.1 and (5.4)--(5.5)]{LLSZ}. The same counting argument would apply if
$m(\omega)=\norm{u_\omega}_2^2$ were twice differentiable and
$m''(\omega)<0$ at every stationary point.
\end{remark}

% ----------------------------------------------------------------------

\section{Pohozaev geometry and the constrained Morse index}\label{sec:geo}
By Theorem~\ref{th:count}\textup{(i)}, the ratios on both branches
converge to $\kappa_*$ as $a\uparrow a_+$. Proposition~\ref{th:param}
then gives $(\omega^\pm(a),u^\pm(a))\to(\omega_*,u_*)$ in
$\R\times H^1$. This section proves Theorem~\ref{th:branches} apart from the
mountain-pass characterization, which we establish in Section~\ref{sec:path}.
The signs of the energy and the fiber curvature on the two branches
also enter the proof of Theorem~\ref{th:levels}.

\subsection{The index on each branch and the signs of energy and curvature}
By Section~\ref{sec:free} and Theorem~\ref{th:count}\textup{(i)}, the
constrained kernel on each open branch consists only of the translation
modes. At $u_*$ the constrained form is nonnegative and its radial
kernel is $\R\partial_\omega u$, by Lemma~\ref{lem:stat}.

\lead{The constrained index.}
The radial constrained index is constant on each open branch.
Indeed, nearby profiles have nonzero $L^2$ inner product, so
$L^2$-orthogonal projection identifies their radial tangent spaces.
Under this identification, the forms vary continuously in operator
norm. Each is a compact perturbation of a coercive form, as in
Proposition~\ref{th:param}. Since the constrained Hessian has trivial
kernel on the radial tangent space, its Morse index there is locally
constant.

Near $u_*$, $Q$ has index one on $H^1_{\rad}$ and $\omega$ is a local
parameter by Lemma~\ref{lem:stat}. Away from $u_*$ in this
neighborhood, $L\partial_\omega u=-u$ and
$2\int u\,\partial_\omega u\dd x=M_\omega\ne0$. Hence
\begin{equation}\label{eq:indexsplit}
 H^1_{\rad}=T\oplus_Q\R\partial_\omega u,\qquad
 Q(\partial_\omega u)=-M_\omega/2 .
\end{equation}
Thus the constrained index is zero for $M_\omega>0$ and one for
$M_\omega<0$. To identify the index on each branch, it remains to determine
the sign of $\omega_\kappa$ near $\kappa_*$.

\lead{The two sign changes.}
Combining \eqref{eq:ids} with the dilation formula in the proof of
Proposition~\ref{th:moment} gives
\begin{equation}\label{eq:signs}
 \begin{aligned}
 2E_\mu&=(q\gamma_q-2)A_q+(p\gamma_p-2)A_p,\\
 \Phi=Q(D_0u)&=q\gamma_q(2-q\gamma_q)A_q-p\gamma_p(p\gamma_p-2)A_p .
 \end{aligned}
\end{equation}
The constrained form is nonnegative at $u_*$. If $\Phi=0$ there,
then $D_0u_*$ would belong to the constrained kernel, which would
force $LD_0u_*$ to be a multiple of $u_*$. The proof of
Proposition~\ref{th:param} excludes this possibility. Thus $\Phi>0$
at $u_*$. Dividing \eqref{eq:signs} by $A_q$ gives the simple
zeros $\kappa_F$ of $\Phi$ and $\kappa_E$ of $E_\mu$, with
\begin{equation}\label{eq:zeros}
 \kappa_*<\kappa_F=\frac{q\gamma_q(2-q\gamma_q)}{p\gamma_p(p\gamma_p-2)}
  <\kappa_E=\frac{2-q\gamma_q}{p\gamma_p-2}.
\end{equation}
Both zeros lie on the decreasing branch of $M$, so
$a_E=\sqrt{M(\kappa_E)}<a_F=\sqrt{M(\kappa_F)}<a_+$.
For $0<a\le a_+$, we have $u^+(a)\in\Pcal^+_{a,\mu}$ and $E^+(a)<0$.
Since $\kappa(u^-(a))$ decreases with $a$, \eqref{eq:signs} gives
\[
 \operatorname{sgn}E^-(a)=\operatorname{sgn}(a_E-a),\qquad
 \operatorname{sgn}\Phi(u^-(a))=\operatorname{sgn}(a-a_F).
\]

At $\kappa_*$, the energy derivative satisfies $\partial_\kappa E_\mu=-\omega M_\kappa/2=0$.
By \eqref{eq:signs}, $E_\mu/A_q$ is affine and strictly increasing
in $\kappa$. Since $E_\mu(u_*)<0$, differentiating this quotient
gives $\partial_\kappa A_q>0$ at $\kappa_*$. Differentiating the identity
$\omega M=[q(1-\gamma_q)+p(1-\gamma_p)\kappa]A_q$ at the same point yields
$\omega_\kappa>0$. Thus $M_\omega$ and $M_\kappa$ have the same sign
near $\kappa_*$. By \eqref{eq:indexsplit} and constancy of the index
on each branch, $u^+$ has index zero and $u^{-}$ has index one for
every $0<a<a_+$.

\lead{Local minimality modulo translations.}
For $0<a<a_+$, the spectral gap at $u^+$ gives coercivity on the vectors
tangent to the mass sphere that are $L^2$-orthogonal to the translation
modes. For $v\in S_a$ near $u^+$, we seek $y$ such that
$H=v(\cdot+y)-u^+$ is orthogonal to these modes. After translating the
test functions, the derivative of this system with respect to $y$ at
$(u^+,0)$ is the invertible Gram matrix of the modes. The implicit
function theorem therefore gives the required $y$.

Since $\int u^+H\dd x=-\norm{H}_2^2/2$, projection onto the mass
tangent space changes $H$ by $O(\norm{H}_{H^1}^2)$ in $H^1$ and
preserves orthogonality to the translation modes. Coercivity and the
Taylor expansion of $E_\mu+\omega^+\mathcal M/2$ give
$E_\mu(v)-E_\mu(u^+)\ge c_a\norm{H}_{H^1}^2$ for some $c_a>0$.

\subsection{Ordering at equal mass}\label{sec:order}
Fix $a>0$. To compare the frequencies and energies at mass $a^2$,
we vary the coefficient of the higher power. The resulting curve
also enters the mountain-pass construction in Section~\ref{sec:path}. Replace $u^{p-1}$
in \eqref{eq:main} by $k u^{p-1}$, where $k>0$. The change of variables
\[
 u(x)=k^{-1/(p-q)}v\big(k^{-(q-2)/(2(p-q))}x\big)
\]
reduces this coefficient to one and gives
$\norm{v}_2=a k^{\alpha_0/2}$, where $\alpha_0$ is defined in
\eqref{eq:mass}. Since $\alpha_0>0$, this norm reaches $a_+$ at a
unique $k_*>0$, and $k_*>1$ if $a<a_+$. Thus the two regular branches
for $0<k<k_*$ meet at $k_*$. The change of variables multiplies the
quadratic form by a positive factor and gives
$kA_p(u)/A_q(u)=\kappa(v)$.

Let $E_{\mu,k}(u)=\tfrac12\norm{\nabla u}_2^2-A_q(u)-kA_p(u)$.
Write $Q_k(H,G)$ and $Q_k(H)$ for the corresponding constrained
bilinear and quadratic forms on the tangent space.
By rescaling, Proposition~\ref{th:moment} applies to $Q_k$ with
$kA_p$ and $k m_p$ in place of $A_p$ and $m_p$, respectively.
The argument in Proposition~\ref{th:param} shows that the radial
linearization with the mass constraint is Fredholm of index zero.
Its kernel is trivial on both open branches by the preceding
subsection. The implicit function theorem therefore gives differentiability
along each branch with respect to the coefficient at fixed mass.
Set $H=\partial_k u\in T$. Testing the differentiated equation
against $G\in T$ gives
\begin{equation}\label{eq:ky}
 Q_k(H,G)=m_p(G),\qquad Q_k(H)=m_p(H)=\frac{\dd}{\dd k}A_p(u(k)).
\end{equation}
In this subsection and Section~\ref{sec:path}, a prime on $A_q$, $A_p$
or $E_{\mu,k}$ denotes differentiation along the branch with respect to $k$
at fixed $a$.
If $Q_k(H)=0$, then $H\in T\cap\ker m_p$ by \eqref{eq:ky}.
Proposition~\ref{th:moment} gives strict positivity on this subspace,
so $H=0$. In that case \eqref{eq:ky} would imply that $u^{p-1}$
is a multiple of $u$, which is impossible. Thus $Q_k(H)\ne0$,
and $Q_k(H)>0$ on the branch of index zero.

On the branch of index one, $m_p(H)\ne0$ gives the decomposition
$T=\R H\oplus(T\cap\ker m_p)$, which is $Q_k$-orthogonal by
\eqref{eq:ky}. Since the form is positive on the second summand,
the negative direction forces $Q_k(H)<0$.

On this branch, \eqref{eq:moment} and \eqref{eq:ky} yield
\[
 A_p'\ge-\frac{p\gamma_p-2}{p\gamma_p}\frac{k(A_p')^2}{A_p}.
\]
Since $A_p'<0$, the inequality reduces to $-(p\gamma_p-2)kA_p'\ge p\gamma_p A_p$.
On either branch, $E_{\mu,k}'=-A_p$ since the mass is fixed.
Differentiating the energy identity in \eqref{eq:signs} with $kA_p$
in place of $A_p$ yields
\[
 (2-q\gamma_q)A_q'=p\gamma_p A_p+(p\gamma_p-2)kA_p'.
\]
Hence $A_q'\le0$ on the index-one branch and $A_q'>0$ on the
index-zero branch. At $k_*$ the two profiles agree. Integrating
backwards from $k_*$ shows that both $A_q$ and $A_p$ are strictly
larger on the index-one branch for $0<k<k_*$. Since $\gamma_q<1$
and $\gamma_p\le1$, the identity
\[
 \omega a^2=q(1-\gamma_q)A_q+p(1-\gamma_p)kA_p
\]
yields the strict ordering of the frequencies even when $p=2^*$.
For $0<a<a_+$, take $k=1$. Since $M_\kappa\ne0$ on the two open
branches, $u^\pm(a)$ are $C^1$ in $a$. The equation and the constraint give
\[
 \begin{aligned}
 (E^\pm)'(a)
 &=\langle E_\mu'(u^\pm(a)),\partial_a u^\pm(a)\rangle\\
 &=-\frac{\omega^\pm(a)}{2}\frac{\dd}{\dd a}\norm{u^\pm(a)}_2^2
 =-a\omega^\pm(a).
 \end{aligned}
\]
Together with continuity at $a_+$ and $E^-(a_+)=E^+(a_+)$, this gives
\begin{equation}\label{eq:order}
 \omega^-(a)>\omega^+(a),\qquad E^-(a)>E^+(a).
\end{equation}
Indeed, the second inequality follows from
\begin{equation}\label{eq:area}
 E^-(a)-E^+(a)=\int_a^{a_+} r\big(\omega^-(r)-\omega^+(r)\big)\dd r.
\end{equation}
The expansion of $M$ at $\omega_*$ and the identity \eqref{eq:area}
give, as $a\uparrow a_+$,
\begin{align*}
 \omega^\pm(a)&=\omega_*\mp\sqrt{\frac{2}{-M_{\omega\omega}(\omega_*)}}\,(a_+^2-a^2)^{1/2}
                  +o((a_+^2-a^2)^{1/2}),\\
 E^-(a)-E^+(a)&=\frac23\sqrt{\frac{2}{-M_{\omega\omega}(\omega_*)}}\,(a_+^2-a^2)^{3/2}
                  +o((a_+^2-a^2)^{3/2}).
\end{align*}
Suppose that $p<2^*$ and the fixed-frequency uniqueness result in
\cite{SZ} applies, or that $p<2^*$ and $p\le 2+2q/N$, as in
Proposition~\ref{prop:turn}. In either case, the continuous function
$\omega(\kappa)$ is injective. Its increase near zero therefore implies
strict increase on the whole interval. In particular,
$\omega_*<\omega(\kappa_F)<\omega(\kappa_E)$.

\begin{corollary}[Positive solutions at fixed frequency]\label{cor:fixed}
Let $2<q<\bar{p}<p\le2^*$. At each fixed $\omega>0$ there are only
finitely many positive solutions up to translations, and their
masses are pairwise distinct. If $p<2^*$ or if $N=3$ and $p=6$,
then $\omega(\kappa)$ has only finitely many stationary points.
\end{corollary}
\begin{proof}
Section~\ref{sec:weighted} gives both finiteness assertions.
If two distinct centered solutions had the same mass, \eqref{eq:order}
would give them different frequencies.
\end{proof}

\subsection{Optimal interpolation at a prescribed ratio}\label{sec:joint}
For $s\ge0$, set
\[
 D(s)=q\gamma_q+p\gamma_p s,\qquad
 B(s)=q(1-\gamma_q)+p(1-\gamma_p)s .
\]
For real-valued functions, we take absolute values in the nonlinear
integrals. The resulting scale-invariant quotient is
\[
 J_s(v)=\frac{A_q(v) A_p(v)^s}{\norm{\nabla v}_2^{D(s)}\norm{v}_2^{B(s)}}
 \qquad (0\ne v\in H^1).
\]
For $s>0$, recall that $\kappa(U_s)=s$. For $s=0$, the sharp Gagliardo--Nirenberg
inequality \cite{Weinstein} gives $w_{N,q}$ as a maximizer of $J_0$.

\begin{lemma}[Sharp joint interpolation]\label{lem:joint}
Let $N\ge1$, $\mu>0$ and $2<q<\bar{p}<p\le2^*$. For any $s>0$, the
maximum of $J_s$ is attained at $U_s$, even when $p=2^*$.
Moreover, any real maximizer coincides with $U_s$ up to translation,
dilation and multiplication by a nonzero constant.
\end{lemma}
\begin{proof}
Interpolation and the Sobolev embedding bound $J_s$ from above.
The quotient is invariant under multiplication by a positive constant
and dilation of the space variable.

For $p<2^*$, rearrangement and scaling give a nonnegative, radially
nonincreasing maximizing sequence normalized by
$\norm{\nabla v}_2=\norm{v}_2=1$. For each member $v$ of this
sequence, $|v(r)|^2\le |B_r|^{-1}$ implies
$\int_{|x|>R}|v|^j\dd x\le |B_R|^{-(j-2)/2}$ for $j=q,p$,
including when $N=1$. These uniform tail bounds and local Sobolev
compactness give strong convergence in $L^q$ and $L^p$ along a
subsequence. The weak $H^1$ limit is nonzero and attains the maximum
by weak lower semicontinuity. Its Euler--Lagrange equation is
\begin{equation}\label{eq:jointEL}
 -\Delta v+\frac{B(s)\norm{\nabla v}_2^2}{D(s)\norm{v}_2^2}v
 =\frac{\norm{\nabla v}_2^2}{D(s)}
   \left(\frac{\mu v^{q-1}}{A_q(v)}+\frac{s v^{p-1}}{A_p(v)}\right).
\end{equation}
The maximum principle gives $v>0$. Choose the amplitude and spatial
scalings so that the rescaled function satisfies
$D(s) A_q(v)=\norm{\nabla v}_2^2$ and $A_p(v)=sA_q(v)$. The linear
system for the logarithms of the scaling parameters has determinant
$2(p-q)\ne0$. The rescaled function then solves \eqref{eq:main} with
ratio $s$. By Proposition~\ref{th:param}, it agrees with $U_s$ up to
translation.

Now let $p=2^*$ and choose $\bar{p}<p_n\uparrow2^*$. For $p=p_n$, let
$J_{s,n}$ and $U_{s,n}$ denote $J_s$ and the profile $U_s$ of
Proposition~\ref{th:param}, respectively. By the subcritical case,
$U_{s,n}$ maximizes $J_{s,n}$. Section~\ref{sec:weighted} gives
$U_{s,n}\to U_s$ in $H^1$. Interpolation between $2$ and $2^*$ gives
$\norm{U_{s,n}-U_s}_{p_n}\le C\norm{U_{s,n}-U_s}_{H^1}$ uniformly in $n$.
For each fixed $v\in H^1$ the bound $|v|^{p_n}\le |v|^2+|v|^{2^*}$
gives $\norm{v}_{p_n}^{p_n}\to\norm{v}_{2^*}^{2^*}$ by dominated
convergence. Thus $J_{s,n}(U_{s,n})\to J_s(U_s)$ and
$J_{s,n}(v)\to J_s(v)$ for every fixed nonzero $v$. Passing to the
limit in $J_{s,n}(v)\le J_{s,n}(U_{s,n})$ proves the sharp
inequality at the critical exponent.

Finally, if a real function $v$ maximizes $J_s$, so does $|v|$.
The Euler--Lagrange equation \eqref{eq:jointEL} and the maximum
principle give $|v|>0$ in both exponent regimes. The same scaling
argument identifies $|v|$ with $U_s$ up to rescaling and translation.
Since $|v|$ is continuous and strictly positive, $v/|v|$ belongs
to $H^1_{\mathrm{loc}}$ and takes only the values $\pm1$. Its gradient
vanishes almost everywhere, so $v$ has constant sign.
\end{proof}

A positive function can maximize $J_s$ for at most one $s\ge0$.
Indeed, $\log J_s$ is affine in $s$. At a common maximizer for two
distinct values of $s$, the derivatives with respect to $v$ of
both its constant term and its coefficient of $s$ would vanish.
Normalize the resulting pure-power Euler equations so that their
coefficients of $-\Delta v$ agree. Subtraction would give a
nontrivial linear relation among $v,v^{q-1},v^{p-1}$, which is
impossible for a positive, continuous, nonconstant profile.

\subsection{The first degenerate fiber and the zero-energy solution}\label{sec:thresholds}
Let $a_0=\inf\{a>0:\Pcal^0_{a,\mu}\ne\varnothing\}$. This infimum
is attained and can be expressed in terms of $a_E$, the $L^2$-norm of the
zero-energy solution. With $\theta=(p-\bar{p})/(p-q)=2\beta_0/N$ and
$\zeta=1-\theta=2\alpha_0/N$, the exact relation is
\[
 a_E<a_0=\left(\frac{2}{(q\gamma_q)^\theta(p\gamma_p)^\zeta}\right)^{N/4}a_E
     <a_F<a_+ .
\]
To compute the two thresholds, consider the best constant
\[
 C_*=\sup_{u\ne0}\frac{A_q(u)^\theta A_p(u)^\zeta}
                           {\norm{\nabla u}_2^2\norm{u}_2^{4/N}} .
\]
Since $\theta q\gamma_q+\zeta p\gamma_p=2$ and $\theta\kappa_E=\zeta$,
the quotient is $J_{\kappa_E}^\theta$. Thus, by Lemma~\ref{lem:joint},
$C_*=J_{\kappa_E}(U_{\kappa_E})^\theta$.

For $N\ge3$, Liu and Wu \cite[Proposition~2.2(c)]{LW} proved
attainment of the best constant in the Sobolev-subcritical case.
At the critical exponent, they report attainment for $N\ge7$ in
the discussion following \cite[Theorem~1.4]{LW}.
Lemma~\ref{lem:joint} of the present paper establishes attainment for
every $N\ge3$ when $p=2^*$ and characterizes all maximizers.

The quotient takes every value in $(0,C_*]$. For the sum of $k$
disjoint translates of a fixed nonzero, nonnegative $C_c^\infty$
function, its value is $k^{-2/N}$ times that for one copy. These
values tend to zero. The quotient is continuous on the segment
joining each sum to a nonnegative maximizer, so it takes every
intermediate value.

For $u\ne0$, set $(X_q,X_p)=(A_q(u),A_p(u))/\norm{\nabla u}_2^2$.
Solving for $(X_q,X_p)$ in the two threshold conditions gives
\[
\begin{aligned}
 P_\mu=E_\mu=0    &\quad\Longleftrightarrow\quad
 (X_q,X_p)
       =\left(\frac{\theta}{2},\frac{\zeta}{2}\right),\\
 P_\mu=\Phi=0 &\quad\Longleftrightarrow\quad
 (X_q,X_p)
       =\left(\frac{\theta}{q\gamma_q},\frac{\zeta}{p\gamma_p}\right).
\end{aligned}
\]
For each prescribed pair $X_q,X_p>0$, the amplitude and dilation are
uniquely determined once the initial function is fixed. As in the
proof of Lemma~\ref{lem:joint}, the linear system in the logarithms
of the scaling parameters has determinant $2(p-q)$. On $S_a$,
the quotient defining $C_*$ equals $X_q^\theta X_p^\zeta a^{-4/N}$.
Since its range is $(0,C_*]$, the admissible values of $a$ form a closed
half-line with left endpoint $(X_q^\theta X_p^\zeta/C_*)^{N/4}$.

For the first pair, $U_{\kappa_E}$ itself attains this endpoint by
\eqref{eq:zeros}, so the least admissible value of $a$ is $a_E$. For the second pair,
a positive optimizer satisfies \eqref{eq:jointEL} with
$s=\kappa_E$ and $D(s)=2/\theta$. The coefficients of $\mu u^{q-1}$
and $u^{p-1}$ are then $q\gamma_q/2$ and $p\gamma_p/2$, respectively.
By linear independence of $u,u^{q-1},u^{p-1}$, such an optimizer
cannot solve \eqref{eq:main} for any multiplier.

Taking the ratio of the two left endpoints gives the formula for $a_0$.
The strict weighted arithmetic--geometric mean inequality gives
$(q\gamma_q)^\theta(p\gamma_p)^\zeta<2$, hence $a_E<a_0$.
The inclusion $u^{-}(a_F)\in\Pcal^0_{a_F,\mu}$ gives $a_0\le a_F$.
Equality would make $u^{-}(a_F)$ a maximizer for the second pair.
The preceding argument rules this out.

In particular,
$\Pcal^0_{a,\mu}\ne\varnothing$ if and only if $a\ge a_0$, and
$\{P_\mu=E_\mu=0\}\cap S_a\ne\varnothing$ if and only if $a\ge a_E$. For
$N\ge3$, $p<2^*$ and $a<a_0$, the positive minimizer on $\Pcal^-_{a,\mu}$
obtained in \cite[Proposition~1.1]{LW} must coincide up to translation with
$u^{-}(a)$. Indeed, of the two positive solutions, only $u^{-}(a)$
has negative fiber curvature.

For $p=2^*$, the first degenerate fiber at fixed mass $a^2$ occurs
at $\mu_0(a^2)$ (Corollary~\ref{rem:LW}).

\subsection{Degeneracy of the constrained Hessian and of the fiber}\label{sec:degen}
The constrained Hessian degenerates at $u_*$, while the fiber
degenerates at $u^-(a_F)$. We examine local minimality at each point.

\lead{The solution at maximal mass.}
Near $u_*=u_{\omega_*}$, the frequency is a local parameter.
In this coordinate, write $M(\omega)=\mathcal M(u_\omega)$. The
constrained Hessian is nonnegative at $u_*$. To test local minimality,
normalize the nearby profiles to have mass $a_+^2$ by setting
$v(s)=a_+u_{\omega_*+s}/\sqrt{M(\omega_*+s)}$.
Since $M_\omega(\omega_*)=0$, this normalization gives
$v(s)-u_{\omega_*+s}=O(s^2)$ in $H^1$.

For $\mathcal S_\omega(w)=E_\mu(w)+\omega \mathcal M(w)/2$, the critical point
identity $\mathcal S_\omega'(u_\omega)=0$ gives
$\frac{\dd}{\dd\omega}\mathcal S_\omega(u_\omega)=M(\omega)/2$.
The second derivative of $\mathcal S_\omega$ with respect to $w$ is locally
bounded uniformly for $\omega$ near $\omega_*$. Taylor expansion
at $u_{\omega_*+s}$ therefore gives
\[
 \mathcal S_{\omega_*+s}(v(s))=\mathcal S_{\omega_*+s}(u_{\omega_*+s})+O(s^4).
\]
Subtracting $\mathcal S_{\omega_*}(u_*)+sa_+^2/2$ from both sides gives
\[
 E_\mu(v(s))-E_\mu(u_*)=\tfrac12\int_0^s[M(\omega_*+t)-a_+^2]\dd t+O(s^4)
     =\frac{M_{\omega\omega}(\omega_*)}{12}s^3+o(s^3).
\]
Since $M_{\omega\omega}(\omega_*)<0$, the cubic term changes sign.
Thus every neighborhood of $u_*$ in $S_{a_+}$ contains points with
energy above $E_\mu(u_*)$ and points with energy below it.

This completes the proof of Theorem~\ref{th:branches} except for the
mountain-pass characterization.

\lead{The index on the Pohozaev set.}
At a positive solution $u$, for $G\in T_uS_a$,
\[
 dP_\mu(u)[G]=(2-q\gamma_q)m_q(G)+(2-p\gamma_p)m_p(G)=Q(D_0u,G).
\]
Since $LD_0u$ is not a multiple of $u$, $\Pcal_{a,\mu}$ is locally a
$C^2$ submanifold of $S_a$ with tangent space $\ker d(P_\mu|_{S_a})(u)$.
For $\Phi=Q(D_0u)\ne0$ we have
$T_uS_a=\R D_0u\oplus_Q T_u\Pcal_{a,\mu}$.
By \eqref{eq:signs} and the index calculation in Section~\ref{sec:geo},
the index of $u^-(a)$ on $\Pcal_{a,\mu}$ is zero for $a<a_F$
and one for $a_F<a<a_+$.

At $u=u^-(a_F)$ choose a radial $H\in T_uS_a$ with $Q(D_0u,H)\ne0$.
Since $Q(D_0u)=0$, the plane $W=\operatorname{span}\{D_0u,H\}$ has
one positive and one negative direction. Taking its $Q$-orthogonal
complement in $T_uS_a$ gives $T_u\Pcal_{a,\mu}=\R D_0u\oplus W^{\perp_Q}$.
The index on $S_a$ is one, so $Q$ is nonnegative on $W^{\perp_Q}$.
Since $Q$ is nondegenerate on $W$, its kernel on $W^{\perp_Q}$ consists
precisely of the translation modes. Thus
\[
 \ker\big(Q|_{T_u\Pcal_{a,\mu}}\big)
 =\operatorname{span}\{D_0u,\partial_1u,\ldots,\partial_Nu\}.
\]

\lead{The cubic variation at $u^-(a_F)$.}
Take a smooth curve $v(z)$ in $S_a$ with $v(0)=u$ and $v'(0)=H$.
For $G(t,z)=E_\mu(t\star v(z))$ we have at the origin
$G_t=G_z=G_{tt}=0$, $G_{tz}=\ell:=Q(D_0u,H)\ne0$ and
\[
 G_{ttt}=-(2-q\gamma_q)(p\gamma_p-2)\norm{\nabla u}_2^2<0 .
\]
Since $G_{tz}=\ell\ne0$, the implicit function theorem gives $z(t)$
with $z(0)=0$ and $G_t(t,z(t))=0$. Thus $t\star v(z(t))\in\Pcal_{a,\mu}$.
Implicit differentiation gives $z'(0)=0$ and
$z(t)=-G_{ttt}t^2/(2\ell)+o(t^2)$. Since $G_z(t,0)=\ell t+o(t)$,
\[
 G(t,z(t))-G(0,0)=\tfrac16G_{ttt}t^3+G_z(t,0)z(t)+o(t^3)
                 =-\tfrac13G_{ttt}t^3+o(t^3).
\]
This excludes local minimality on $\Pcal_{a,\mu}$. Only the
dilation variable requires a third derivative, which exists by
the explicit exponential dependence on $t$.

\subsection{Comparison of the subcritical mass bounds}\label{sec:comparison}
For fixed $\mu>0$, Soave's smallness condition
\cite[(1.6)]{Soave} takes the form $0<a<a_{\mathrm S}$.
\begin{corollary}[Identification of the subcritical branches]\label{cor:comparison}
Assume $2<q<\bar{p}<p<2^*$. Then $a_{\mathrm S}<a_E$. For every
$0<a<a_{\mathrm S}$, the ground state and the mountain-pass solution
of \cite[Theorem~1.3]{Soave} coincide, up to translation, with
$u^+(a)$ and $u^{-}(a)$, respectively.

Any connected subset of the curve of centered positive pairs whose
frequencies cover $(0,\infty)$ is the entire curve. In particular,
the branch considered in \cite[Section~8]{JZZ} contains every
pair on this curve. The mass attains its maximum $a_+^2$ at
exactly one point on this branch.
\end{corollary}
\begin{proof}
\lead{The smallness condition in Soave's theorem.}
To compare $a_{\mathrm S}$ and $a_E$, apply the Gagliardo--Nirenberg
inequality separately to the two factors in the quotient defining
$C_*$. For $j=q,p$, let $C_{N,j}$ be the optimal constant in the
Gagliardo--Nirenberg inequality for exponent $j$. With $\theta$ and
$\zeta$ as in Section~\ref{sec:thresholds}, set
\[
 C_{\mathrm{sep}}=\left(\frac{\mu C_{N,q}^q}{q}\right)^\theta
             \left(\frac{C_{N,p}^p}{p}\right)^\zeta .
\]
Raising both sides of \cite[(1.6)]{Soave} to the power
$1/(p\gamma_p-q\gamma_q)$ and using
$\theta q(1-\gamma_q)+\zeta p(1-\gamma_p)=4/N$ gives
\[
 a^{4/N}C_{\mathrm{sep}}<\frac{\theta^\theta\zeta^\zeta}{2},
 \qquad
 a_{\mathrm S}=\left(\frac{\theta^\theta\zeta^\zeta}
                              {2C_{\mathrm{sep}}}\right)^{N/4}.
\]
By Section~\ref{sec:thresholds}, the same formula with $C_*$ in place
of $C_{\mathrm{sep}}$ gives $a_E$. The two Gagliardo--Nirenberg inequalities
give $C_*\le C_{\mathrm{sep}}$. Equality would force $U_{\kappa_E}$ to
maximize both $J_0$ and $J_{\kappa_E}$, contrary to the observation
following Lemma~\ref{lem:joint}. Hence
\[
 \frac{a_{\mathrm S}}{a_E}
   =\left(\frac{C_*}{C_{\mathrm{sep}}}\right)^{N/4}<1 .
\]
If $0<a<a_{\mathrm S}$, the ground state and the mountain-pass solution
obtained in \cite[Theorem~1.3 and (5.11)]{Soave} have strictly ordered
energies. In view of the exact count and \eqref{eq:order}, they coincide, up
to translations, with $u^+(a)$ and $u^{-}(a)$, respectively.

\lead{The global branch of Jeanjean, Zhang and Zhong.}
Consider a connected subset of the curve whose frequencies cover
the positive half-line. By the frequency limits recalled after Proposition~\ref{th:param},
the ratios on this subset take arbitrarily small positive values and
arbitrarily large values. By connectedness they fill $(0,\infty)$.
Since $\kappa$ is injective, the subset is the entire curve.

For $g(s)=\mu s^{q-1}+s^{p-1}$, (G1)--(G2) of \cite{JZZ} hold with
exponents $q,p$, and (G3) was verified in the proof of
Proposition~\ref{prop:height}\textup{(ii)}. The connected set in
\cite[Section~8]{JZZ} projects onto all positive frequencies by
\cite[Theorem~6.6]{JZZ} for $N=1$ and by \cite[Lemma~7.3]{JZZ} for $N\ge2$.
The preceding argument therefore identifies this set with the entire curve.
Theorem~\ref{th:count}\textup{(i)} then gives the assertion about the maximal mass.
\end{proof}

% ----------------------------------------------------------------------

\section{The mountain-pass characterization}\label{sec:path}
Fix $0<a<a_+$. To prove that $u^{-}(a)$ is a mountain-pass solution
on $S_a$, we parametrize the solution curve by $A_p(v)=\norm{v}_p^p/p$.
This parameter also applies when both solutions lie in $\Pcal^+_{a,\mu}$.
As in Section~\ref{sec:order}, we vary $k$ at fixed mass and evaluate
the original energy $E_\mu=E_{\mu,1}$ along the resulting curve. Recall that
\[
 E_{\mu,k}(v)=E_{\mu,0}(v)-kA_p(v),\qquad
 E_{\mu,0}(v)=\frac12\norm{\nabla v}_2^2-\frac{\mu}{q}\norm{v}_q^q .
\]
For $a>0$, let $Z_a$ be the positive radial solution on $S_a$
of the equation with the lower power alone. By the sharp Gagliardo--Nirenberg
inequality and uniqueness for the pure-power equation \cite{Weinstein,baseKwong},
$Z_a$ minimizes $E_{\mu,0}$ on $S_a$.

\begin{lemma}[Parametrization at fixed mass]\label{lem:fixedY}
Let $N\ge1$, $a,\mu>0$ and $2<q<\bar{p}<p\le2^*$. Define $k_*$ by
$a k_*^{\alpha_0/2}=a_+$ as in Section~\ref{sec:order}. For each
$y>A_p(Z_a)$, there is a unique triple $(k,\omega,U)$ with $k>0$
and $U$ positive and centered such that
\[
 -\Delta U+\omega U=\mu U^{q-1}+k U^{p-1},\qquad
 \norm{U}_2=a,\qquad A_p(U)=y.
\]
Conversely, if $k>0$ and $U\in S_a$ is a centered positive solution
of the differential equation above for some $\omega\in\R$, then
$A_p(U)>A_p(Z_a)$. As $y$ increases from $A_p(Z_a)$ to infinity,
the solution first follows the open arc of constrained index zero,
with $k$ increasing from zero to $k_*$. It then follows the open
arc of constrained index one, with $k$ decreasing to zero. At the
common endpoint $k=k_*$, the constrained index is zero and the
radial constrained kernel is one-dimensional.
\end{lemma}
\begin{proof}
Section~\ref{sec:order} shows that the arcs meet at $k_*$ and gives
the sign of $A_p'$ on each arc. The scaling in Section~\ref{sec:order}
and Lemma~\ref{lem:stat} give the index and kernel at $k_*$.
It remains to determine the two limits as $k\downarrow0$.

On the arc of index zero the corresponding ratio $kA_p/A_q$ tends
to zero. Let $(t,v)$ be the normalized pair in \eqref{eq:v} after
the change of variables of Section~\ref{sec:order}. Then $t\to0$
and $v\to w_{N,q}$ in $H^1$ by Proposition~\ref{prop:height}.
In the original variables,
\[
 U(x)=\left(\frac{(1-t)\omega}{\mu}\right)^{1/(q-2)}v(\sqrt\omega\,x),
 \qquad
 a^2=\left(\frac{1-t}{\mu}\right)^{2/(q-2)}
      \omega^{2/(q-2)-N/2}\norm{v}_2^2 .
\]
Since $2/(q-2)-N/2>0$, $\omega$ converges to the frequency of $Z_a$
and $U\to Z_a$ in $H^1$.

On the index-one arc, Section~\ref{sec:order} gives
$A_p'/A_p\le-p\gamma_p/((p\gamma_p-2)k)$. Fix $b\in(0,k_*)$.
Integration from $k$ to $b$ yields
$A_p(U(k))\ge A_p(U(b))(b/k)^{p\gamma_p/(p\gamma_p-2)}$ for $0<k<b$.
Thus $A_p(U(k))\to\infty$ as $k\downarrow0$. Strict monotonicity
on each arc and continuity at $k_*$ give the asserted parametrization.
\end{proof}

A lower bound for the mountain-pass level follows from minimizing
$E_{\mu,0}$ at fixed $L^2$- and $L^p$-norms.

\begin{lemma}[Minimization at fixed $L^2$- and $L^p$-norms]\label{lem:barrier}
Let $N\ge1$, $a,\mu>0$ and $2<q<\bar{p}<p\le2^*$. For $y>A_p(Z_a)$,
let $(k,\omega,U)$ be the triple from Lemma~\ref{lem:fixedY} with
$A_p(U)=y$. Then
\[
        E_{\mu,0}(v)\ge E_{\mu,0}(U)\qquad \text{for every }v\in S_a
                \text{ such that }A_p(v)=y .
\]
\end{lemma}
\begin{proof}
\lead{The case $p<2^*$.}
Consider the larger admissible set $\{v\in S_a:A_p(v)\ge y\}$.
We prove that $E_{\mu,0}$ attains its infimum there and then use the
multiplier equation to show that every minimizer satisfies $A_p(v)=y$.

Since $q\gamma_q<2$, the Gagliardo--Nirenberg inequality gives
coercivity of $E_{\mu,0}$ on $S_a$. Symmetric decreasing rearrangement
and the tail estimate in Section~\ref{sec:joint} yield a minimizing
sequence converging to a nonnegative $v$ weakly in $H^1$ and strongly
in $L^q$ and $L^p$. Thus $A_p(v)\ge y$ and $E_{\mu,0}(v)$ is at most
the infimum. If $\norm{v}_2<a$, choose $0<t<1$ so that
$w(x)=t^{N/p}v(tx)$ belongs to $S_a$. Then $A_p(w)=A_p(v)$ and
\[
 \norm{\nabla w}_2^2=t^{2+2N/p-N}\norm{\nabla v}_2^2<\norm{\nabla v}_2^2,\qquad
 A_q(w)=t^{N(q/p-1)}A_q(v)>A_q(v).
\]
The inequalities are strict because $p<2^*$ and $q<p$, respectively.
Thus $w$ is admissible and $E_{\mu,0}(w)<E_{\mu,0}(v)$, contradicting
the definition of the infimum. It follows that $\norm{v}_2=a$ and
$v$ attains the infimum.

Now let $v$ be any minimizer. Passing to its modulus if necessary,
we may assume $v\ge0$. The differentials of $\mathcal M$ and $A_p$
are linearly independent at $v$. Otherwise, almost everywhere, $v$
would be either zero or a fixed positive constant. Its weak gradient
would then vanish almost everywhere, which is impossible for a nonzero
function in $L^2(\R^N)$. The multiplier rule on $S_a$ gives
\[
 -\Delta v+\omega v=\mu v^{q-1}+k v^{p-1},\qquad
 k\ge0,\qquad k\big(A_p(v)-A_p(U)\big)=0 .
\]
The identities in \eqref{eq:ids}, with $k\norm{v}_p^p$ in place of
$\norm{v}_p^p$, give $\omega>0$. The strong maximum principle gives $v>0$.
If $k=0$, then $v$ is a translate of $Z_a$, contrary to
$A_p(v)\ge y>A_p(Z_a)$. Hence $k>0$ and $A_p(v)=y$.
Lemma~\ref{lem:fixedY} identifies $v$ with $U$ up to translation.

\lead{The case $p=2^*$.}
Choose $\bar{p}<p_n\uparrow2^*$. For each $p_n$, take the centered solution
with coefficient one for the higher power and ratio $k\kappa(U)$. The change of scale in
Section~\ref{sec:order} gives a solution $U_n$ with coefficient $k$ and
$k\norm{U_n}_{p_n}^{p_n}/(p_n A_q(U_n))=k\kappa(U)$.
Section~\ref{sec:weighted} and continuity of dilations in $H^1$ give
$U_n\to U$ in $H^1$, $a_n:=\norm{U_n}_2\to a$ and
$\norm{U_n}_{p_n}^{p_n}\to\norm{U}_p^p$.
For each $v\in S_a$ with $A_p(v)=A_p(U)$, match the two norms of
$U_n$ by setting
\[
 v_n(x)=\frac{a_n}{a}\,t_n^{N/2}v(t_n x),\qquad
 t_n^{p_n\gamma_{p_n}}=
 \frac{\norm{U_n}_{p_n}^{p_n}}{(a_n/a)^{p_n}\norm{v}_{p_n}^{p_n}} .
\]
Then $\norm{v_n}_2=a_n$ and $\norm{v_n}_{p_n}=\norm{U_n}_{p_n}$.
As in Lemma~\ref{lem:joint}, dominated convergence gives $t_n\to1$,
hence $v_n\to v$ in $H^1$. Lemma~\ref{lem:fixedY} gives
$\norm{U_n}_{p_n}>\norm{Z_{a_n}}_{p_n}$, so the subcritical result
yields $E_{\mu,0}(v_n)\ge E_{\mu,0}(U_n)$. Passing to the limit
proves the inequality.
\end{proof}

\begin{proof}[Completion of the proof of Theorem~\ref{th:branches}]
Fix $0<a<a_+$, so $k_*>1$, and write $y^\pm=A_p(u^\pm(a))$.
On each regular arc from Lemma~\ref{lem:fixedY}, $U(k)$ is a
critical point of $E_{\mu,k}$ on $S_a$. Differentiating
$E_\mu=E_{\mu,k}+(k-1)A_p$ and using
$\partial_k E_{\mu,k}(U)=-A_p(U)$ gives
\begin{equation}\label{eq:pathder}
 \frac{\dd}{\dd k}E_\mu(U(k))=(k-1)\frac{\dd}{\dd k}A_p(U(k)).
\end{equation}
Thus $\dd E_\mu/\dd A_p=k-1$ on both open arcs.
By Lemma~\ref{lem:fixedY}, the two arcs form a continuous $H^1$-valued
curve parametrized by $y=A_p(U)$, including at their common endpoint.
As $y$ increases, $k$ crosses one first at $y^+$ and then at $y^-$. Hence $E_\mu$
decreases up to $y^+$, increases from $y^+$ to $y^-$ and then
decreases. Along the last part of the curve, $k\to0$ and $A_p\to\infty$.
The Pohozaev identity gives
\[
 E_\mu(U(k))=-\frac{2-q\gamma_q}{2}A_q(U(k))
           +\left(\frac{kp\gamma_p}{2}-1\right)A_p(U(k))
        \longrightarrow-\infty .
\]
Follow the curve from $u^+$ through $u^{-}$ to a point of energy below
$E^+(a)$. The resulting path belongs to $\Gamma_a$ and its maximum
energy is $E^-(a)$. Therefore $c_{\mathrm{path}}(a)\le E^-(a)$.

Conversely, if $v\in S_a$ and $A_p(v)\le A_p(Z_a)$, minimality of $Z_a$
and \eqref{eq:pathder} give
\[
 E_\mu(v)\ge E_{\mu,0}(Z_a)-A_p(Z_a)=E_\mu(Z_a)>E^+(a),
\]
since the curve extends continuously to $Z_a$ and the energy is strictly
decreasing up to $y^+$. If $A_p(Z_a)<A_p(v)\le y^-$, subtracting $A_p(v)$
from both sides of the inequality in Lemma~\ref{lem:barrier} and using
the above monotonicity gives $E_\mu(v)\ge E^+(a)$. Thus every
$\gamma\in\Gamma_a$ satisfies
\[
 A_p(\gamma(0))=y^+<y^-<A_p(\gamma(1)).
\]
By continuity, the path contains a point where $A_p=y^-$.
At such a point, Lemma~\ref{lem:barrier} gives
$E_\mu(\gamma(t))\ge E^-(a)$, which proves the reverse inequality.

\end{proof}

% ----------------------------------------------------------------------
\section{A common energy bound on the Pohozaev set}\label{sec:shape}
Throughout Sections~\ref{sec:shape}--\ref{sec:levels} assume
$2<q<\bar p<p\le2^*$. We use the coordinate
\[
 r(v)=\frac{xA_q(v)+yA_p(v)}{A_q(v)+A_p(v)}
     =\frac{x+y\kappa(v)}{1+\kappa(v)},\qquad
 x=\frac{q\gamma_q}{2},\quad y=\frac{p\gamma_p}{2},\quad h=y-x .
\]
For $0<\kappa<\infty$, this coordinate increases strictly and ranges over $(x,y)$. Write
$U(r)=U_{(r-x)/(y-r)}$, $a(r)=\norm{U(r)}_2$ and $E(r)=E_\mu(U(r))$.
Set $r_*=r(u_*)$, $\Lambda=x+y-1$ and $F=xy/\Lambda$.
With $K(v)=\norm{\nabla v}_2^2$ and $A=A_q(v)+A_p(v)$, the identities
on $\Pcal_{a,\mu}$ at $\xi=r(v)$ become
\begin{equation}\label{eq:ratio}
 K(v)=2\xi A,\qquad E_\mu(v)=(\xi-1)A,\qquad
 \Phi(v)=4\Lambda(F-\xi)A .
\end{equation}
In particular, \eqref{eq:zeros} gives $r_*<F<1$ and
$a_+=a(r_*)$, $a_F=a(F)$, $a_E=a(1)$. We write $r^\pm=r(u^\pm(a))$,
so $r^+\le r_*\le r^-$ with equality only at $a_+$.

\subsection{The interpolation function}
For $j=q,p$ put $x_j=N(j-2)/4$ and define
\[
 L_j(v)=\log\frac{\norm{v}_j^j/j}{K(v)^{x_j}\norm{v}_2^{j-2x_j}},
 \qquad \mathcal H_r(v)=\frac{y-r}{h}L_q(v)+\frac{r-x}{h}L_p(v),
 \qquad \ell(r)=\sup_{v\ne0}\mathcal H_r(v).
\]
The supremum is over real $H^1$ functions. Write
$T(v)=(L_p(v)-L_q(v))/h$ for the slope of $r\mapsto\mathcal H_r(v)$.
For $x<r<y$,
$\mathcal H_r$ is a positive multiple of $\log J_{(r-x)/(y-r)}$
plus a constant. By Lemma~\ref{lem:joint}, $U(r)$ is its unique
maximizer up to the stated symmetries and scalings. The function
$\ell$ has finite endpoint values and is continuous at both endpoints.
Indeed, interpolating between the two endpoint suprema gives an upper
bound, while testing on each fixed profile gives the reverse limit
inequality. The argument also applies at $y$ when $p=2^*$, even in
the absence of an optimizer.

Recall $\theta=(y-1)/h$ and $\zeta=(1-x)/h$ from
Section~\ref{sec:thresholds}. Put
\[
 \begin{aligned}
 k(r)&=\zeta\log\frac{r-x}{h}+\theta\log\frac{y-r}{h}-\log(2r),\\
 \chi(r)&=\theta\log\mu+\ell(r)+(1-r)\ell'(r),\qquad W(r)=\ell''(r).
 \end{aligned}
\]
\begin{lemma}\label{lem:shape}
On $(x,y)$ one has $W>0$ and
\begin{equation}\label{eq:fslope}
 \frac4N\log a(r)=k(r)-\chi(r),\qquad
 k'(r)=\frac{\Lambda(F-r)}{r(r-x)(y-r)},\qquad \chi'(r)=(1-r)W(r).
\end{equation}
Also $\chi(x+)=\theta\log\mu+\mathcal H_1(w_{N,q})$ and
\begin{equation}\label{eq:fthreshold}
 \chi(1)=\log C_*,\qquad
 a_0=a_E\exp\left(\frac N4[k(F)-k(1)]\right).
\end{equation}
\end{lemma}
\begin{proof}
Let $Q=Q(r)$ be the frequency-one profile in \eqref{eq:v} associated
with $U(r)$. Section~\ref{sec:weighted} gives analytic dependence
of the profile in $H^1$ and of its nonlinear integrals.
Since $Q$ also maximizes $\mathcal H_r$, differentiation gives
\[
 \ell'=T(Q),\qquad
 D_v^2\mathcal H_r(Q)[Q_r,\cdot]=-D_v T(Q),\qquad
 W=-D_v^2\mathcal H_r(Q)[Q_r,Q_r]\ge0 .
\]
Equality would give $D_v T(Q)=0$ by polarization of the nonpositive
Hessian. Together with $D_v\mathcal H_r(Q)=0$, this would force both
pure-power first variations to vanish. The argument after
Lemma~\ref{lem:joint} rules this out. Thus $W>0$.

Since $\mathcal H_r+(1-r)T=\mathcal H_1$, we have
$\chi(r)=\theta\log\mu+\mathcal H_1(U(r))$. Substitution of
\eqref{eq:ratio} proves the first identity in \eqref{eq:fslope}.
The other two follow by differentiation. As $r\downarrow x$, $Q$
converges to $w_{N,q}$ in $H^1$ by Proposition~\ref{prop:height}.
Finally $\exp(\mathcal H_1+\theta\log\mu)$ is the quotient defining
$C_*$ in Section~\ref{sec:thresholds}, giving \eqref{eq:fthreshold}.
\end{proof}

\subsection{The sign of the derivative on both parts}
For fixed $a$ and $\xi\in(x,y)$ set $z=k(\xi)-(4/N)\log a$.
For a function $v$ of mass $a^2$ with $r(v)=\xi$, the Pohozaev
constraint is equivalent to the equality in
\begin{equation}\label{eq:interline}
 z=\mathcal H_1(v)+\theta\log\mu,\qquad
 z+(t-1)T(v)\le\ell(t)+\theta\log\mu,\quad x\le t\le y.
\end{equation}
The inequality then follows from the definition of $\ell$.
Any nonzero profile can be rescaled to lie in $S_a$ with coordinate $\xi$ without changing
$L_q,L_p$. In fact, replacing $v$ by $b v(d\,\cdot)$ requires
\begin{equation}\label{eq:rpath}
 b^{p-q}=\frac{\xi-x}{(y-\xi)\kappa(v)},\qquad
 d^{N/2}=\frac{b\norm{v}_2}{a}.
\end{equation}
By the range of the quotient defining $C_*$, the admissible
coordinates are exactly those with $z\le \chi(1)$. If $a<a_0$, they
form two intervals separated by a gap containing $F$. If $a\ge a_0$,
the whole interval $(x,y)$ is admissible.

On the Pohozaev set, for $\xi\ne1$,
\[
 \log|E_\mu(v)|=B_a(\xi)-T(v),\qquad
 B_a(\xi)=\log\frac{|1-\xi|}{2\xi}
   +\frac1h\log\frac{\mu(\xi-x)}{y-\xi}
   -\left(\frac4N-2\right)\log a .
\]
One checks that $B_a'(\xi)=k'(\xi)/(1-\xi)$. For $\xi<1$ the
energy is negative and a lower bound on $T$ gives a lower bound on
the energy. For $\xi>1$ we need an upper bound on $T$. Accordingly set
\[
 T_a(\xi)=
 \begin{cases}
 \displaystyle\sup_{x\le t<1}\frac{\ell(t)+\theta\log\mu-z}{t-1},
   &\xi<1,\\[6pt]
 \displaystyle\inf_{1<t\le y}\frac{\ell(t)+\theta\log\mu-z}{t-1},
   &\xi>1.
 \end{cases}
\]
By \eqref{eq:interline},
\begin{equation}\label{eq:touch}
 E_\mu(v)\ge D_a(\xi):=\operatorname{sgn}(\xi-1)
       \exp\big(B_a(\xi)-T_a(\xi)\big),\qquad D_a(1):=0
\end{equation}
whenever the respective coordinates are admissible.

\begin{lemma}\label{lem:envelope2}
The bound $D_a$ is continuous on the admissible set. Where $z<\chi(1)$
and $\xi\ne1$ it satisfies
\begin{equation}\label{eq:envelopeslope}
 \operatorname{sgn} D_a'(\xi)
   =\operatorname{sgn}\big[(F-\xi)(a(\xi)-a)\big].
\end{equation}
For $0<a\le a_+$ the bound is sharp at $r^\pm$ and, when admissible,
at $F$. At each of these coordinates the minimizing profile is
unique up to sign and translation.
\end{lemma}
\begin{proof}
The derivative in $t$ of the quotient defining $T_a$ is
$(z-\chi(t))/(t-1)^2$. By \eqref{eq:fslope}, $\chi$ increases strictly
up to $1$ and decreases strictly thereafter. For $z<\chi(1)$, the
extremizer $R$ is the root of $\chi(R)=z$ on the relevant side of
$1$ if such an interior root exists. Otherwise it is the outer
endpoint on that side. In either case $R$ varies continuously on
each side. At $z=\chi(1)$, set $R=1$ and $T_a=\ell'(1)$ by
continuity. At an interior extremum, $T_a=\ell'(R)$. These formulas
show that $T_a$ remains bounded near an admissible $\xi=1$, so
$D_a$ is continuous there.

For $z<\chi(1)$, compare the quotients at two nearby coordinates,
using each extremizer in turn. The difference quotient for $T_a$
lies between the two difference quotients obtained by holding $t$
fixed at these extremizers. Thus $T_a'=k'(\xi)/(1-R)$, even when
the extremizer reaches an outer endpoint, and
\[
 \frac{D_a'(\xi)}{D_a(\xi)}
      =k'(\xi)\frac{\xi-R}{(1-\xi)(1-R)} .
\]
Now $z-\chi(\xi)=(4/N)\log(a(\xi)/a)$ has the sign of $R-\xi$ to the
left of $1$ and of $\xi-R$ to the right, including when the extremizer
is an outer endpoint. This proves \eqref{eq:envelopeslope}.

For $\xi\ne1$ and $x<R<y$, normalizing $U(R)$ by
\eqref{eq:rpath} gives equality since $\chi(R)=z$. Conversely equality
requires a maximizer of $\mathcal H_R$. When $z=\chi(1)$ this follows
directly from the equality in \eqref{eq:interline}. At $r^\pm\ne1$
one has $R=r^\pm$, and $r^\pm=1$ implies $a=a_E$ and $z=\chi(1)$.
At $F$, for $a_0\le a\le a_+$,
\begin{equation}\label{eq:boundF}
 \chi(1)\ge k(F)-\frac4N\log a\ge k(F)-\frac4N\log a_+
       > \chi(r_*)>\chi(x+).
\end{equation}
Hence $r_*<R\le1$. Uniqueness follows from Lemma~\ref{lem:joint}
and \eqref{eq:rpath}.
\end{proof}

% ----------------------------------------------------------------------

\Needspace{10\baselineskip}
\section{Comparison and attainment of the Pohozaev levels}\label{sec:levels}
\subsection{The two changes of minimizer}\label{sec:changes}
\begin{proof}[Proof of Theorem~\ref{th:levels} for $0<a\le a_+$]
Section~\ref{sec:geo} gives the signs of the energy and fiber curvature on both solution branches.
For $a_0\le a\le a_+$, Lemma~\ref{lem:envelope2} gives the unique
positive centered minimizer $v_{F,a}$ at $F$. Since its coordinate
fixes the ratio $\kappa_F$, it solves \eqref{eq:main} exactly at
$a=a_F$, where it is $u^-(a_F)$. By \eqref{eq:boundF}, the extremizer
$R$ stays in $(x,1]$ for $\xi$ near $F$. The profiles obtained by normalizing
$U(R)$ as in \eqref{eq:rpath} attain equality and converge to $v_{F,a}$
in $H^1$ as $\xi$ approaches $F$ from either side, even when $a=a_0$.

\lead{The two open parts.}
To the left of $F$, \eqref{eq:envelopeslope} shows that the bound
decreases strictly up to $r^+$ and increases strictly from $r^+$ while
$\xi<r^-$. If $r^-<F$, it decreases strictly again beyond $r^-$.
At $a=a_+$, it decreases on both sides of the double root. Thus the
only candidates for the minimum on the left are $r^+$ and, when
admissible, the endpoint $F$. To the right of $F$, the bound decreases
up to $r^-$ and then increases if $r^->F$. It increases throughout
if $r^-\le F$. These comparisons apply on the respective admissible
intervals and extend by continuity to $\xi=1$ and $z=\chi(1)$. When
$r^-<F$, strict decrease from $r^-$ to $F$ gives $E^->m^0$.

The sharpness and equality cases in Lemma~\ref{lem:envelope2},
together with the two approximations at $F$, now give
\eqref{eq:levelmin}. In particular $m^-$ is attained precisely for
$a<a_F$, and $E^--m^0$ changes sign only at $a_F$ on $[a_0,a_+]$.
Since $E^+\le E^-$ by Theorem~\ref{th:branches}, $m_{\mathcal P}=m^+$.
It remains to locate the crossing of $E^+$ and $m^0$. For
$a_0\le a\le a_F$ we already have $E^+<E^-\le m^0$.

\lead{A comparison along the mass curve.}
When $r<1$ and $a_0<a(r)\le a_+$, let $R=R(r)\in(r_*,1)$ be the
extremizer at $F$ for mass $a(r)^2$. By \eqref{eq:fslope},
\begin{equation}\label{eq:rcond}
 \chi(R)-\chi(r)=k(F)-k(r),\qquad R\ge r ,
\end{equation}
with equality only for $r=F$. Put $P(v)=k'(v)/(1-v)$ for $x<v<1$.
Since $T_a(F)=\ell'(R)$ for $a=a(r)$, \eqref{eq:touch} gives
\begin{equation}\label{eq:logratio}
 \mathcal L(r):=\log\frac{-m^0(a(r))}{-E(r)}
   =\int_r^F P(v)\dd v-\int_r^{R(r)}W(v)\dd v .
\end{equation}
Differentiate using $\chi'(R)R'=\chi'(r)-k'(r)$ to obtain
\begin{equation}\label{eq:transition}
 \mathcal L'(r)=\frac{R-r}{(1-R)(1-r)}[k'(r)-\chi'(r)] .
\end{equation}
This identity holds at $r_*$ as well, since it does not involve
an inverse of $a(r)$. On $[r_*,F]$ the function $\mathcal L$ decreases
strictly to zero, so $\mathcal L(r_*)>0$. At $r^+(a_F)$ it is negative.
On $(r^+(a_F),r_*)$ it is strictly increasing. Thus it has exactly
one zero $r_G$ there. Define $a_G=a(r_G)$. We obtain
$a_F<a_G<a_+$. For $a_0<a\le a_+$, $\mathcal L(r^+(a))$ has the sign
of $E^+(a)-m^0(a)$ since both energies are negative. This gives the
entries in Table~\ref{tab:attain} for $0<a\le a_+$.

\lead{Order of contact.}
At $F$, \eqref{eq:rcond} gives
$R-r\sim -k''(F)(F-r)^2/(2\chi'(F))$. Hence
$\mathcal L(r)\sim-k''(F)(F-r)^3/[6(1-F)^2]$ by
\eqref{eq:transition}. Since $a'(F)<0$ and
$E(r)-m^0(a(r))=(-E(r))(\exp(\mathcal L(r))-1)$, this gives the
first relation in \eqref{eq:contacts}. The second follows from
$\mathcal L'(r_G)>0$ and $a'(r_G)>0$. In particular
$(m^0)'(a_F)=-a_F\omega^-(a_F)$ and
$(m^0)'(a_G)<-a_G\omega^+(a_G)$ by Section~\ref{sec:order}.
\end{proof}

\begin{proposition}[Recovery of the thresholds from the mass curve]\label{prop:recover}
The pair $(r_G,R_G)$, where $R_G=R(r_G)$, is the unique pair satisfying
$x<r_G<r_*<R_G<F$ and
\begin{equation}\label{eq:balance}
 \int_{r_G}^F v^j P(v)\dd v
    =\int_{r_G}^{R_G}v^j W(v)\dd v,\qquad j=0,1 .
\end{equation}
Equivalently, for $a_F<a<a_+$ take $r=r^+(a)$ and determine
$R\in(r_*,F)$ by
\begin{equation}\label{eq:recover}
 a=a(R)\exp\left(\frac N4[k(F)-k(R)]\right).
\end{equation}
Then $a=a_G$ if and only if
\begin{equation}\label{eq:areaonly}
 \int_r^R\frac{\log(a(v)/a)}{(1-v)^2}\dd v
 =\frac N4\int_R^F\frac{k(F)-k(v)}{(1-v)^2}\dd v .
\end{equation}
Together with $a_E=a(1)$, \eqref{eq:fthreshold}, $a_F=a(F)$ and
$a_+=\max a(r)$ this characterizes all five thresholds using only the
mass curve and the exponents.
\end{proposition}
\begin{proof}
By \eqref{eq:boundF} and $a_G>a_F$, $\chi(r_*)<\chi(R_G)<\chi(F)$.
By \eqref{eq:rcond}, the two integrals in \eqref{eq:logratio} agree
after insertion of the weight $1-v$. This equality and $\mathcal L(r_G)=0$
give \eqref{eq:balance}. Conversely, any pair in the stated range that
satisfies the moment equations also satisfies \eqref{eq:rcond}, with
$a_F<a(r)<a_+$, and makes $\mathcal L$ vanish. This proves uniqueness.
The right side of \eqref{eq:recover} has logarithmic derivative
$-N\chi'(R)/4<0$ and ranges from a value above $a_+$ to $a_F$.
Equation \eqref{eq:recover} is equivalent to \eqref{eq:rcond}.
Split the first integral in \eqref{eq:logratio} at $R$ and use
$P-W=(4/N)(\log a)'/(1-v)$ on $[r,R]$. Integration by parts then
gives \eqref{eq:areaonly} when $\mathcal L=0$. The boundary terms at
$R$ cancel by \eqref{eq:recover}, so the converse also holds.
\end{proof}

\subsection{Pohozaev levels for \texorpdfstring{$a>a_+$}{a > a+}}
\begin{proof}[Completion of the proof of Theorem~\ref{th:levels}]
Suppose $a>a_+$ and write $z_F=k(F)-(4/N)\log a<\chi(1)$.
We prove that
\begin{equation}\label{eq:fourlevels}
 m_{\mathcal P}(a)=m^+(a)=m^-(a)=m^0(a)<0
\end{equation}
and that the full minimum is attained only on $\Pcal^0_{a,\mu}$.

\lead{Approximation from both sides.}
Every $v\in\Pcal^0_{a,\mu}$ can be approximated in $H^1$ by
profiles from each open part. For fixed $\varepsilon>0$ add
$\varepsilon h_n$, where $h_n\rightharpoonup0$ in $H^1$,
$K(h_n)\to1$ and $\norm{h_n}_j\to0$ for $j=2,q,p$. One can take
a smooth compactly supported bump times $\sin(nx_1)/n$ with a
constant normalization. Then
\[
 \mathcal H_1(v+\varepsilon h_n)\longrightarrow
 \mathcal H_1(v)-\log\left(1+\frac{\varepsilon^2}{K(v)}\right).
\]
Choosing a diagonal sequence as $\varepsilon\downarrow0$ gives
profiles converging to $v$ with strictly smaller $\mathcal H_1$.
As $k$ has its strict maximum at $F$, \eqref{eq:interline} gives
two nearby coordinates on opposite sides of $F$. Both converge to
$F$ and the two normalizations in \eqref{eq:rpath} tend to the
identity. Hence $m^\pm\le m^0$.

\lead{The case $z_F>\chi(x+)$.}
The extremizer for $D_a(F)$ lies in $(x,1)$, so the equality
argument of Lemma~\ref{lem:envelope2} gives a unique minimizer at
$F$ up to sign and translation. Since $a(\xi)<a$ everywhere,
\eqref{eq:envelopeslope} makes $F$ the strict minimum of $D_a$.
This proves \eqref{eq:fourlevels} and the attainment statements in
this case. By \eqref{eq:boundF} this range includes a right
neighborhood of $a_+$.

\lead{A relaxed problem for $z_F\le \chi(x+)$.}
Recall from \eqref{eq:zeros} that
$\kappa_F=(F-x)/(y-F)=x(1-x)/(y(y-1))$. Set
\[
 C=2(x+y\kappa_F),\qquad
 e_F=(1-x)-(y-1)\kappa_F=(1-F)(1+\kappa_F)>0 .
\]
On $S_a$, the conditions for membership in $\Pcal^0_{a,\mu}$ are
$K=CA_q$ and $A_p=\kappa_F A_q$, with energy $-e_F A_q$. We maximize
$A_q$ under the relaxed constraints
\begin{equation}\label{eq:relax}
 \mathcal M(v)\le a^2,\qquad K(v)\le C A_q(v),\qquad
 A_p(v)\le \kappa_F A_q(v).
\end{equation}
The supremum is positive because $F$ is admissible. It is finite,
and maximizing sequences are bounded in $H^1$, by the estimate
$A_q(v)\le C_a K(v)^x$ with $x<1$. Schwarz rearrangement preserves
the constraints. The tail bound and local compactness used in
Lemma~\ref{lem:joint} give a strongly convergent subsequence in
$L^q$ after rearrangement, including for $N=1$. Weak lower
semicontinuity of $\mathcal M,K,A_p$ gives a nonnegative maximizer
$v$. This argument does not require strong convergence in $L^{2^*}$.

All three constraints are active at $v$. If the first were strict,
$v(\cdot/L)$ for $L>1$ close to one would increase $A_q$ while
preserving feasibility. If the second were strict, $v$ would maximize
$A_q$ locally under $\mathcal M=a^2$ and, if active, $A_p-\kappa_F A_q=0$.
The active constraint differentials are independent, and the
multiplier equation would read
\[
 (1+\kappa_F\nu)\mu v^{q-1}=2\lambda v+\nu v^{p-1}
\]
with $\nu=0$ if the last constraint is inactive. The functions
$v,v^{q-1},v^{p-1}$ are linearly independent. A nontrivial relation
would force $v$ to take only finitely many values and hence to have
zero gradient almost everywhere, contrary to $v\ne0$. This proves
the independence of the constraint differentials and rules out the
multiplier identity.

If the last constraint were strict, we could normalize each nearby profile
first to $\mathcal M=a^2$ and then, by mass-preserving dilation, to
$K=CA_q$. The normalization is continuous since $x<1$. Under these
two constraints, $A_q^{1-x}=\mu C^x a^{q-2x}\exp L_q$. Thus $v$ would be a local
maximizer of $L_q$. Its Euler equation rescales to the pure
lower-power equation since $q-2x>0$. Positivity and pure-power
uniqueness make $v$ a rescaling of $w_{N,q}$. By Lemma~\ref{lem:shape}
and $k(F)=\log(\kappa_F^\zeta/C)$ this would imply
\[
 \chi(x+)=\mathcal H_1(v)+\theta\log\mu
  =\log\frac{(A_p(v)/A_q(v))^\zeta}{Ca^{4/N}}
  <\log\frac{\kappa_F^\zeta}{Ca^{4/N}}=z_F ,
\]
a contradiction. This also covers $z_F=\chi(x+)$. The relaxed maximum
$Q_{\max}$ is therefore attained on $\Pcal^0_{a,\mu}$ and
$m^0=-e_F Q_{\max}$.

\lead{Comparison on both open parts.}
For any $v\in\Pcal_{a,\mu}$ define
\[
 \alpha=\frac{A_p(v)}{\kappa_F A_q(v)},\quad
 \rho=\frac{K(v)}{CA_q(v)}=1-\zeta+\zeta\alpha,\quad
 t=\rho^{-1/[2(1-x)]},\quad w(z)=t^{N/2}v(tz).
\]
Here $y\kappa_F/(x+y\kappa_F)=\zeta$. The inequality $\alpha^\zeta\le\rho$ gives
\[
 K(w)=CA_q(w),\qquad
 \frac{A_p(w)}{\kappa_F A_q(w)}=\alpha\rho^{-1/\zeta}\le1,\qquad
 \mathcal M(w)=a^2 .
\]
Thus $w$ satisfies \eqref{eq:relax}. By strict convexity and the
tangent at $\rho=1$,
\[
 \frac{-E_\mu(v)}{e_F A_q(v)}
   =\frac{1-x\rho}{1-x}\le\rho^{-x/(1-x)}
   =\frac{A_q(w)}{A_q(v)} .
\]
Equality requires $\rho=1$, equivalently $\xi=F$. It follows that
$E_\mu(v)\ge-e_F A_q(w)\ge-e_F Q_{\max}=m^0$ with strict
inequality on both open parts. The two approximations at $F$ give
\eqref{eq:fourlevels} and the asserted nonattainment. Together with
the comparisons for $a\le a_+$ and the sign of $E^-$, this proves
all four equivalences in \eqref{eq:rays}.
\end{proof}

For $0<a<a_F$, the radial solution $u^-(a)$ attains $m^-(a)$.
For $a_F\le a\le a_+$, normalize $U(R)$ by \eqref{eq:rpath} as in
Section~\ref{sec:changes}. By \eqref{eq:ratio}, the resulting radial
profiles belong to $\Pcal^-_{a,\mu}$ for $\xi>F$ sufficiently close
to $F$. As $\xi\downarrow F$, they converge in $H^1$ to $v_{F,a}$,
whose energy is $m^0(a)=m^-(a)$. Thus for $0<a\le a_+$ the infimum
defining $m^-(a)$ is unchanged when restricted to radial functions.

In particular, for $0<a<a_{\mathrm S}$ and
$p<2^*$, the levels $m(a,\mu)$ and $\sigma(a,\mu)$ in
\cite[Proposition~1.12(1)]{Soave} are $m^+(a)<0$ and $m^-(a)>0$,
respectively, by Corollary~\ref{cor:comparison}. The characterization
on the whole negative part also appears in \cite[p.~180]{QZ} under
the assumptions of Theorem~1.1(I) therein.

\subsection{Critical values and extremal parameters at fixed mass}
\begin{corollary}\label{cor:realgs}
In the mixed case, for $0<a\le a_+$, the level $m_{\mathcal P}(a)$
is a constrained critical value exactly when $a\le a_G$. Its only
critical points are then $u^+(a)$ up to sign and translation.
\end{corollary}
\begin{proof}
Every constrained critical point lies in $\Pcal_{a,\mu}$. The only
other candidate in Table~\ref{tab:attain} is $v_{F,a}$ for $a\ge a_G$,
which cannot solve \eqref{eq:main} since $a_G>a_F$.
\end{proof}

\begin{corollary}[The question of Liu and Wu]\label{rem:LW}
Let $N\ge3$, $2<q<\bar p$, $p=2^*$ and fix $m=a^2>0$.
Write $m^i(a;\mu)$ for the levels at coefficient $\mu$, and
$\mu_i(m)$ for the coefficients in \eqref{eq:coeff}. Then
\begin{equation}\label{eq:coefficientRays}
 \begin{aligned}
 \{\mu>0:m^-(a;\mu)=m^0(a;\mu)\}&=[\mu_F(m),\infty),\\
 \{\mu>0:m^+(a;\mu)=m^0(a;\mu)\}&=[\mu_G(m),\infty).
 \end{aligned}
\end{equation}
Consequently, with the suprema as defined in \cite[v1, p.~6]{LW},
\[
 \mu^*_{m,+}=\mu^*_{m,-}=+\infty,\qquad
 0<\widehat\mu_{m,**}=\mu_+(m)<\infty ,
\]
where $\widehat\mu_{m,**}$ denotes the threshold for positive
solutions. In particular the three parameters in the open question
of \cite[v1, p.~6]{LW} cannot coincide.
\end{corollary}
\begin{proof}
In \cite{LW}, $a$ denotes the mass $m=\norm{u}_2^2$. At $p=2^*$ the scaling in
Section~\ref{sec:norm} preserves energies and fiber derivatives and
multiplies the $L^2$-norm by $\mu^{-\beta_0/2}$, where $2/\beta_0=q(1-\gamma_q)$.
Thus \eqref{eq:rays} gives \eqref{eq:coefficientRays}. The two equalities
first hold at $\mu_F(m)$ and $\mu_G(m)$, respectively.
By \cite[Proposition~2.1(b) and Theorem~1.4]{LW} and
Section~\ref{sec:thresholds}, the first degenerate fiber occurs at
\[
 \mu_m^*=\mu_0(m)=\left(\frac{a_0(1)}{\sqrt m}\right)^{q(1-\gamma_q)}
 <\mu_F(m)<\mu_G(m)<\mu_+(m).
\]

For clarity, let $\delta_q=q(1-\gamma_q)>0$ and set
$t=\mu\omega^{-\delta_q/2}$ and
$u(z)=\omega^{(N-2)/4}v(\sqrt{\omega}\,z)$.
The transformed equation and its Pohozaev identity give
\[
 -\Delta v+v=tv^{q-1}+v^{2^*-1},\qquad
 \norm{v}_2^2=(1-\gamma_q)t\norm{v}_q^q .
\]
Since $m=\omega^{-1}\norm{v}_2^2$, the mass constraint is equivalent to
\[
 t^{-2/\delta_q-1}=\frac{1-\gamma_q}{m\mu^{2/\delta_q}}\norm{v}_q^q .
\]
These are (1.7) and (1.6) of \cite[v1]{LW}. Considering all positive
pairs $(t,v)$ makes the correspondence reversible without assuming
uniqueness for fixed $t$. When there are two positive normalized
solutions up to translations, Theorem~\ref{th:branches} gives distinct
frequencies and hence distinct values of $t$. By Theorem~\ref{th:count}\textup{(i)} and
\eqref{eq:coeff} there are exactly two positive solutions up to
translations for $0<\mu<\mu_+(m)$, one at $\mu_+(m)$ and none
above it, as conjectured after \cite[Remark~1.1]{LW}.
\end{proof}

For $\mu_F(m)<\mu<\mu_+(m)$ the mountain-pass level exceeds $m^-$.
For $\mu_G(m)<\mu\le\mu_+(m)$ every positive solution has energy
strictly above the minimum on the whole Pohozaev set.

% ----------------------------------------------------------------------

\section{Real normalized ground states and sign-changing solutions}\label{sec:nodal}
For $N=1$, any nontrivial real solution has constant sign. At any
zero, the first integral would force the derivative to vanish as
well. Uniqueness for the initial value problem would then give the
zero solution. Theorems~\ref{th:count} and~\ref{th:branches} therefore
imply Theorem~\ref{th:realgs} in dimension one.

In the rest of this section let $N\ge2$ and $2<q<\bar p<p\le 2^*$.
We retain the notation $A_q,A_p$ of Section~\ref{sec:moment} and set
\[
 K(v)=\norm{\nabla v}_2^2,\qquad
 x=\frac{q\gamma_q}{2},\quad y=\frac{p\gamma_p}{2},\quad
 c=\frac2N,\quad \delta=1-c,\quad b=1-\delta x,\quad d=1-\delta y .
\]
Here $0<x<1<y$, $q=2(1+cx)$, $p=2(1+cy)$, $0<b\le1$ and
$0\le d\le1$. In particular, $d=0$ if $p=2^*$, and $b=d=1$
if $N=2$. The equation for a real critical point $w$ on $S_a$ is
\begin{equation}\label{eq:nodal-real}
 -\Delta w+\omega w=\mu|w|^{q-2}w+|w|^{p-2}w\qquad\text{in }\R^N .
\end{equation}
By \eqref{eq:ids},
\begin{equation}\label{eq:nodal-ids}
 K(w)=2xA_q(w)+2yA_p(w),\qquad
 \omega a^2=2bA_q(w)+2dA_p(w)>0,\qquad
 E_\mu(w)+\frac{\omega a^2}{2}=\frac{K(w)}N .
\end{equation}

\subsection{A comparison profile}
Let $Z_a$ be the pure lower-power minimizer on $S_a$ introduced
in Section~\ref{sec:path}. For $t>0$ set
$Z_{a,t}(z)=t^{N/2}Z_a(tz)$. Whenever $P_\mu(Z_{a,t})=0$
has two positive roots, let $V_a$ denote the profile at the smaller root.

\begin{proposition}[Energy of sign-changing solutions]\label{prop:nodal}
If $V_a$ is defined, every sign-changing critical point $w$ of
$E_\mu|_{S_a}$, regardless of symmetry or the number of nodal domains, satisfies
\begin{equation}\label{eq:nodal-gap}
                             E_\mu(w)>E_\mu(V_a).
\end{equation}
\end{proposition}

\begin{proof}[Proof of Theorem~\ref{th:realgs} for $N\ge2$ assuming Proposition~\ref{prop:nodal}]
Fix $0<a\le a_+$. As $t$ increases, $\kappa(Z_{a,t})=
t^{2(y-x)}\kappa(Z_a)$ increases from zero to infinity. Thus
$\xi=r(Z_{a,t})$ increases through the interval $(x,y)$. Since $Z_a$
is a rescaling of $w_{N,q}$, Lemma~\ref{lem:shape} and
\eqref{eq:interline} show that $P_\mu(Z_{a,t})=0$ is equivalent to
\[
 k(\xi)-\frac4N\log a=\chi(x+).
\]
The left side tends to $-\infty$ at both ends, has its only
stationary point at $F$, and equals $\chi(r^+)>\chi(x+)$ at
$r^+=r(u^+(a))\le r_*<F$. Thus there are two simple roots, and the
smaller one, $\xi_0$, satisfies $\xi_0<r^+$. By
\eqref{eq:envelopeslope}, the bound $D_a$ decreases strictly from
$\xi_0$ to $r^+$. Combining $E_\mu(V_a)\ge D_a(\xi_0)$ and
$D_a(r^+)=E^+(a)$ with the energy identity at the smaller root gives
\begin{equation}\label{eq:nodal-pos}
               E^+(a)<E_\mu(V_a)<0 \qquad(0<a\le a_+).
\end{equation}
In particular, for $a_G<a\le a_+$ and any sign-changing critical
point $w$, Theorem~\ref{th:levels} and \eqref{eq:nodal-gap} yield
\[
       m_{\mathcal P}(a)=m^0(a)<E^+(a)<E_\mu(V_a)<E_\mu(w).
\]
By \eqref{eq:nodal-gap} and \eqref{eq:nodal-pos}, no sign-changing
solution can be a ground state for $0<a\le a_+$. By the strong
maximum principle, every nontrivial solution of one sign is either
strictly positive or strictly negative. Theorems~\ref{th:count}
and~\ref{th:branches} therefore give uniqueness of the ground state
up to sign and translation, including at $a=a_+$.
The first root is simple and $Z_a$ depends continuously on $a$
by pure-power scaling. Thus $V_a$ and $u^+(a)$ are continuous
in $H^1$ on $[a_G,a_+]$, and we can take
\[
 \eta=\min_{a_G\le a\le a_+}
      \big[E_\mu(V_a)-E^+(a)\big]>0 .\qedhere
\]
\end{proof}

\subsection{Comparison of interpolation constants}
For $2\le j<\infty$ put $\sigma_j=N(j-2)/4$. For $0\ne v\in H^1\cap L^j$ set
\[
 \mathcal G_j(v)=\frac{\norm{v}_j^j}{K(v)^{\sigma_j}\mathcal M(v)^{1-\delta\sigma_j}},
 \qquad G_j=\mathcal G_j(e^{-|\cdot|^2/2})
      =\left(\frac{2}{\pi N}\right)^{\sigma_j}
                    \left(\frac j2\right)^{-N/2}.
\]
The constant needed to compare the upper power with the lower-power
profile $Z=Z_a$ is
\[
             R=\frac{\sup_{v\ne0}\mathcal G_p(v)}{\mathcal G_p(Z)}.
\]

\begin{lemma}\label{lem:nodal-gn}
One has $R<2^{cy}$ if $N\ge3$, or if $N=2$ and $1<y\le3$.
For $N=2$ and any $y>1$ one also has $R\le(1+y)^{y+2}/4^y$.
\end{lemma}

\begin{proof}
\lead{Moments of a pure-power optimizer.}
For $2<s<2^*$, let $Q$ be a positive radial optimizer of $\mathcal G_s$
\cite{Weinstein}, scaled to solve $-\Delta Q+Q=Q^{s-1}$.
We first prove that
\begin{equation}\label{eq:nodal-conv}
                   F_Q(j)=\log\frac{\mathcal G_j(Q)}{G_j}
          \quad\text{is convex for } j\ge2 .
\end{equation}
The quotient $\mathcal G_j$ is invariant under multiplication by a
nonzero constant and under spatial dilation. Rearrangement allows us to
take $Q$ nonincreasing, since it preserves all moments and any strict
decrease in $K$ would contradict optimality at $s$. In fact, $Q'<0$
for $r>0$. A zero of $Q'$ there would also give $Q''=0$, hence $Q=1$
by the radial equation. Uniqueness for the initial value problem would
then force the solution to be constant. Elliptic regularity and exterior
comparison give smoothness and exponential decay, so all the moments
used below are finite.
Set $D=r\partial_r$, $Y=-D\log Q$, $H=DY$, $\rho=r^NQ^2$ and
$U=(s-2)Q^{s-2}$. As in the proof of \eqref{eq:zupper}, the radial equation gives
\[
 H=Y^2-(N-2)Y+r^2(Q^{s-2}-1),\qquad
 D\!\left[\frac{\rho}{r^2}(H-2Y)\right]
       =\rho Y\left(\frac{2Y}{r^2}-U\right).
\]
By regularity at the origin and exponential decay at infinity, the
expression in brackets tends to zero at both ends. More precisely,
$Y,H=O(r^2)$ at zero and $Y=O(r)$ at infinity. For the latter bound,
$g=-Q'/Q$ satisfies $g'=g^2-(N-1)g/r-1+Q^{s-2}$. For large $r$, $g\ge2$ would imply
$g'\ge g^2/2$ and force finite-radius blow-up. At a nonnegative interior
maximum of the bracket, $2Y/r^2=U$ since $Y>0$. Its second
$D$-derivative there would be
$\rho Y[2(H-2Y)/r^2-DU]>0$ since $DU<0$. Consequently $H<2Y$.

Use the probability measure proportional to $r^NQ^j\,\mathrm d\log r$
and denote expectation by $\mathbb E_j$. Integration by parts gives
\[
 \mathbb E_jY=\frac Nj,\qquad
 j\operatorname{Var}_j(Y)=\mathbb E_j H<\frac{2N}j,\qquad
 \operatorname{Cov}_j(Y,\log Q)=-\frac N{j^2}.
\]
The last identity follows by differentiating the first one. Exponential
decay and $|\log Q(r)|+|Y(r)|=O(1+r)$ justify these operations.
Since $\operatorname{Var}_j(Y)<2N/j^2$, Cauchy--Schwarz gives
\[
 \operatorname{Var}_j(\log Q)\ge
 \frac{\operatorname{Cov}_j(Y,\log Q)^2}{\operatorname{Var}_j(Y)}
 >\frac{N}{2j^2}.
\]
The exponents of $K$ and $\mathcal M$ in $\mathcal G_j$ are affine in $j$.
Hence $F_Q''(j)=\operatorname{Var}_j(\log Q)-N/(2j^2)>0$.
In particular, for $Z$ we have $F_Z(2)=0$ and $F_Z(q)\ge0$ by
optimality at $q$. Convexity gives
$F_Z(p)\ge(p-2)F_Z(q)/(q-2)\ge0$, so $\mathcal G_p(Z)\ge G_p$.

\lead{Dimensions $N\ge3$.}
Write $n=N/2$ and $T=n/(n-1)$. For $p<2^*$ apply \eqref{eq:nodal-conv}
to a positive radial optimizer $Q$ of $\mathcal G_p$. Since
$(p-2)/(2^*-2)=y/T$, we have $\log R\le F_Q(p)\le(y/T)F_Q(2^*)$.
The sharp Sobolev inequality \cite[Theorem~4.1]{FrankSob} gives
\[
 \log R\le \frac yT\log\frac{\mathsf{S}_N^{-T}}{G_{2^*}},
 \qquad
 \mathsf{S}_N=\pi N(N-2)\left(\frac{\Gamma(N/2)}{\Gamma(N)}\right)^{2/N}.
\]
The same inequality holds directly for $p=2^*$, without requiring an
$H^1$ Sobolev optimizer. The duplication formula gives
\[
 \frac{1}{T-1}\log\frac{\mathsf{S}_N^{-T}}{G_{2^*}}
 =n^2\log\frac n{n-1}-n\log n+\log\Gamma(n+1/2)-\log(2\sqrt\pi).
\]
To bound the gamma factor, note that $\Gamma(n+1/2)<\sqrt{2\pi}(n/e)^n$.
Indeed, $\Gamma(n+1/2)e^n n^{-n}$ increases in unit steps by the inequality
$\log(n+1/2)>\int_n^{n+1}\log t\,\dd t$ and converges to $\sqrt{2\pi}$
by Stirling's formula. Thus the last displayed expression is less than
\[
 n^2\log\frac n{n-1}-n-\frac{\log2}{2}
 \le \frac94\log3-\frac32-\frac{\log2}{2}<\log2 .
\]
Indeed, $n^2\log(n/(n-1))-n=\sum_{j=2}^\infty n^{2-j}/j$ decreases
for $n\ge3/2$. Since $(T-1)/T=c$, this proves $\log R<cy\log2$.

\lead{Dimension two.}
Normalize $\mathcal M(v)=K(v)=1$ and use the Fourier transform
$\widehat v(\xi)=(2\pi)^{-1}\int_{\R^2}e^{-\mathrm i z\cdot\xi}v(z)\dd z$,
initially for Schwartz functions and then by density.
Here $p=2(1+y)$, $p'=p/(p-1)$, and $G_p=\pi^{-y}/(1+y)$.
Put $\varpi(\xi)=|\xi|^2+1/y$. By Plancherel,
$\int_{\R^2}\varpi|\widehat v|^2\dd\xi=1+1/y$, while polar coordinates
give $\int_{\R^2}\varpi^{-1-1/y}\dd\xi=\pi y^{1+1/y}$. The weighted H\"older inequality yields
\begin{align*}
 \norm{\widehat v}_{p'}^p
 &\le (1+1/y)^{1+y}
 \left(\int_{\R^2}(|\xi|^2+1/y)^{-1-1/y}\,\dd\xi\right)^y\\
 &= (1+y)^{1+y}\pi^y .
\end{align*}
The Hausdorff--Young inequality gives
$\norm{v}_p^p\le (2\pi)^{-2y}\norm{\widehat v}_{p'}^p$ and hence
the second bound in the lemma. The sharp Hausdorff--Young inequality
\cite[Theorem~1]{Beckner} improves the right-hand side by the factor
$(p')^{p-1}/p$. Therefore
\[
 R\le \frac{(1+y)^{y+2}}{4^y}
         \frac{(1+1/(1+2y))^{1+2y}}{2+2y}
 <\frac e2\frac{(1+y)^{y+1}}{4^y}.
\]
The function $\log(e/2)+(y+1)\log(1+y)-y\log8$ is convex on $[1,3]$
and takes the value $1-\log4<0$ at both endpoints. This yields $R<2^y$ on this interval.
\end{proof}

\subsection{A lower bound for sign-changing solutions}
\begin{proof}[Proof of Proposition~\ref{prop:nodal}]
Write $m=a^2$, $V=V_a$, $Z=Z_a$ and $K_0=K(V)$. Set
\[
 L=\frac{2xA_q(V)}{K_0},\quad
 1-L=\frac{2yA_p(V)}{K_0},\quad
 \theta=\frac{y-1}{y-x},\quad
 \alpha_1=\frac{1-x}{x},\quad \beta_1=\frac{y-1}{y}.
\]
At the first root, $\frac{\mathrm d}{\mathrm d\log t}P_\mu(Z_{a,t})>0$.
Indeed, the function
\[
 t^{-2}P_\mu(Z_{a,t})=K(Z)-2xA_q(Z)t^{2x-2}-2yA_p(Z)t^{2y-2}
\]
is strictly concave in $\log t$ and has two zeros. Hence $1-xL-y(1-L)>0$, or $\theta<L<1$.
For $0\ne v\in H^1$ the two interpolation bounds are
\begin{equation}\label{eq:nodal-gn}
 \begin{aligned}
 \frac{2A_q(v)}{K_0}
 &\le \frac Lx\left(\frac{K(v)}{K_0}\right)^x
                      \left(\frac{\mathcal M(v)}m\right)^b,\\
 \frac{2A_p(v)}{K_0}
 &\le \frac{R(1-L)}y\left(\frac{K(v)}{K_0}\right)^y
                      \left(\frac{\mathcal M(v)}m\right)^d .
 \end{aligned}
\end{equation}
They follow from $\mathcal G_q(V)=\sup\mathcal G_q$ and $\mathcal G_p(V)=\mathcal G_p(Z)$.

\lead{Consequences of the energy bound.}
Suppose that a sign-changing critical point $w$ on $S_a$ satisfies
$E_\mu(w)\le E_\mu(V)$. Write $w_1=\max\{w,0\}$ and
$w_2=\max\{-w,0\}$, and define
\[
 \lambda=\frac{K(w)}{K_0},\qquad v_q=\frac{2xA_q(w)}{K_0},
 \qquad \widehat\omega=\frac{\omega m}{K_0}.
\]
Eliminating $A_p$ by $P_\mu=0$ gives
\[
 \frac{2E_\mu(w)}{K_0}=\beta_1\lambda-(\alpha_1+\beta_1)v_q,\qquad
 \frac{2E_\mu(V)}{K_0}=\beta_1-(\alpha_1+\beta_1)L.
\]
Using $\beta_1/(\alpha_1+\beta_1)=x\theta$, \eqref{eq:nodal-ids} and the sharp
lower-power estimate in \eqref{eq:nodal-gn}, we obtain
\begin{equation}\label{eq:nodal-low}
 L+x\theta(\lambda-1)\le v_q<L\lambda^x,\qquad
 \widehat\omega\ge c\lambda+(\alpha_1+\beta_1)L-\beta_1 .
\end{equation}
To prove the strict inequality, set $k_i=K(w_i)/K(w)$ and
$\ell_i=\mathcal M(w_i)/m$. Both pairs have positive entries summing
to one. Apply \eqref{eq:nodal-gn} separately to $w_1,w_2$. Then
$b=1-x+cx>1-x$ and H\"older's inequality give
\[
 \frac{v_q}{L\lambda^x}\le\sum_{i=1}^2 k_i^x\ell_i^b
    <\sum_{i=1}^2 k_i^x\ell_i^{1-x}\le1 .
\]
Concavity gives $\lambda^x\le1+x(\lambda-1)$, so \eqref{eq:nodal-low}
and $L>\theta$ force $\lambda>1$. In particular
\begin{equation}\label{eq:nodal-interval}
       L_0:=\frac{x\theta(\lambda-1)}{\lambda^x-1}<L<1.
\end{equation}

Testing \eqref{eq:nodal-real} with $w_1$ and $-w_2$ yields
\begin{equation}\label{eq:nodal-neh}
 K(w_i)+\omega\mathcal M(w_i)=qA_q(w_i)+pA_p(w_i),\qquad i=1,2 .
\end{equation}

\lead{Comparison at half the kinetic energy.}
Suppose first that $N\ge3$ or that $N=2$ and $y\le3$.
The function $t\mapsto\mathcal S_\omega(tw_i)$, where
$\mathcal S_\omega=E_\mu+\omega\mathcal M/2$, has its global maximum for $t>0$
at $t=1$. Indeed, its derivative divided by $t$ is
\[
 q A_q(w_i)(1-t^{q-2})+p A_p(w_i)(1-t^{p-2})
\]
by \eqref{eq:nodal-neh}. Additivity and \eqref{eq:nodal-ids} show
that at least one index $i$ satisfies $\mathcal S_\omega(w_i)\le K(w)/(2N)$.
Choose $t>0$ so that $z=tw_i$ satisfies $K(z)=K(w)/2$. It follows that
\begin{equation}\label{eq:nodal-half}
 \mathcal S_\omega(z)\le\frac{K(w)}{2N},\qquad
             2A_q(z)+2A_p(z)\ge\delta K(z)+\omega\mathcal M(z).
\end{equation}
This step uses the Pohozaev identity only for the full solution.

Put $n=2\mathcal M(z)/m>0$. Substituting \eqref{eq:nodal-gn} into
\eqref{eq:nodal-half} and using $x+b=1+cx$ and $y+d=1+cy$, we obtain
\begin{align}
 \delta\lambda+\widehat\omega n
 &\le 2^{-cx}\frac Lx\lambda^x n^b+
        2^{-cy}R\frac{1-L}{y}\lambda^y n^d \notag\\
 &< \frac Lx\lambda^x n^b+\frac{1-L}{y}\lambda^y n^d
 \label{eq:nodal-contr}
\end{align}
where the strict inequality follows from Lemma~\ref{lem:nodal-gn}.
To obtain a contradiction, we derive the opposite weak inequality from
\eqref{eq:nodal-low}. For fixed $\lambda,n$, it suffices to prove
\begin{equation}\label{eq:nodal-affine}
 \delta\lambda+\big[c\lambda+(\alpha_1+\beta_1)L-\beta_1\big]n
       \ge \frac Lx\lambda^x n^b+\frac{1-L}{y}\lambda^y n^d .
\end{equation}
Both sides are affine in $L$, so we check the endpoints of
\eqref{eq:nodal-interval}.

\smallskip\noindent
\emph{At $L=1$.} Since $b=cx+1-x$, the weighted arithmetic--geometric
mean inequality gives $x(c\lambda+\alpha_1)/b\ge\lambda^{cx/b}$. A second
application with weights $\delta x$ and $b$ gives
\[
 x\delta\lambda+x(c\lambda+\alpha_1)n
 \ge \lambda^{\delta x}
       \left(\frac{x(c\lambda+\alpha_1)n}{b}\right)^b
 \ge \lambda^x n^b .
\]

\smallskip\noindent
\emph{At $L=L_0$.} First,
\begin{equation}\label{eq:nodal-key}
     L_0\lambda^x+(1-L_0)\lambda^y\le\lambda .
\end{equation}
Indeed, this is equivalent to
$L_0\ge(\lambda^{y-1}-1)/(\lambda^{y-1}-\lambda^{x-1})$.
With $h=(\log\lambda)/2$ and $J(s)=\sinh(hs)/(hs)$, the ratio
of the left side to the right side of this last inequality is
\[
                    \frac{J(1)J(y-x)}{J(x)J(y-1)}>1 ,
\]
since $J$ increases on $(0,\infty)$, $1>x$ and $y-x>y-1$.
Set $U=L_0\lambda^x$ and $D_1=\lambda-U$.
Then $D_1\ge(1-L_0)\lambda^y$ and
\[
 c\lambda+(\alpha_1+\beta_1)L_0-\beta_1=\frac bx U+\frac dy D_1 .
\]
Here we used $U=L_0+x\theta(\lambda-1)$. Since
$n^b\le\delta x+bn$ and $n^d\le\delta y+dn$, we find
\[
 \frac{U}{x}n^b+\frac{(1-L_0)\lambda^y}{y}n^d
 \le \frac{U}{x}n^b+\frac{D_1}{y}n^d
 \le \delta\lambda+\left(\frac bxU+\frac dyD_1\right)n.
\]
At $p=2^*$ the inequality for $n^d$ reduces to $1\le1$.
For $N=2$ the weights $\delta x,\delta y$ vanish and the same
estimates hold with $b=d=1$.
This proves \eqref{eq:nodal-affine} and contradicts \eqref{eq:nodal-contr}.

\lead{Large upper powers in dimension two.}
It remains to consider $N=2$ and $y>3$. Here $b=d=1$. Choose
$i\in\{1,2\}$ such that $K(w_i)=\min\{K(w_1),K(w_2)\}$. Set $\lambda_i=K(w_i)/K_0=\lambda k_i$ and $\alpha=1/(y-1)<1/2$.
Apply the lower-power estimate in \eqref{eq:nodal-gn} to both parts. Since
their mass fractions add to one, this gives
\[
  1+x\theta(\lambda-1)
 \le 1+\frac{x\theta}{L}(\lambda-1)
 \le\frac{v_q}{L}
 \le\sum_{j=1}^2 \frac{\mathcal M(w_j)}{m}
               \left(\frac{K(w_j)}{K_0}\right)^x
 \le(\lambda-\lambda_i)^x .
\]
Consequently
\begin{align}
 \lambda_i &\le\max_{s\ge1}\left\{s-[1+x\theta(s-1)]^{1/x}\right\}\notag\\
   &=\frac{1-x}{x}\left[(1+\alpha(1-x))^{1/(1-x)}-1-\alpha\right]
   \le \frac{e^\alpha\alpha^2}{2}.
 \label{eq:nodal-small}
\end{align}
The function being maximized has second derivative
$-(1-x)\theta^2[1+x\theta(s-1)]^{1/x-2}<0$ and derivative $1-\theta>0$
at $s=1$. The maximum occurs at $[1+x\theta(s-1)]^{(1-x)/x}=1/\theta$.
For the last estimate, $g(t)=(1+(1-x)t)^{1/(1-x)}$ satisfies
$g(0)=g'(0)=1$ and $g''(t)=x g(t)/(1+(1-x)t)^2\le xe^t$.

On the other hand, \eqref{eq:nodal-low} gives
$\widehat\omega\ge L/x+(1-L)/y>L/x$. Drop $K(w_i)>0$ in \eqref{eq:nodal-neh},
apply \eqref{eq:nodal-gn}, and divide by $(L/x)K_0\mathcal M(w_i)/m$. This gives
\begin{equation}\label{eq:nodal-planar}
       1<(1+x)\lambda_i^x+x\frac{1+y}{y}\frac{1-L}{L}R\lambda_i^y .
\end{equation}
By \eqref{eq:nodal-small}, $\lambda_i\le\sqrt e/8<e^{-3/2}$. Hence
\[
 (1+x)\lambda_i^x\le\frac{1+x}{1+3x/2}\le1-\frac x5 .
\]
Both $(1+y)/(y-1)^2$ and $(1+y)^2 4^{-y}$ decrease for $y\ge3$.
By \eqref{eq:nodal-small} and Lemma~\ref{lem:nodal-gn},
\[
 \frac{(1+y)\lambda_i}{4}\le
 \frac{\sqrt e(1+y)}{8(y-1)^2}\le\frac14,\qquad
 R\lambda_i^y\le(1+y)^2\,4^{-y}\le\frac14.
\]
Since $(1-L)/L<(1-\theta)/\theta=(1-x)/(y-1)\le1/2$,
the second term in \eqref{eq:nodal-planar} is at most $x/6$.
We conclude that $1<1-x/5+x/6=1-x/30$, a contradiction.
\end{proof}

% ----------------------------------------------------------------------

\section{Dependence on the exponents}\label{sec:exponents}
\subsection{Passage through the lower critical exponent}\label{sec:transition}
In the mass formula \eqref{eq:mass}, the exponent $\alpha_0$ of $t$
vanishes at $q=\bar{p}$. To locate the mass maximum as $q\uparrow\bar{p}$,
we expand the remaining factor at $(t,q)=(0,\bar{p})$. Set
\[
 \mathfrak d_p=\gamma_p\frac{\norm{w_{N,\bar{p}}}_p^p}{\norm{w_{N,\bar{p}}}_2^2}>0 .
\]

\begin{lemma}[The regular factor at mass criticality]\label{lem:qexpand}
Let $N,\mu,p$ be as in Theorem~\ref{th:critical}\textup{(i)}.
In an open neighborhood of $(0,\bar{p})$, problem \eqref{eq:v} admits
a locally unique graph of positive radial solutions $v(t,q)$ with
$v(0,\bar{p})=w_{N,\bar{p}}$. This graph is analytic with values in the
weighted space of Section~\ref{sec:weighted}. For $t>0$ in this
neighborhood, the corresponding solution of \eqref{eq:main} has mass
\[
 M(t,q)=t^{\alpha_0}\mathfrak b(t,q),\qquad
 \mathfrak b(t,q)=\mu^{-\beta_0}(1-t)^{\beta_0}\norm{v(t,q)}_2^2 .
\]
The factor $\mathfrak b$ is positive and analytic near $(0,\bar{p})$.
At this point,
\[
 \mathfrak b(0,\bar{p})=a_{\mc}^2,\qquad \partial_t\log \mathfrak b(0,\bar{p})=-\mathfrak d_p,\qquad
 \partial_t\kappa(0,\bar{p})=\frac{\bar{p}\norm{w_{N,\bar{p}}}_p^p}{p\norm{w_{N,\bar{p}}}_{\bar{p}}^{\bar{p}}}>0 .
\]
\end{lemma}
\begin{proof}
Section~\ref{sec:weighted} shows that the derivative of the resolvent equation
with respect to $v$ at $(t,q,v)=(0,\bar{p},w_{N,\bar{p}})$ is Fredholm of
index zero and has kernel contained in $H^1_{\rad}$. Radial nondegeneracy
\cite{baseCGNT} thus makes this derivative invertible. The analytic implicit
function theorem yields the local graph, with $v(0,q)=w_{N,q}$.
The formulas for $\mathfrak b$ and $\partial_t\kappa(0,\bar{p})$ follow
from \eqref{eq:mass}.

To compute $\partial_t\log\mathfrak b(0,\bar{p})$, let
$L_{\mc}=-\Delta+1-(\bar{p}-1)w_{N,\bar{p}}^{\bar{p}-2}$.
Since $1/(\bar{p}-2)=N/4$, differentiating the pure-power scaling with
respect to the frequency gives $L_{\mc}(D_0w_{N,\bar{p}})=-2w_{N,\bar{p}}$.
Differentiation of \eqref{eq:v} with respect to $t$ at $(0,\bar{p})$ gives
$L_{\mc}v_t=w_{N,\bar{p}}^{p-1}-w_{N,\bar{p}}^{\bar{p}-1}$. Pairing these
identities and using the symmetry of the linearized operator yields
\begin{align*}
 \left.\partial_t\norm{v(t,q)}_2^2\right|_{(0,\bar{p})}
 &=-\int_{\R^N}(D_0w_{N,\bar{p}})(w_{N,\bar{p}}^{p-1}-w_{N,\bar{p}}^{\bar{p}-1})\dd x\\
 &=-\gamma_p\norm{w_{N,\bar{p}}}_p^p+\gamma_{\bar{p}}\norm{w_{N,\bar{p}}}_{\bar{p}}^{\bar{p}} .
\end{align*}
By the pure-power Pohozaev and Nehari identities,
$\gamma_{\bar{p}}\norm{w_{N,\bar{p}}}_{\bar{p}}^{\bar{p}}=(N/2)\norm{w_{N,\bar{p}}}_2^2$.
At $q=\bar{p}$, the exponent is $\beta_0=N/2$. In the derivative of
$(1-t)^{\beta_0}\norm{v(t,q)}_2^2$ at $t=0$, the positive term above
therefore cancels the contribution from $(1-t)^{\beta_0}$. Dividing by
$\norm{w_{N,\bar{p}}}_2^2$ gives the stated logarithmic derivative.
\end{proof}

\begin{proof}[Proof of Theorem~\ref{th:critical}\textup{(i)}]
Lemma~\ref{lem:qexpand} gives $\kappa_t>0$ near $(0,\bar{p})$, so $t$
is a local parameter for the ratio. For $t>0$ the mass satisfies
\[
 t\,\partial_t\log M
 =\alpha_0+t\,\partial_t\log\mathfrak b(t,q)
 =\alpha_0-\mathfrak d_pt+O(t^2+|\bar{p}-q|\,|t|).
\]
The middle expression extends analytically to $(0,\bar{p})$. There it
vanishes and its $t$-derivative is $-\mathfrak d_p<0$.
The implicit function theorem therefore gives a unique zero near $t=0$, with
\[
 t_*(q)=\alpha_0/\mathfrak d_p+O((\bar{p}-q)^2).
\]
For $q<\bar{p}$ sufficiently close to $\bar{p}$, this zero is positive.
At $t=t_*$, the inequality $t_* M_{tt}/M=\partial_t(t\,\partial_t\log M)<0$
shows that the mass has a strict local maximum. By
Theorem~\ref{th:count}\textup{(i)}, this is its unique global
maximum. Expanding $\kappa$ at $t=0$ and using $\kappa(0,q)=0$ gives
\[
 \kappa_*=\frac{\partial_t\kappa(0,\bar{p})}{\mathfrak d_p}\,\alpha_0
      +O((\bar{p}-q)^2)
 =\frac{(\bar{p}-2)(\bar{p}-q)}{(p-2)(p-q)}+O((\bar{p}-q)^2).
\]
This proves the first relation in \eqref{eq:qfold}. To find the maximal
mass, evaluate $\log M=\alpha_0\log t+\log\mathfrak b$ at $t=t_*$.
Expanding $\log\mathfrak b$ at $t=0$ gives
\[
 \log\frac{a_+^2}{a_{\mc}^2}
 =\alpha_0\log\frac{\alpha_0}{\mathfrak d_p}
   -\alpha_0+\log\frac{\mu^{\alpha_0}\norm{w_{N,q}}_2^2}{\norm{w_{N,\bar{p}}}_2^2}
   +O((\bar{p}-q)^2).
\]
Analyticity of $q\mapsto w_{N,q}$ near $\bar{p}$ shows that the last
logarithm is $O(\bar{p}-q)$. This gives the second relation in
\eqref{eq:qfold}. The negative term of order
$(\bar{p}-q)|\log(\bar{p}-q)|$ dominates the $O(\bar{p}-q)$ remainder, so
$a_+(q)$ approaches $a_{\mc}$ from below.

To establish monotonicity, differentiate $\log M(t_*(q),q)$ along
the maximizing curve. Since $\partial_t M(t_*,q)=0$, this gives
\[
 \frac{\dd}{\dd q}\log a_+^2
 =-\frac{N(p-\bar{p})}{2(p-q)^2}\log t_*
      +\partial_q\log \mathfrak b(t_*,q)\longrightarrow+\infty ,
\]
where Lemma~\ref{lem:qexpand} bounds the last term. Hence $a_+(q)$
is strictly increasing for $q<\bar{p}$ sufficiently close to $\bar{p}$.
Nonexistence for $a\ge a_{\mc}$ now follows from
Theorem~\ref{th:count}\textup{(i)}.
\end{proof}

\begin{corollary}[Limits at fixed mass]\label{cor:above}
Fix $N\ge1$, $\mu>0$ and $\bar{p}<p\le2^*$ with $p<\infty$.
When $q>\bar{p}$, assume $N\ne2$ and let $(\omega,u)$ denote the unique
centered solution pair at mass $a^2$.
\begin{enumerate}[label=\textup{(\roman*)}]
\item Let $0<a<a_{\mc}$. As $q\uparrow\bar{p}$, the pair
$(\omega^-(a),u^-(a))$ converges in $(0,\infty)\times H^1(\R^N)$
to the unique centered pair at mass $a^2$ for $q=\bar{p}$. The pair
$(\omega,u)$ has the same limit as $q\downarrow\bar{p}$.
\item Consider the pair $(\omega^+(a),u^+(a))$ for $0<a<a_{\mc}$
as $q\uparrow\bar{p}$, or the pair $(\omega,u)$ for $a\ge a_{\mc}$
as $q\downarrow\bar{p}$. In both cases, the frequency and the gradient
norm tend to zero, and the parameter $t$ of Section~\ref{sec:norm}
satisfies
\begin{equation}\label{eq:smallt}
 \alpha_0\log t\longrightarrow\log(a^2/a_{\mc}^2)
 \quad\text{if }a\ne a_{\mc},\qquad
 t\sim\frac{|\alpha_0|\,\big|\log|\alpha_0|\big|}{\mathfrak d_p}
 \quad\text{if }a=a_{\mc}.
\end{equation}
\end{enumerate}
\end{corollary}
\begin{proof}
\textup{(i)} For every $N\ge1$ and $\mu>0$, consider the unique root of $M(\kappa)=a^2$
at $q=\bar{p}$. Since $M_\kappa<0$ at this root, Section~\ref{sec:weighted}
and the implicit function theorem give a root that depends continuously on
$q$ near the critical exponent. For $q<\bar{p}$ it corresponds to $u^-(a)$ because $\kappa_*(q)\to0$.
For $q>\bar{p}$ this root is unique in the stated dimensions.
Returning to the original variables as in Section~\ref{sec:norm}
gives the convergence of the pairs.

\textup{(ii)} On the local graph of Lemma~\ref{lem:qexpand}, suppose
first that $a<a_{\mc}$ and $q$ approaches $\bar{p}$ from below. Then
$M(0+,q)=0<a^2<M(t_*(q),q)$ for $q$ sufficiently close to $\bar{p}$.
As $\kappa_t>0$ near $(0,\bar{p})$, the root in $(0,t_*(q))$ corresponds
to $u^+(a)$. Since $t_*(q)\to0$, this root tends to zero.

Next suppose that $N\ne2$, $a\ge a_{\mc}$ and $q$ approaches $\bar{p}$ from
above. Fix a sufficiently small $t_0>0$. The strict inequality
$M(t_0,\bar{p})<a_{\mc}^2$ gives $M(t_0,q)<a^2<M(0+,q)$ for
$q>\bar{p}$ sufficiently close to $\bar{p}$. Continuity gives a root in
$(0,t_0)$, and uniqueness identifies it with the prescribed solution.
Since $t_0$ is arbitrarily small, $t\to0$.

On the local graph, $v(t,q)\to w_{N,\bar{p}}$ in $H^1$ by the resolvent
estimate in Section~\ref{sec:weighted}. As $t\to0$, the scaling in
Section~\ref{sec:norm} gives $\omega\to0$ and
$\norm{\nabla u}_2^2=a^2\omega\norm{\nabla v}_2^2/\norm{v}_2^2\to0$.
For $a\ne a_{\mc}$, take logarithms in
$a^2=t^{\alpha_0}\mathfrak b(t,q)$. Since
$\mathfrak b(t,q)\to a_{\mc}^2$, this gives the first limit in
\eqref{eq:smallt}.

At $a=a_{\mc}$, Lemma~\ref{lem:qexpand} gives
\[
 \mathfrak d_p t=|\alpha_0|\,|\log t|+O(|\alpha_0|+t^2).
\]
The remainder is $o(|\alpha_0|\,|\log t|+t)$, hence
$\mathfrak d_p t\sim|\alpha_0|\,|\log t|$. Taking logarithms gives
$|\log t|\sim\big|\log|\alpha_0|\big|$, which yields the second
relation in \eqref{eq:smallt}.
\end{proof}

\subsection{Separation as one or both powers approach mass criticality}
\label{sec:separation}
As in Sections~\ref{sec:shape}--\ref{sec:levels}, put
$x=N(q-2)/4$, $y=N(p-2)/4$, $h=y-x$, $\Lambda=x+y-1$,
$\theta=(y-1)/h$, $\zeta=(1-x)/h$ and $\tau=(1-x)(y-1)$.
The gaps $g_1,g_2,g_3$ are defined before Theorem~\ref{th:scales}.

\lead{Regularity of the normalized shape.}
In each limit, we need upper and positive lower bounds for $W_F=W(F)$,
as well as a bound for $W'$ near $r=1$. Let $Q_0=w_{N,\bar p}$. By pure-power optimality,
$H=D_v^2 L_{\bar p}(Q_0)\le0$. Recall that
\[
 -\Delta Q+Q=(1-t)Q^{q-1}+tQ^{p-1},\qquad
 r=x+h\,\frac{t I_p}{(1-t)I_q+t I_p},\quad I_j=\frac1j\int_{\R^N} Q^j\dd\xi .
\]
On either open edge, $F=1$ and $Q=Q_0$ at $r=1$. For $x=1$ we have
$t=0$ and $r_t=hI_p/I_q>0$, and for $y=1$ we have $t=1$ and
$r_t=hI_q/I_p>0$. Thus the argument of Lemma~\ref{lem:qexpand} gives
joint analyticity in $r$ and the exponents. At either endpoint the
differentiated identities of Lemma~\ref{lem:shape} give, by continuity,
$H[Q_r,\cdot]=-D_vT(Q_0)$ and
$W_F=-H[Q_r,Q_r]$. If $W_F=0$, polarization gives $D_vT(Q_0)=0$.
Since $D_v L_{\bar p}(Q_0)=0$, both $D_vL_q(Q_0)$ and $D_vL_p(Q_0)$
would vanish, contradicting the argument after Lemma~\ref{lem:joint}.
Thus $W_F>0$ at either edge, and the bounds follow by continuity.

At the corner $x=y=1$, introduce $\sigma=x+ht$ and rewrite the equations as
\[
 -\Delta Q+Q=Q^{q-1}+(\sigma-x)\frac{Q^{p-1}-Q^{q-1}}h,\qquad
 r=x+\frac{(\sigma-x)I_p}{I_q+(\sigma-x)(I_p-I_q)/h} .
\]
In the weighted spaces of Section~\ref{sec:weighted}, both divided
differences extend analytically through $h=0$. For example, the first
equals $(4/N)\int_0^1 Q^{q-1+s(p-q)}\log Q\dd s$ and depends analytically
on the variables near the positive pure-power profile. At $r=\sigma=x=y=1$,
the profile is $Q_0$ and the linearization in $Q$ is invertible on radial functions.
The resolvent formulation gives an analytic $H^1$ graph and
$\partial_{\sigma} r=1$ at the corner. For admissible parameters, uniqueness
at fixed ratio identifies the local graph with the maximizing shape.
Indeed, $r-x$ and $y-r$ have the signs of $\sigma-x$ and $y-\sigma$,
respectively. The same divided-difference argument for
$\ell=L_q(Q)+(r-x)(L_p(Q)-L_q(Q))/h$ gives joint analyticity.

To check positivity of $W_0=W(1,1,1)$ in the variables $(r,x,y)$,
let $\psi=\partial_r Q(1,1,1)$ and
$B=(4/N)\,\partial_j[D_vL_j(Q_0)]|_{j=\bar p}$. Passing to the limit
in the differentiated identities of Lemma~\ref{lem:shape} gives
\[
 H[\psi,\cdot]=-B,\qquad W_0=B[\psi]=-H[\psi,\psi].
\]
To justify the identities, first test against smooth, compactly supported
functions and then use density. The uniform exponential bounds and the
resolvent formulation justify passage to the limit in the integrals and
the $H^1$ derivatives. If $W_0=0$, polarization gives $B=0$. The pure-power equation
would then imply $Q_0^{\bar p-1}\log Q_0\in\operatorname{span}
\{Q_0,Q_0^{\bar p-1}\}$, a contradiction. Thus $W_0>0$.

\begin{proof}[Proof of Theorem~\ref{th:scales}]
Put $\delta_F=1-F=\tau/\Lambda$ and
$j_F=1/(-k''(F))=F(F-x)(y-F)/\Lambda=\tau x^2y^2/\Lambda^4$.
The first two gaps satisfy
\begin{align}
 \frac4N g_1&=-\theta\log x-\zeta\log y,\label{eq:firstgap}\\
 \frac4N g_2&=\int_F^1(1-v)W(v)\dd v
       =\frac{W_F\delta_F^2}{2}(1+O(\tau)).\label{eq:secondgap}
\end{align}
Set $G(s)=\log s/(s-1)$ for $s>0$, $s\ne1$, and $G(1)=1$.
The right-hand side of \eqref{eq:firstgap} equals $\tau[G(x)-G(y)]/(y-x)$.
Since $G$ is strictly decreasing and $G'(1)=-1/2$, the quotient
$[G(x)-G(y)]/(y-x)$ has a positive limit on each open edge and tends to
$1/2$ at the corner. In particular, $g_1\asymp\tau$.

\lead{The mass profile.}
Put $\lambda=F-r_*$, $\beta=\lambda/\delta_F$.
At $r=F-j_F\delta_F W_F t$, uniformly for bounded $t$,
\[
 (k'-\chi')/(\delta_F W_F)=t-1+O(\tau).
\]
Here $j_FW_F\asymp\tau$, and both $\delta_F/(F-x)=(y-1)/x$ and
$\delta_F/(y-F)=(1-x)/y$ are bounded. The values at $t=0,2$ bracket
the unique root, so the expansion gives
$\beta=j_FW_F(1+O(\tau))\asymp\tau$.
Now write $r=F-\lambda t$ so that the fold occurs at $t=1$. Set
$\alpha=\lambda[1/F+1/(F-x)-1/(y-F)]=O(\tau)$.
Uniformly for $0\le t\le2$, the formulas in \eqref{eq:fslope} give
\begin{align*}
 \frac{\chi'(F-\lambda t)}{\delta_F W_F}&=1+\beta t+O(\tau^2),\\
 \frac{k'(F-\lambda t)}{\delta_F W_F}
 &=t[1+\beta-\alpha+\alpha t+O(\tau^2)].
\end{align*}
Here $\lambda=O(\tau^2)$ and the scalar prefactor of $k'$ is
fixed by equality of the two derivatives at $t=1$. Consequently
\begin{equation}\label{eq:scaledprofile}
 \frac{4\log(a(F-\lambda t)/a_F)}{N\lambda\delta_F W_F}
 =t-\frac{t^2}2+\alpha\left(\frac{t^2}2-\frac{t^3}3\right)+O(\tau^2).
\end{equation}
At $t=1$ this gives
\begin{equation}\label{eq:thirdgap}
 g_3=\frac N8 j_F\delta_F^2 W_F^2(1+O(\tau)),\qquad
 \beta=g_3/g_2+O(\tau^2).
\end{equation}
Thus $g_2\asymp\tau^2$, $g_3\asymp\tau^3$. At the corner,
\eqref{eq:firstgap}--\eqref{eq:thirdgap} yield
$(g_1,g_2,g_3)\sim (N/8)(\tau,W_0\tau^2,W_0^2\tau^3)$ componentwise.

\lead{The two rescaled moments.}
Set $r=F-\lambda t$ and $R=r+\lambda u$. In \eqref{eq:balance},
subtract $F$ times the zeroth moment identity from the first moment identity
and divide by $-\lambda$. After the substitution $v=F-\lambda w$, the two
densities below have equal zeroth and first moments with respect to $w$.
\begin{align*}
 P(F-\lambda w)/W_F&=w[1+(\alpha-\beta)(w-1)+O(\tau^2)]
       &&(0\le w\le t),\\
 W(F-\lambda w)/W_F&=1+O(\tau^2)
       &&(t-u\le w\le t).
\end{align*}
The limiting equations are
\[
 t^2/2=u,\qquad t^3/3=tu-u^2/2 .
\]
Their nonzero solution is $(4/3,8/9)$. At that point the Jacobian
determinant of the left-hand sides minus the right-hand sides is
$u(t-1)=8/27$. On a fixed neighborhood of this point, the exact
system is a small $C^1$ perturbation, since differentiation with respect
to the endpoints evaluates the densities there. It therefore has a nearby
solution. Since $t>1$ and $0<t-u<1$, Proposition~\ref{prop:recover}
identifies this solution with the crossing. The integrals of $w(w-1)$ and $w^2(w-1)$
from $0$ to $4/3$ are $-8/81$ and zero, respectively. Solving the two
linearized equations gives
\[
 (t_G,u_G)=(4/3,8/9)-(\alpha-\beta)(4/27,8/27)+O(\tau^2).
\]
Dividing the expression in \eqref{eq:scaledprofile} at $t_G$ by its value
at $1$ cancels the linear term in $\alpha$ and gives $8/9-8\beta/81+O(\tau^2)$.
Using gaps between the thresholds or their squares in place of the logarithmic gaps
changes this ratio by $O(g_3)$. Equation \eqref{eq:thirdgap} now gives \eqref{eq:eight}.
Applying $s\mapsto s/(1-s)$ at $s=8/9$ and using $g_3/g_2\asymp\tau$
gives, for both the thresholds and the corresponding masses,
\[
 \frac{a_G-a_F}{a_+-a_G}=8-8\frac{g_3}{g_2}+O(\tau^2).
\]

\lead{The common scale and its dependence on the direction of approach.}
Let $w=w_{N,\bar p}$ and
\[
 a_{\rm ref}=\norm{w}_2
       \exp\!\left(\frac N4[\zeta\log\zeta+\theta\log\theta-\theta\log\mu]\right).
\]
For each $j=E,0,F,G,+$, $\log(a_j/a_{\rm ref})$ is $\tau$ times
a real analytic function of $(x,y)$ near either critical edge and near
the corner. With $p$ fixed, all five thresholds increase to $\mu^{-N/4}\norm w_2$
as $q\uparrow\bar p$ in a sufficiently small left neighborhood of $\bar p$.
With $q$ fixed, they increase to $\norm w_2$ as $p\downarrow\bar p$
in a sufficiently small right neighborhood of $\bar p$. At the corner,
$a_j/a_{\rm ref}\to1$ along any approach. If $\zeta$ converges, this
gives the limit in Theorem~\ref{th:scales}, with $0\log 0=0$.

By the pure-power identities,
\[
 L_{\bar p}(w)=-\log 2-(4/N)\log\norm w_2,\qquad
 (4/N)\log(a_E/a_{\rm ref})=L_{\bar p}(w)-\ell(1).
\]
The difference on the right is analytic and vanishes on the adjoining
critical edge, and on both edges at the corner. It is therefore divisible by $\tau$.
Equations \eqref{eq:firstgap}--\eqref{eq:secondgap} show that $g_1/\tau$
and $g_2/\tau^2$ are analytic. For the second gap, use $v=1-\delta_F t$ in
\eqref{eq:secondgap}. For the remaining quantities, set $r=F-\tau^2 t$. Then
\[
 r(r-x)(y-r)=\tau V(t),\quad
 V(t)=r\left(\frac{x}{\Lambda}-(1-x)(y-1)^2t\right)
       \left(\frac{y}{\Lambda}+(1-x)^2(y-1)t\right).
\]
Hence $k'(r)/\tau=\Lambda t/V(t)$ and $\chi'(r)/\tau=(1/\Lambda+\tau t)W(r)$.
Both are analytic, and their difference has a simple zero in $t$
at $\tau=0$. Thus $\lambda/\tau^2$ is analytic with a positive
limit. Integration gives analyticity of $g_3/\tau^3$.
In the moment equations, $P(r)=\Lambda t/[V(t)(1/\Lambda+\tau t)]$ is also analytic.
Now substitute $v=F-\lambda w$, or equivalently
$t=(\lambda/\tau^2)w$ in the last rescaling. After division by $W_F$,
the densities extend analytically, and the integrated system has the same
limiting Jacobian determinant $8/27$. The implicit function theorem therefore
gives analytic rescaled endpoints. Integrating $k'-\chi'$ then shows that
$\log(a_G/a_F)/\tau^3$ is analytic. On either open edge, the derivative
of the logarithmic term in $a_{\rm ref}$ dominates the bounded derivative
of the analytic remainder, which proves the local monotonicity.
\end{proof}

\begin{corollary}[Frequencies at the two crossings]\label{cor:freqscales}
In each limit of Theorem~\ref{th:scales},
\[
 \log\frac{\omega^-(a_F)}{\omega_*}\sim\frac{g_3}{g_2},
 \qquad
 \log\frac{\omega^-(a_G)}{\omega^+(a_G)}
 \sim\frac23\,\frac{g_3}{g_2}.
\]
\end{corollary}
\begin{proof}
Write $\Omega(r)=\omega((r-x)/(y-r))$ and $b(r)=1-(1-2/N)r$.
By \eqref{eq:ids} and \eqref{eq:ratio}, $\Omega a(r)^2=2b(r)A$.
The identity $\dd E=-\Omega\,\dd(a^2)/2$ and \eqref{eq:fslope} give
\[
 (\log\Omega)'=\frac{r}{1-r}\left[\frac4N(\log a)'
       +\frac{2}{Nrb(r)}\right]
 =r\left[\frac1{(r-x)(y-r)}-W(r)\right]-\frac{1-2/N}{b(r)}.
\]
The second expression extends through $r=1$, and the first gives
$\Omega'(r)>0$ for $r\le r_*$. Moreover, $\delta_F(\log\Omega)'\to1$
uniformly for $r=F-\lambda t$ with $0\le t\le2$, since $F/[(F-x)(y-F)]=1/\delta_F$.
At $a=a_G$, set $t^\pm=(F-r^\pm(a_G))/\lambda$. Since $t^+>1>t^-$,
the limiting quadratic in \eqref{eq:scaledprofile} and strict monotonicity
on each branch give $t^+\to4/3$ and $t^-\to2/3$.
Integrating over the two intervals of lengths $\lambda$ and $(2/3+o(1))\lambda$
and using \eqref{eq:thirdgap} gives the asserted frequency ratios.
\end{proof}

\subsection{Passage to the Sobolev exponent}\label{sec:passage}
\begin{proposition}\label{prop:passage}
Fix $N\ge1$, $\mu>0$ and $2<q<\bar p$. The five thresholds
in \eqref{eq:five} are real analytic in $p$ on $(\bar p,2^*)$ and,
for $N\ge3$, extend analytically across $2^*$.
The centered pairs $(\omega^\pm(p,a),u^\pm(p,a))$ depend continuously
on $(p,a)$ as elements of $\R\times H^1(\R^N)$ for $\bar p<p\le2^*$, $p<\infty$
and $0<a\le a_+(p)$. The two pairs coincide at $a=a_+(p)$. As $p\to p_\infty$
for any admissible $p_\infty$, convergence on each branch is uniform
on compact subintervals of $(0,a_+(p_\infty))$.
\end{proposition}
\begin{proof}
\lead{The thresholds $a_+,a_E,a_F,a_0$.}
By Section~\ref{sec:weighted}, $M(s,p)$ is jointly real analytic for
$s>0$, including at $p=2^*<\infty$. Since $M_{ss}(\kappa_*(p),p)<0$,
the implicit function theorem applied to $M_s=0$ gives analyticity of $\kappa_*$
and hence of $a_+$. Evaluating $\sqrt{M(s,p)}$ at the ratios
in \eqref{eq:zeros} gives analyticity of $a_E$ and $a_F$.
Finally, \eqref{eq:fthreshold} gives analyticity of $a_0$.

\lead{The crossing $a_G$.}
Use the coordinate of Section~\ref{sec:shape} and write
$a(r,p)=\sqrt{M((r-x)/(y-r),p)}$. Near $a=a_G(p)$, the equation
$a(r,p)=a$ on the increasing branch and the relation \eqref{eq:recover}
determine $r=r^+(a)$ and $R$ as analytic functions of $(a,p)$, since
$a_r(r_G,p)>0$ and $\chi_r(R_G,p)>0$. The functions in \eqref{eq:logratio}
are analytic on a neighborhood of the integration intervals, which lie strictly
between $x$ and $1$. For example, $\chi=k-(4/N)\log a(r,p)$ and
$W=\chi_r/(1-r)$. Thus $\log(m^0/E^+)$ is analytic near the crossing.
At the crossing, its derivative with respect to $a$ is
\[
 \frac{4(R_G-r_G)}{Na_G(1-R_G)(1-r_G)}>0
\]
by \eqref{eq:transition}. The implicit function theorem gives an
analytic zero, which uniqueness identifies with $a_G(p)$ for nearby
admissible $p$. At $p=2^*$ this argument uses only the analytic extensions
of the scalar functions and makes no variational assertion for $p>2^*$.

\lead{Convergence on each branch.}
For $0<a<a_+(p)$, the two simple roots $s^\pm$ depend continuously
on $(p,a)$. To include their common endpoint, consider the map
\[
 s\longmapsto\operatorname{sgn}(s-\kappa_*(p))
                  \sqrt{a_+(p)^2-M(s,p)}
\]
near $s=\kappa_*(p)$. Taylor's formula factors the radicand into
$(s-\kappa_*(p))^2$ times an analytic function with value
$-M_{ss}(\kappa_*(p),p)/2>0$ at the maximum. The signed square root
is therefore jointly analytic in $(s,p)$ with positive $s$-derivative
there. Evaluating its local inverse at $\mp\sqrt{a_+(p)^2-a^2}$
gives continuity of $s^\pm$ up to the endpoint and the expansion
\[
 s^\pm(p,a)=\kappa_*(p)\ \mp
 \sqrt{\frac{2(a_+(p)^2-a^2)}{-M_{ss}(\kappa_*(p),p)}}
 +O\big(a_+(p)^2-a^2\big).
\]
Section~\ref{sec:weighted} and the scaling in Section~\ref{sec:norm}
give continuity of the pairs. If $I\subset(0,a_+(p_\infty))$ is a compact
interval, continuity of $a_+$ ensures that $I$ lies in
$(0,a_+(p))$ for all nearby $p$. Compactness then gives uniform convergence
on $I$. Taking $p_\infty=2^*$ for $N\ge3$ also proves
Theorem~\ref{th:critical}\textup{(ii)}.
\end{proof}

\begin{remark}\label{rem:nonuniform-limits}
For $N=3$ and $2<q<10/3$, the convergence of $\omega^-(p,a)$ in
Theorem~\ref{th:critical}\textup{(ii)} is not uniform near $a=0$.
Indeed, $s^-(p,a)\to\infty$ as $a\downarrow0$ for each $10/3<p\le6$.
By Proposition~\ref{prop:height} and Lemma~\ref{lem:freq}, the frequency
then tends to infinity for $p<6$ and to zero for $p=6$. Together with
Proposition~\ref{prop:passage} at fixed $0<a<a_+(6)$, this gives
\[
 \lim_{p\uparrow6}\lim_{a\downarrow0}\omega^-(p,a)=+\infty,\qquad
 \lim_{a\downarrow0}\lim_{p\uparrow6}\omega^-(p,a)=0 .
\]
\end{remark}

\lead{The frequencies relative to $\omega_*$.}
Under the assumptions of Remark~\ref{rem:nonuniform-limits}, fix
$a\in(0,a_+(6))$ so small that $\omega^-(6,a)<\omega_*(6)$.
By continuity of $\omega^-(p,a)$ and $\omega_*(p)$ at $p=6$
and \eqref{eq:order},
\begin{equation}\label{eq:sameside}
 \omega^+(p,a)<\omega^-(p,a)<\omega_*(p)
 \qquad\text{for all $p<6$ sufficiently close to $6$.}
\end{equation}
By Corollary~\ref{cor:comparison}, $\omega_*(p)$ is the frequency
at the unique mass maximum on the branch in \cite{JZZ}. Thus the ordering
$\omega_1<\omega_*<\omega_2$ in \cite[v4, Section~8, p.~31]{JZZ}
can fail. The multiplicity conclusion of \cite[Theorem~1.2(iv-1)]{JZZ}
still follows for these powers from Theorem~\ref{th:count}\textup{(i)}.

For $\omega=1$, $N=3$, $2<q<4$ and $\mu$ sufficiently large,
D\'avila, del Pino and Guerra \cite[Theorem~1.1]{DPG} obtained at least
three positive radial solutions for $p<6$ close to six.
The following corollary describes the concentrating solution at any
prescribed positive frequency in the mixed regime.

\begin{corollary}[Concentration at a prescribed frequency]\label{cor:escape}
Let $N=3$, $2<q<10/3$ and $\mu>0$.
Fix $\Omega>0$. For each $10/3<p<6$, take a positive
solution with the largest ratio at frequency $\Omega$. As $p\uparrow6$,
its mass tends to zero and its maximum tends to infinity.

For each $0<\Omega<\max_{s>0}\omega(s,6)$ there exists
$\delta=\delta(q,\mu,\Omega)\in(0,8/3)$ such that for every
$p\in(6-\delta,6)$ there are at least three positive solutions at frequency
$\Omega$, distinct up to translations and with pairwise distinct masses.
\end{corollary}
\begin{proof}
For $10/3<p<6$, the endpoint limits $\omega(0+,p)=0$ and
$\omega(+\infty,p)=+\infty$ give a root of $\omega(s,p)=\Omega$.
Corollary~\ref{cor:fixed} shows that there are only finitely many roots, so
one of them is largest.

Since $\omega(+\infty,6)=0$, we can choose $S$ arbitrarily large
with $\omega(S,6)<\Omega$. For each such $S$,
Section~\ref{sec:weighted} gives $\omega(S,p)<\Omega$ for $p$ close
to six. As $\omega(+\infty,p)=+\infty$, the largest root exceeds
$S$ and hence tends to infinity as $p\uparrow6$. The bound
$s=\kappa(u)\le q\norm{u}_\infty^{p-q}/(\mu p)$ then implies
$\norm{u}_\infty\to\infty$. Proposition~\ref{prop:height}\textup{(iii)}
yields $\norm{u}_2\to0$.

If $\Omega<\max_{s>0}\omega(s,6)$, choose $s_0<S$ with
$\omega(s_0,6)>\Omega$, increasing $S$ if necessary. For $p<6$
close to six, $\omega(s_0,p)>\Omega>\omega(S,p)$. Continuity and
the endpoint limits give a root in each of $(0,s_0)$, $(s_0,S)$ and
$(S,\infty)$. Corollary~\ref{cor:fixed} gives pairwise distinct
masses for these three profiles.
\end{proof}

\appendix

\section{A comparison of the moments in dimensions at least three}
\label{momcom}

Assume $N\ge3$ and $\bar{p}<q<p\le 2^*$. To prove \eqref{crit}, we must show
that the quadratic form is strictly positive on $T\cap\ker m_p$.
The coefficient $2/(q\gamma_q)-1$ of the lower-power moment is negative
in this range. We therefore impose $m_p(H)=0$ directly in \eqref{eq:prebl}
before estimating the remaining integral.

\subsection{Reduction to an averaged ratio}
Set $U=u/u(0)$ and $I(j)=\norm{U}_j^j$ for $2\le j\le 2^*$.
For $2<j\le2^*$, define $\mathcal J_j$ as in the proof of
Proposition~\ref{th:moment}, with $U$ in place of $u$.
By \eqref{eq:y}, $\dd y=z\dd x$ with $z>0$. The logarithmic slope $y$
increases from zero to infinity. Indeed, if it were bounded, $u$ would
have a polynomial lower bound, contrary to its exponential decay.
Write $r=r(y)$ for the inverse function when integrating with respect to $y$.
The strict decrease of $U^{j-2}$ gives the first relation below, and
integration by parts as in Proposition~\ref{th:moment} gives the second.
\[
 \mathcal J_j(r)>0\quad(r>0),\qquad
 \int_0^\infty\mathcal J_j\dd y=\gamma_j,\qquad 2<j\le2^* .
\]

For $2<i<j\le 2^*$, the ratio $\mathcal J_j/\mathcal J_i$ decreases
strictly with $r$.
Under the probability measure $\dd\nu=U^2\dd\xi/I(2)$, the functions
\[
 v_i=\frac{I(2)}{I(i)}U^{i-2},\qquad
 v_j=\frac{I(2)}{I(j)}U^{j-2}
\]
both have mean one. Since $(j-2)/(i-2)>1$, $v_j$ is a strictly convex
function of $v_i$. Consider the conditional means of the pair
$(v_i,v_j)$ on $B_r$ and on its complement. The line joining these
two points passes through their weighted mean $(1,1)$ and has slope
$\mathcal J_j(r)/\mathcal J_i(r)$ by the identity
$\mathcal J_i(r)=\int_{B_r}(v_i-1)\dd\nu$ and the corresponding
identity for $\mathcal J_j$. Both conditional means lie above the
graph by Jensen's inequality. Their first coordinates lie on opposite
sides of $v_i(r)$, so the line lies strictly above the graph at $v_i(r)$.
Thus
\[
 v_j(r)-1-\frac{\mathcal J_j(r)}{\mathcal J_i(r)}\big(v_i(r)-1\big)<0.
\]
The derivative of $\mathcal J_j/\mathcal J_i$ has the sign of this
expression, which proves strict monotonicity.

Set $\mathcal R=\mathcal J_{2^*}/\mathcal J_q$ and
$\mathcal W_q=\mathcal J_{2^*}-\mathcal J_q$. As above, the strict decrease
of $U^{2^*-q}$ gives $\mathcal W_q>0$. Since $\mathcal R$ is decreasing, its
finite limit at zero in \eqref{rzero} bounds it on $(0,\infty)$. Together
with $0<\mathcal J_p\le\mathcal J_{2^*}$ and
$\int_0^\infty\mathcal J_q\dd y=\gamma_q$, this places both
$\mathcal R$ and $\mathcal J_p/(\gamma_p\mathcal J_q)$ in
$L^2((0,\infty),\mathcal J_q\dd y)$.

The proof of strict positivity reduces to the weighted average estimate
\begin{equation}\label{target}
 \frac{q\gamma_q-2}{q}\frac{\int_0^\infty\mathcal R\mathcal W_q\dd y}{\int_0^\infty\mathcal W_q\dd y}
 <\eta_N,\qquad
 \eta_N=\begin{cases}199/200,&N=3,\\61/72,&N\ge4.\end{cases}
\end{equation}
To see why \eqref{target} implies \eqref{crit}, work in
$L^2((0,\infty),\mathcal J_q\dd y)$ and set
\[
 h_p=\frac{\mathcal J_p}{\gamma_p\mathcal J_q},\qquad
 \norm{h_p}^2=\int_0^\infty\frac{\mathcal J_p^2}{\gamma_p^2\mathcal J_q}\dd y .
\]
We first show that $\norm{h_p}^2\le\norm{\mathcal R}^2$. Equality
holds for $p=2^*$. For $p<2^*$, the difference
$\mathcal J_{2^*}-\mathcal J_p/\gamma_p$ has zero integral. The strict
decrease of $\mathcal J_{2^*}/\mathcal J_p$ gives a single change of
sign, from positive to negative. The weight
$(\mathcal J_{2^*}+\mathcal J_p/\gamma_p)/\mathcal J_q$ is decreasing.
Subtracting its value at the sign change preserves the integral of the product
and makes the integrand nonnegative. This proves the norm comparison. Since $\int_0^\infty\mathcal W_q\dd y=1-\gamma_q$,
\eqref{target} now yields
\[
 \norm{h_p}^2\le \int_0^\infty \frac{\mathcal J_{2^*}^2}{\mathcal J_q}\dd y
       =1+\int_0^\infty\mathcal R\mathcal W_q\dd y
       \le 1+\eta_N\frac{q(1-\gamma_q)}{q\gamma_q-2}
       <\frac{q-2}{q\gamma_q-2}.
\]
For a smooth, compactly supported radial $H\in T\cap\ker m_p$, set
$g=D(H/u)/z$. The moment identities in Proposition~\ref{th:moment} give
\[
 g\perp h_p,\qquad \frac{m_q(H)}{qA_q}=-\langle g,1\rangle,\qquad
 \langle 1,h_p\rangle=1,\qquad \norm{1}^2=\gamma_q .
\]
Since $g\perp h_p$, only the projection of $1$ onto $h_p^\perp$
contributes to $\langle g,1\rangle$. Cauchy--Schwarz therefore gives
\[
 \left(\frac{m_q(H)}{qA_q}\right)^2
 =\left\langle g,1-\frac{h_p}{\norm{h_p}^2}\right\rangle^2
 \le\left(\gamma_q-\frac1{\norm{h_p}^2}\right)
    \int_0^\infty\mathcal J_qg^2\dd y .
\]
Since $\om P\ge q(1-\gamma_q)A_q\mathcal J_q$, it follows from \eqref{eq:prebl} that
\begin{equation}\label{eq:proj}
 Q(H)\ge qA_q
 \left[2(1-\gamma_q)-(q-2)\left(\gamma_q-\frac1{\norm{h_p}^2}\right)\right]
                 \int_0^\infty \mathcal J_q g^2\dd y .
\end{equation}
The bound on $\norm{h_p}^2$ gives a strictly positive lower bound for the coefficient, since
\[
 2(1-\gamma_q)-(q-2)\left(\gamma_q-\frac1{\norm{h_p}^2}\right)
 =\frac{q-2}{\norm{h_p}^2}-(q\gamma_q-2)
 \ \ge\ \frac{q(q\gamma_q-2)(1-\eta_N)(1-\gamma_q)}
                  {q\gamma_q-2+\eta_N q(1-\gamma_q)}>0 .
\]
The lower bound for this coefficient depends only on $N$ and $q$.

To extend \eqref{eq:proj} to every $H\in T\cap\ker m_p$, use the
approximation from Proposition~\ref{th:moment}. Two fixed radial test
functions suffice to correct both constraints because $u$ and $u^{p-1}$
are linearly independent. For the corrected approximants $H_n$,
$D(H_n/u)/z$ converges to $g$ in $L^2$ on compact subintervals of
$0<y<\infty$. Pass to the limit on each compact subinterval, then exhaust
$(0,\infty)$ to obtain \eqref{eq:proj}. If $Q(H)\le0$, then $g=0$ almost everywhere.
It follows that $H/u$ is constant, and $\int uH\dd\xi=0$ forces this constant to vanish.

\subsection{Comparison with the Sobolev profile}
Set $\tau=-\log U(r)$. Then $\dd\tau=y\dd x$ and
$r^{N-1}\dd r=f(\tau)\dd\tau$, where $f(\tau)=r^N/y$. In particular,
\[
 I(j)=\om\int_0^\infty e^{-j\tau} f(\tau)\dd\tau .
\]
To compare the logarithmic slope of $U$ with that of the Sobolev
profile, we prove
\begin{equation}\label{tal}
 z>2y-\frac{2y^2}{N-2},\qquad
 y\ge (N-2)(1-e^{-2\tau/(N-2)}).
\end{equation}
Indeed, \eqref{eq:y} gives
\[
 z-2y+\frac{2y^2}{N-2}
 =\frac{2r^2}{(N-2)\rho}(NP-DP)>0.
\]
To see the strict inequality, suppose first that $DP>0$. Up to the
radius under consideration, both $u^2$ and $DP/\rho$ are positive and
strictly decreasing. Their product $r^{-N}DP$ is therefore strictly
decreasing, and integration gives $NP>DP$. If $DP\le0$, the same inequality
follows from $P>0$. For the second inequality in \eqref{tal}, integrate
$\dd y/\dd\tau=z/y>2-2y/(N-2)$ with $y(0)=0$.

For the Sobolev profile $U_B=(1+r^2)^{-(N-2)/2}$, both inequalities
in \eqref{tal} become equalities. Let $f_B$ be its volume density. Then
\[
 (\log f)'(\tau)=\frac N y-\frac z{y^2}
 \le\frac{N-2}{y}+\frac2{N-2}\le(\log f_B)'(\tau).
\]
By \eqref{eq:zupper}, $y\le2\tau$ and $(\log f)'(\tau)\ge(N-2)/(2\tau)$.
Thus $f/f_B$ is decreasing, whereas $f/\tau^{N/2-1}$ is increasing.
We use the following consequence of Chebyshev's integral inequality.
Suppose the ratio of the first of two densities to the second is increasing.
After normalization, the expectation of any increasing integrable function
under the first density is then at least its expectation under the second.

Since $U(0)=1$, the small-ball asymptotics of $\mathcal J_j$ give
\begin{equation}\label{rzero}
 \mathcal R(0+)=
 \frac{I(q)}{I(2^*)}\frac{I(2)-I(2^*)}{I(2)-I(q)}
 \le\frac{2^*-2}{q-2}\frac{I(q)}{I(2^*)},
\end{equation}
where the inequality uses $(1-U^{2^*-2})/(1-U^{q-2})\le(2^*-2)/(q-2)$ for $r>0$.

\subsection{Dimensions four and higher}
Multiplying $f$ and $f_B$ by $e^{-2^*\tau}$ preserves their ratio.
The density comparison applied to the increasing function
$e^{(2^*-q)\tau}$ gives
\[
 \frac{I(q)}{I(2^*)}\le
 \frac{\mathrm B(N/2,(N-2)q/2-N/2)}{\mathrm B(N/2,N/2)} .
\]
Let $t=(2^*-q)/(2^*-\bar{p})\in(0,1)$. The second argument of the beta
function in the numerator is $N/2-4t/N$. The integral representation
shows that the beta function is convex in this argument. Decreasing the
second argument of the beta function in the denominator by one multiplies
its value by $2(N-1)/(N-2)\le3$. Convexity and $0\le4t/N\le t$ therefore
give the bound $1+2t$ for the quotient. Combining this with \eqref{rzero} yields
\[
 \frac{q\gamma_q-2}{q}\mathcal R(0+)
 \le\frac{2(1-t)(1+2t)}{N(1-4t/N^2)(1-2t/N)}
 \le\frac{(1-t)(1+2t)}{2(1-t/4)(1-t/2)}\le\frac{61}{72}.
\]
For the last inequality, the denominator of the middle fraction is at
most $2$, and its excess over the numerator is
$\frac94(t-\frac59)^2+\frac{11}{36}$. Since $\mathcal R$ decreases
strictly and $\mathcal W_q\dd y>0$, its weighted average is strictly below
$\mathcal R(0+)$. This proves \eqref{target} for $N\ge4$.

\subsection{The three-dimensional estimate}
In dimension three, $2^*=6$ and $q/(q\gamma_q-2)=2q/(3q-10)$. For $0<h<1$, let
\[
 B_j(h)=\int_h^1 t^{j-4}\sqrt{1-t^2}\dd t,\qquad
 T_h(q)=\frac{B_q(h)(B_2(h)-B_6(h))}
              {B_6(h)(B_2(h)-B_q(h))}.
\]
The three-dimensional Sobolev profile has infinite $L^2$-norm. We
therefore compare its three moments on balls and then average over the
radius. For the intermediate exponents, a separate estimate controls
the weight of the region $\tau\le1/10$. Combining the estimates on
this region and its complement yields the factor $\vartheta_0=1-(7/10)(12/625)$
in the bound below.

\begin{lemma}[Truncated Sobolev moments]\label{numeric}
Let $10/3<q<6$. Then for every $0<h<1$,
\[
 \frac{3q-10}{2q}T_h(q)<\eta_3
 \begin{cases}
  1/\vartheta_0,&31/8<q<17/4,\\
  1,&\text{otherwise}.
 \end{cases}
\]
\end{lemma}
In Appendix~\ref{cert} we prove the lemma by comparing $T_h(q)$ with
$B_q(0)/B_6(0)$ and using logarithmic convexity.

\lead{Averaging with respect to the truncation radius.}
The smooth decreasing function $L_0=f/f_B$ tends to zero. A positive
limit would contradict $I(2)<\infty$ because the Sobolev profile has
infinite $L^2$-norm. Write
$L_0(\tau)=\int_\tau^\infty(-L_0'(T))\dd T$, apply Tonelli's theorem
and set $t=e^{-\tau}$ to obtain
\[
 I(j)=\om\int_0^\infty B_j(e^{-T})(-L_0'(T))\dd T,\qquad j=2,q,6.
\]
For a fixed $q<6$, let $L>1$ be the upper bound for $T_h(q)$ given by
Lemma~\ref{numeric}. The bound $T_h(q)\le L$ is equivalent to
\[
 \frac{B_6}{B_2}\ge
 \frac{B_q/B_2}{L-(L-1)B_q/B_2}.
\]
Apply Jensen's inequality to the convex function
$t\mapsto t/[L-(L-1)t]$ on $[0,1]$, with probability measure
$\om B_2(e^{-T})(-L_0'(T))\dd T/I(2)$. This gives the same inequality
with $I(j)$ in place of $B_j$ for $j=2,q,6$. By \eqref{rzero}, it follows
that $\mathcal R(0+)\le L$. The strict decrease of $\mathcal R$ now gives
\eqref{target} outside the intermediate interval in Lemma~\ref{numeric}.

\lead{The remaining case $31/8<q<17/4$.}
Let $\mathbb E_0$ denote the average over
$\{\xi\in\R^3:\tau(|\xi|)\le1/10\}$ with respect to $U(\xi)^2\dd\xi$.
For a function $g$ of $\tau$, this average is
\[
 \mathbb E_0 g=
 \frac{\int_0^{1/10} g(\tau) f(\tau)e^{-2\tau}\dd\tau}
      {\int_0^{1/10} f(\tau)e^{-2\tau}\dd\tau}.
\]
Comparison of $f$ with $\sqrt{\tau}$ gives
\[
 \frac{I(2)-I(6)}{I(2)-I(q)}
 \le\frac{1-(2/6)^{3/2}}{1-(2/q)^{3/2}}<\frac43 .
\]
Indeed, the quotient on the left is the expectation of the decreasing
function $(1-e^{-4\tau})/(1-e^{-(q-2)\tau})$ under the probability
measure proportional to $f(\tau)e^{-2\tau}(1-e^{-(q-2)\tau})\dd\tau$
on $(0,\infty)$. Replacing $f$ by $\sqrt{\tau}$ gives the stated upper
bound, which is largest on the closed interval at $q=31/8$. On
$\tau\le1/10$, compare with the density proportional to $\sqrt\tau\,e^{-2\tau}$
and use $e^{-1/5}\le e^{-2\tau}\le1$ to obtain
$\mathbb E_0\tau\ge 3e^{-1/5}/50>6/125$.

On $[0,1/10]$, the concave function
\[
 \psi(\tau)=\tfrac34(1-e^{-4\tau})-(1-e^{-9\tau/4})
\]
is bounded below by $0.4\tau$. By concavity it suffices to check the
two endpoints. Equality holds at zero. At the other endpoint, the
alternating Taylor estimates of orders four and three for $e^{-2/5}$
and $e^{-9/40}$, respectively, give $\psi(1/10)\ge29193/640000>1/25$.
Set $\widehat b_j=\mathbb E_0(1-e^{-(j-2)\tau})/(1-I(j)/I(2))$ for
$j=q,6$. At the radius $r_0$ with $\tau(r_0)=1/10$, the ball averages
give
\[
 \frac{\mathcal R(r_0)}{\mathcal R(0+)}
 =\frac{1-\widehat b_6}{1-\widehat b_q}\le 1-(\widehat b_6-\widehat b_q)
 \le 1-\mathbb E_0\psi(\tau)<1-12/625.
\]
Here $0\le \widehat b_q<1$ because the average of $1-e^{-(q-2)\tau}$
over the ball is strictly below its average over the whole space.
Moreover, the bound $4/3$ above and $q-2\le9/4$ give
$\widehat b_6-\widehat b_q\ge[I(2)/(I(2)-I(q))]\mathbb E_0\psi\ge\mathbb E_0\psi$.

It remains to estimate the fraction of the measure $\mathcal W_q\dd y$
carried by the ball. At its boundary, $y(r_0)\le1/5$. A further
density comparison gives, for $0<r\le r_0$,
\[
 \mathcal W_q(r)\le\frac{1}{I(6)}\int_{B_{r_0}}U^6\dd\xi
 \le \frac{\int_0^{3/5} s^{1/2}e^{-s}\dd s}{\Gamma(3/2)}<3/10 .
\]
Indeed, convexity gives $e^{-s}\le 1-2s/3$ on $[0,3/5]$ since
$e^{-3/5}<3/5$. The resulting bound for the quotient is
$\frac{2}{\sqrt\pi}(\frac35)^{3/2}(\frac23-\frac4{25})<3/10$.
Thus $\int_0^{y(r_0)}\mathcal W_q\dd y<3/50$, whereas
$\int_0^\infty\mathcal W_q\dd y=3/q-1/2\ge7/34$.
Hence the fraction of the measure $\mathcal W_q\dd y$ on this set is
less than $(3/50)/(7/34)=51/175<3/10$. On its complement,
$\mathcal R\le\mathcal R(r_0)$ by monotonicity. Consequently,
\[
 \frac{\int_0^\infty\mathcal R\mathcal W_q\dd y}{\int_0^\infty\mathcal W_q\dd y}
 <\left(1-\frac7{10}\frac{12}{625}\right)\mathcal R(0+)
 =\vartheta_0\mathcal R(0+).
\]
The truncated-moment estimate and Jensen's inequality give
$\mathcal R(0+)\le(\eta_3/\vartheta_0)2q/(3q-10)$. Substituting this
bound into the preceding estimate for the average cancels $\vartheta_0$.
This proves \eqref{target} in the intermediate range and completes
the proof of \eqref{crit}.

\section{An estimate for the truncated Sobolev moments}\label{cert}
\begin{proof}[Proof of Lemma~\ref{numeric}]
For $q$ up to $9/2$, the following estimate compares the truncated
quotient with the complete moments $B_q(0)$ and $B_6(0)$.
\[
 T_h(q)\le\frac{B_q(0)}{B_6(0)}
          \left(1-\frac{(q-4)_+^2}{16}\right)^{-1},
 \qquad \frac{10}{3}<q\le\frac92,\quad 0<h<1.
\]
Here $B_6(0)=\pi/16$, and $B_q(0)$ is finite since $q>3$.
Interpolation then covers the remaining exponents.

\lead{Comparison of the truncated moments.}
Let $s=q-4\in(-2/3,1/2]$ and $w(t)=\sqrt{1-t^2}$. The first estimate is
\[
 \frac{B_q(h)-B_6(h)}{B_2(h)-B_6(h)}
 \le c h^{\min\{1,1+s\}},\qquad c=\frac{27}{80}(2-s).
\]
To prove the claim, first take $q=4$ and consider the function
\[
 \frac{27}{40}h\big(B_2(h)-B_6(h)\big)-\big(B_4(h)-B_6(h)\big)
\]
together with its first derivative. Both vanish at $h=1$, and the
second derivative is $w(h)[27(1+5h^2)/40-3h]>0$. This proves the
bound for $q=4$. The pointwise estimate for $h\le t\le1$ is
\[
 t^s-t^2\le\frac{2-s}{2}(1-t^2)
 \begin{cases}
 h^s,&s\le0,\\
 1,&s\ge0.
 \end{cases}
\]
For $s\le0$, write $t^s-t^2=t^s(1-t^{2-s})$ and use
$1-t^{2-s}\le(1-s/2)(1-t^2)$. For $s\ge0$, use convexity of
$s\mapsto t^s$ on $[0,2]$. Integrating against $w(t)$ from $h$ to $1$
and applying the bound for $q=4$ proves the claim.

The quotient $T_h(q)$ can be written as $B_q(h)/B_6(h)$ divided by
$1-(B_q(h)-B_6(h))/(B_2(h)-B_6(h))$. The comparison with the complete
moments will therefore follow once we prove
\[
 F(h):=\big(1-c h^{\min\{1,1+s\}}\big)B_6(h)-\ell B_q(h)\ge0,
 \qquad \ell=\left(1-\frac{s_+^2}{16}\right)\frac{B_6(0)}{B_q(0)}.
\]
The identity $F(1)=0$ holds for either sign of $s$. To bound $\ell$, use the identity
\[
 (1+s)B_q(0)=\int_0^1\frac{t^{2+s}}{\sqrt{1-t^2}}\dd t,
\]
obtained by integration by parts.

\lead{The case $-2/3<s\le0$.}
The integral identity gives $(1+s)B_q(0)\ge\pi/4$, so
$\ell\le(1+s)/4$ and $\ell+c<1$. Differentiating $F$ gives
\[
 H(h):=\frac{F'(h)}{h^s w(h)}
   =\ell-h^{2-s}+ch^3-c(1+s)\frac{B_6(h)}{w(h)}
\]
and
\[
 \frac{H'(h)}{h^2}=-(2-s)h^{-1-s}+c(4+s)
       -c(1+s)\frac{B_6(h)}{h w(h)^3}.
\]
The right-hand side is strictly increasing in $h$. For the last term,
substitute $\sqrt{1-t^2}=w(h)z$ to obtain
\[
 \frac{B_6(h)}{h w(h)^3}
   =\int_0^1 z^2\sqrt{1+(h^{-2}-1)(1-z^2)}\dd z,
\]
which is decreasing in $h$. Thus $H'$ can change sign only from
negative to positive. Since $H(1-)=\ell-1+c<0$, the only possible
sign change of $H$ is from positive to negative. Thus $F$ attains
its minimum at an endpoint, and $F(0)=F(1)=0$ gives $F\ge0$.

\lead{The case $0<s\le1/2$.}
In this range the coefficient satisfies
\[
 \frac{1+s}{4}\le\ell\le\frac{3\pi}{32}(1+s),\qquad \ell+c<1 .
\]
The upper bound for $\ell$ follows from
$(1+s)B_q(0)\ge\int_0^1 t^3/w(t)\dd t=2/3$.
For the lower bound, $t^s\le1-s(1-t)$ gives
\[
 \frac4\pi(1+s)B_q(0)
 \le 1-\left(1-\frac{8}{3\pi}\right)s\le1-\frac{s^2}{16}.
\]

First suppose $0<h\le1/10$. The bounds $B_6(0)-B_6(h)\le h^3/3$
and $B_q(0)-B_q(h)\ge w(h)h^{1+s}/(1+s)$ give
\[
 \frac{F(h)}{B_6(0)}
 \ge \frac{s^2}{16}-\left(c+\frac{1}{300B_6(0)}\right)h
       +\frac{w(h)}{4B_6(0)}h^{1+s}
 \ge\frac{s^2}{16}-\left(\frac{693}{1000}-\frac{s}{3}\right)h
       +\frac54 h^{1+s}.
\]
Put $b=693/1000-s/3$. Maximizing $bh-5h^{1+s}/4$ over $h\ge0$
shows that it suffices to prove
\[
 \frac{sb}{1+s}\left(\frac{4b}{5(1+s)}\right)^{1/s}
 \le\frac{s^2}{16}.
\]
After taking logarithms, the required bound follows from
\[
 \begin{aligned}
 (1+s)\log\frac{b}{1+s}+s\log\frac{16}{s}
 &\le \log\frac25+\frac{453}{400}
          +s\left(\log16-\frac{17}{6}\right)\\
 &<\log\frac54 .
 \end{aligned}
\]
For the first inequality, bound $\log(b/(1+s))$ and $\log(16/s)$
using the tangent lines to $\log$ at $2/5$ and $40$, respectively.
The second follows from $\log16<17/6$ and
$\log(25/8)=\log 2+2\log(5/4)>0.69+4/9>453/400$.

Now take $1/10\le h<1$ and set
\[
 H(h):=\frac{F'(h)}{w(h)}
 =\ell h^s-h^2+ch^3-c\frac{B_6(h)}{w(h)}.
\]
At the right endpoint, $H(1-)=\ell-1+c<0$. At the left endpoint,
the monotonicity of $10^{-s}/(1-s)$ on $[0,1/2]$ gives
$10^{-s}\ge 2(1-s)/\sqrt{10}$. Combining this with
$B_6(0)/w(1/10)<1/5$ gives
\[
 H(1/10)\ge\frac{1-s^2}{2\sqrt{10}}-\frac1{100}-\frac c5>0,
\]
where concavity in $s$ reduces the strict inequality to the endpoint
values at $0$ and $1/2$. To determine the sign changes of $H$, write
\[
 \frac{H'(h)}h=\ell s h^{s-2}-2+4ch-c f(h),\qquad
 f(h)=\frac{B_6(h)}{w(h)^3}
     =\int_0^1 z^2\sqrt{1-z^2+h^2z^2}\dd z .
\]
Differentiating under the integral sign gives
$0\le h f''(h)\le f'(h)\le\int_0^1 z^4\dd z=1/5$. Hence
\[
 h^{3-s}\left(\frac{H'(h)}h\right)'
 =-\ell s(2-s)+c h^{3-s}\big(4-f'(h)\big)
\]
is strictly increasing, since
$(3-s)(4-f'(h))-h f''(h)\ge(5/2)(19/5)-1/5>0$.
Thus $H'/h$ first decreases and then increases, with either interval
possibly empty. The set where $H'<0$ is therefore an interval. Since
$H(1/10)>0$ and $H(1-)<0$, it follows that $H$ changes sign exactly
once, from positive to negative. Hence $F$ attains its minimum on
$[1/10,1]$ at an endpoint. Both endpoint values are nonnegative,
which completes the comparison with the complete moments.

\lead{Estimate of the complete moments.}
The integral $\int_0^1 t^{2+s}/w(t)\dd t$ is convex in $s$ on $[-1,0]$
and takes the values $1$ and $\pi/4$ at the two endpoints, respectively.
Thus, for $-2/3<s\le0$,
\[
 \frac4\pi(1+s)B_q(0)\le 1-(4/\pi-1)s\le 1-\frac{11}{40}s .
\]
For $0\le s\le1/2$, the corresponding upper bound is
\[
 \frac4\pi(1+s)B_q(0)\le 1-\frac9{50}s+\frac3{100}s^2 .
\]
The left-hand side is the mean of $t^s$ under the probability measure
$4t^2\dd t/(\pi w(t))$ on $(0,1)$. The means of $t,t^2,t^3$ are
$8/(3\pi),3/4,32/(15\pi)$, respectively. The bounds $3.14<\pi<22/7$
then give lower bounds of $3/20,1/20,1/50$ for the means of
$1-t,(1-t)^2,(1-t)^3$, respectively. Integrating the estimate
\[
 t^s\le 1-s(1-t)-\frac{s(1-s)}2(1-t)^2
             -\frac{s(1-s)(2-s)}6(1-t)^3
\]
and using $2-s\ge3/2$ proves the claim.

Combining these estimates with the comparison just proved yields
\[
 \frac{3q-10}{2q}T_h(q)\le
 \frac{2(2+3s)}{(1+s)(4+s)}
 \begin{cases}
 1-11s/40,&-2/3<s\le0,\\[2pt]
 \displaystyle\frac{1-9s/50+3s^2/100}{1-s^2/16},&0<s\le1/2 .
 \end{cases}
\]
We compare the right-hand side with $199/200$ outside $(-1/8,1/4)$
and with $126/125<\eta_3/\vartheta_0$ inside that interval.
For $s\le-1/8$ and $-1/8\le s\le0$, respectively, clearing the
positive denominators reduces the two bounds to
\[
 529s^2+15s-4>0,\qquad 1329s^2+70s+16>0.
\]
The first polynomial decreases up to $-1/8$ and is positive there.
The second has negative discriminant and positive leading coefficient.
For $0\le s\le1/4$, the required bound follows from
\[
 32-240s+1716s^2-495s^3-63s^4\ge32-240s+1500s^2>0.
\]
For $1/4\le s\le1/2$, the required inequality is
\[
 -199s^4-1571s^3+5460s^2-976s-64>0 .
\]
Writing $G$ for this polynomial, we have $G''(s)\ge G''(1/2)=5610$,
$G'(1/4)=1447$ and $G(1/4)=2029/256$. Hence $G>0$ throughout the
interval. This proves the lemma up to $q=9/2$. At this endpoint the
estimate gives $T_h(9/2)\le11744/4725<5/2$.

\lead{The case $9/2<q<6$.}
Fix $h$ and write $B_j=B_j(h)$. By H\"older's inequality,
$\log(B_2/B_q)$ is concave in $q$. The map $t\mapsto\log(e^t-1)$
is increasing and concave for $t>0$, so the identity
\[
 \log T_h(q)=\log(B_2/B_6-1)-\log\big(\exp(\log(B_2/B_q))-1\big)
\]
shows that $T_h$ is logarithmically convex. Interpolation between
$9/2$ and $6$, together with $T_h(6)=1$, gives
\[
 \frac{3q-10}{2q}T_h(q)
 \le \frac{3q-10}{2q}\left(\frac52\right)^{2(6-q)/3}.
\]
The logarithmic derivative of this upper bound is
$10/[q(3q-10)]-(2/3)\log(5/2)$. Since $\log(5/2)>9/10$, this
derivative is less than $1/25$ on $[9/2,5]$ and negative for $q\ge5$.
The upper bound is therefore at most $e^{1/50}$ times its value
$35/36$ at $9/2$. Finally,
$(35/36)e^{1/50}<(35/36)(50/49)<199/200$ by $e^x<(1-x)^{-1}$
for $0<x<1$.
\end{proof}

\section{The limiting frequency of concentrating profiles}\label{app:frequency}
\begin{proof}[Proof of Lemma~\ref{lem:freq}]
Use the rescaling in Proposition~\ref{prop:height}\textup{(iii)}
and suppress the sequence index. At $p=2^*$, the identities in \eqref{eq:ids} give
\[
 b\norm{w}_2^2=(1-\gamma_q)\mu H^{q-p}\norm{w}_q^q,
 \qquad b=\omega H^{-(p-2)}\to0 .
\]
\lead{The case $N\ge5$.}
Choose $N/2<d<N-2$ in \eqref{eq:power}. Dominated convergence gives
finite positive limits for $\norm{w}_2^2$ and $\norm{w}_q^q$.
The rescaled identity then gives a positive limit for
$\omega/H^{q-2}$, and hence $\omega\to\infty$.

\lead{The four-dimensional case.}
Choose $1<d<2$ so close to $2$ that $\ell_d=2-d<(q-2)/2$.
The argument in Proposition~\ref{prop:height}\textup{(iii)} yields
$\norm{w}_2^2\le C b^{-\ell_d}$. Indeed, \eqref{eq:power} controls
the integral on the ball of radius $\sqrt{2C_0/b}$, and \eqref{eq:rescaledpot}
gives an exponential comparison outside the ball. Both estimates apply
for $q<\bar{p}$. Local convergence to $W_*$ also gives
$\int_{B_1}w^q\dd\zeta\ge c>0$. Substituting these bounds into the
rescaled identity yields
\[
 \omega^{1-\ell_d}=H^{2(1-\ell_d)}b^{1-\ell_d}
                 \ge cH^{q-2-2\ell_d}\longrightarrow\infty .
\]

\lead{The three-dimensional case.}
To bound the rescaled mass from below, compare the rescaled profile
with the solution of $(-\Delta+b)\phi=0$ that agrees with the profile
on the unit sphere and decays at infinity. This exterior comparison gives
$w(r)\ge w(1)r^{-1}e^{-\sqrt b(r-1)}$ for $r\ge1$. Thus
\[
 \norm{w}_2^2\ge\int_{|\zeta|\ge1}w^2\dd\zeta
 \ge\om w(1)^2\int_1^\infty e^{-2\sqrt b(r-1)}\dd r\ge c b^{-1/2}.
\]
Choose $d<1$ sufficiently close to one with $dq\ne3$. Set $R=b^{-1/2}$,
which exceeds one for large $H$. Using \eqref{eq:power} on the ball of
radius $R$ and $w^{q-2}\le CR^{-d(q-2)}$ outside it gives
\[
 \int_{|\zeta|<R}w^q\dd\zeta\le C R^{(3-dq)_+},\qquad
 \int_{|\zeta|\ge R}w^q\dd\zeta
 \le C R^{-d(q-2)}\int_{|\zeta|\ge R}w^2\dd\zeta .
\]
Add these estimates, divide by $\norm{w}_2^2$ and use the lower bound
on the rescaled mass to obtain
\[
 \frac{\norm{w}_q^q}{\norm{w}_2^2}\le C b^\nu,\qquad
 \nu=\tfrac12\min\{1-(3-dq)_+,\,d(q-2)\}>\frac{q-2}{4}.
\]
Indeed, as $d\uparrow1$, the exponent $\nu$ tends to
$\tfrac12\min\{1,q-2\}>(q-2)/4$ because $2<q<10/3$. Substitution in
the rescaled Pohozaev identity, with $b=\omega H^{-4}$, gives
\[
 \omega^{1-\nu}\le C H^{q-2-4\nu}\longrightarrow0 .
\]
Since $\nu<1$, this implies $\omega\to0$.
\end{proof}

\section{Cancellation in the differentiated radial form}\label{app:cancel}
To verify \eqref{eq:fluxcancel}, first combine the terms containing
$Dd$ and the derivatives of $Z$. Equation \eqref{eq:commute} and the
identity $D\rho=(N-2y)\rho$ yield
\begin{align*}
 &-\frac{6\rho c^2}{r^2}\big[Dd+(N-2y)d\big]
       +D\!\left(\frac{6\rho c^2 d}{r^2}\right)
        =\frac{\rho}{r^2}(12cd^2-12c^2d),\\
 &\mathcal D(yZh^2)+\frac1\rho D(\rho cZh^2)
        =2Zhc^2+(4Z-T_2)yh^3 .
\end{align*}
The second equality uses the identities
\[
 N DZ=-y(4Z-T_2),\qquad
 N\mathcal D Z=(Nh+c)(4Z-T_2),
\]
which follow from the definitions of $Z$ and $T_2$.
Collecting the remaining terms gives
\begin{align*}
 \mathcal DG+\rho^{-1}D\mathcal F
 ={}&\frac{4h}{r^2}(d-2c)^2+\frac{c}{r^2}(24d^2-44cd+16c^2)\\
 &+c^3\left(\frac{48z}{r^2}-4V-\frac{4V-Z}{N}\right)\\
 &+hc^2\left(\frac{24z}{r^2}-4V+3Z\right)+(4Z-T_2)yh^3 .
\end{align*}
Subtract $4G_2$ as in the identity preceding \eqref{eq:cancelzero}.
The additional term $-8c^2(d-2c)/r^2=(-8c^2d+16c^3)/r^2$ changes the
two coefficients in $\mathcal I$ to $-52$ and $32$, respectively.
The terms in $h^3$ simplify to $-yT_2h^3$, proving \eqref{eq:fluxcancel}.

\Needspace{9\baselineskip}
\section*{Declaration of AI assistance}
\noindent
We completed this work in collaboration with ChatGPT (OpenAI) and
checked some of the proofs with its assistance. We take full
responsibility for the content of this paper.


\begin{thebibliography}{99}
\bibitem{AIKSW}
T.~Akahori, S.~Ibrahim, H.~Kikuchi, M.~Shibata and J.~Wei,
Classification and qualitative properties of positive solutions to
double-power nonlinear stationary Schr\"odinger equations,
\arx{2510.12484v1}.

\bibitem{BS}
T.~Bartsch and N.~Soave, A natural constraint approach to normalized solutions of nonlinear
Schr\"odinger equations and systems,
\emph{J. Funct. Anal.} \textbf{272} (2017), 4998--5037. Correction,
\emph{ibid.} \textbf{275} (2018), 516--521.

\bibitem{Beckner}
W.~Beckner, Inequalities in Fourier analysis on $\R^n$,
\emph{Proc. Natl. Acad. Sci. USA} \textbf{72} (1975), 638--641.

\bibitem{BL}
H.~J.~Brascamp and E.~H.~Lieb, On extensions of the Brunn--Minkowski and
Pr\'ekopa--Leindler theorems, including inequalities for log concave functions, and with an
application to the diffusion equation,
\emph{J. Funct. Anal.} \textbf{22} (1976), 366--389.


\bibitem{BK}
H.~Brezis and T.~Kato, Remarks on the Schr\"odinger operator with
singular complex potentials, \emph{J. Math. Pures Appl.} (9) \textbf{58} (1979), 137--151.

\bibitem{BT}
B.~Buffoni and J.~Toland, \emph{Analytic Theory of Global Bifurcation: An Introduction},
Princeton Series in Applied Mathematics, Princeton University Press, Princeton, NJ, 2003.

\bibitem{CL}
T.~Cazenave and P.-L.~Lions, Orbital stability of standing waves for some nonlinear Schr\"odinger equations,
\emph{Comm. Math. Phys.} \textbf{85} (1982), 549--561.

\bibitem{baseCGNT}
S.-M.~Chang, S.~Gustafson, K.~Nakanishi and T.-P.~Tsai,
Spectra of linearized operators for NLS solitary waves,
\emph{SIAM J. Math. Anal.} \textbf{39} (2007), 1070--1111.


\bibitem{DPG}
J.~D\'avila, M.~del Pino and I.~Guerra, Non-uniqueness of positive ground states of
non-linear Schr\"odinger equations,
\emph{Proc. Lond. Math. Soc.} (3) \textbf{106} (2013), 318--344.

\bibitem{FrankSob}
R.~L.~Frank, \emph{Sobolev inequalities and uncertainty principles in
mathematical physics. Part I}, LMU Munich lecture notes, 2011,
\href{https://www.math.lmu.de/~frank/sobweb1.pdf}{Theorem~4.1}.

\bibitem{GNN}
B.~Gidas, W.-M.~Ni and L.~Nirenberg, Symmetry of positive solutions of nonlinear elliptic
equations in $\R^n$, in
\emph{Mathematical Analysis and Applications, Part A}, Adv. Math. Suppl. Stud., vol.~7A,
Academic Press, New York, 1981, pp.~369--402.

\bibitem{Jeanjean}
L.~Jeanjean, Existence of solutions with prescribed norm for semilinear elliptic equations,
\emph{Nonlinear Anal.} \textbf{28} (1997), 1633--1659.


\bibitem{JL}
L.~Jeanjean and T.~T.~Le, Multiple normalized solutions for a Sobolev critical Schr\"odinger equation,
\emph{Math. Ann.} \textbf{384} (2022), 101--134.


\bibitem{JLu}
L.~Jeanjean and S.-S.~Lu, A mass supercritical problem revisited,
\emph{Calc. Var. Partial Differential Equations} \textbf{59} (2020), Paper No.~174.

\bibitem{JZZ}
L.~Jeanjean, J.~Zhang and X.~Zhong, A global branch approach to normalized solutions for
the Schr\"odinger equation,
\emph{J. Math. Pures Appl.} (9) \textbf{183} (2024), 44--75.
Numbering as in \arx{2112.05869v4}.

\bibitem{KLT}
P.~Kfoury, S.~Le Coz and T.-P.~Tsai, Analysis of stability and instability for standing
waves of the double power one dimensional nonlinear Schr\"odinger equation,
\emph{C. R. Math. Acad. Sci. Paris} \textbf{360} (2022), 867--892.

\bibitem{baseKwong}
M.~K.~Kwong,
Uniqueness of positive solutions of $\Delta u-u+u^p=0$ in $\R^n$,
\emph{Arch. Rational Mech. Anal.} \textbf{105} (1989), 243--266.


\bibitem{LRN}
M.~Lewin and S.~Rota Nodari, The double-power nonlinear Schr\"odinger equation and its
generalizations: uniqueness, non-degeneracy and applications,
\emph{Calc. Var. Partial Differential Equations} \textbf{59} (2020), 197.

\bibitem{LLSZ}
M.~Liu, T.~Liu, L.~Song and W.~Zou, Uniqueness and nondegeneracy of positive
solutions to Sobolev critical elliptic equations, preprint (2026), \arx{2612.28736v1}.

\bibitem{LW}
T.~Liu and Y.~Wu, Extremal values of $L^2$-Pohozaev manifolds and their applications,
\emph{Discrete Contin. Dyn. Syst.} \textbf{53} (2026), 30--54.
See also \arx{2412.00633v1}.
\bibitem{Luo}
H.~Luo, Uniqueness of positive normalized solutions for the double-power nonlinear
Schr\"odinger equation in $\R^3$, preprint (2026), \arx{2611.38524v2}.

\bibitem{Maeda}
M.~Maeda, Stability and instability of standing waves for 1-dimensional nonlinear
Schr\"odinger equation with multiple-power nonlinearity,
\emph{Kodai Math. J.} \textbf{31} (2008), 263--271.


\bibitem{degDLMF}
F. W. J. Olver et al. (eds.), \emph{NIST Digital Library of
Mathematical Functions}, National Institute of Standards and
Technology, Sections \href{https://dlmf.nist.gov/10.30}{10.30} and
\href{https://dlmf.nist.gov/10.40}{10.40}.


\bibitem{QZ}
S.~Qi and W.~Zou, Mass threshold of the limit behavior of normalized solutions to
Schr\"odinger equations with combined nonlinearities,
\emph{J. Differential Equations} \textbf{375} (2023), 172--205.

\bibitem{Soave}
N.~Soave, Normalized ground states for the NLS equation with combined nonlinearities,
\emph{J. Differential Equations} \textbf{269} (2020), 6941--6987.


\bibitem{SoaveCrit}
N.~Soave, Normalized ground states for the NLS equation with combined nonlinearities: the
Sobolev critical case, \emph{J. Funct. Anal.} \textbf{279} (2020), 108610.

\bibitem{SZ}
L.~Song and W.~Zou, Uniqueness of positive solutions of double-power nonlinear stationary
Schr\"odinger equations: the fixed frequency case and the fixed mass case,
preprint (2026), \arx{2609.15882v1}.

\bibitem{TVZ}
T. Tao, M. Visan and X. Zhang, The nonlinear Schr\"{o}dinger equation with combined power-type
nonlinearities, \emph{Commun. Partial Differ. Equations} \textbf{32} (2007), no.~8, 1281--1343.

\bibitem{WW}
J.~Wei and Y.~Wu, Normalized solutions for Schr\"odinger equations with critical Sobolev
exponent and mixed nonlinearities,
\emph{J. Funct. Anal.} \textbf{283} (2022), 109574.


\bibitem{WWnon}
J.~Wei and Y.~Wu, On some nonlinear Schr\"odinger equations in $\R^N$,
\emph{Proc. Roy. Soc. Edinburgh Sect. A} \textbf{153} (2023), 1503--1528.

\bibitem{Weinstein}
M.~I.~Weinstein, Nonlinear Schr\"odinger equations and sharp interpolation estimates,
\emph{Comm. Math. Phys.} \textbf{87} (1983), 567--576.

\end{thebibliography}
\end{document}